\documentclass[11pt,letterpaper]{article}
\usepackage{amsmath,amssymb,mathptmx,graphicx,url}
\usepackage{amsthm,natbib,geometry,caption,xcolor}
\bibpunct{(}{)}{;}{a}{,}{,}
\definecolor{CitationBlue}{RGB}{18,69,132}
\usepackage[colorlinks=true,citecolor=CitationBlue,urlcolor=black,
            linkcolor=black,bookmarksnumbered=true]{hyperref}
\newcommand{\describedfigure}[2]{%
  \leavevmode
  \pdfliteral direct{/Figure << /Alt (\pdfescapestring{#2}) >> BDC}%
  #1%
  \pdfliteral direct{EMC}}
\newcommand{\tr}{\operatorname{tr}}
\newcommand{\op}{\mathrm{op}}
\newcommand{\rk}{\operatorname{rank}}
\newcommand{\ind}{\mathbf{1}}
\newcommand{\R}{\mathbb{R}}
\newcommand{\E}{E}
\DeclareMathOperator{\prb}{pr}
\newcommand{\s}{\mathcal S}

\newcommand{\opb}{O_{\mathrm{P}}}
\newcommand{\ops}{o_{\mathrm{P}}}

\title{When does covariance adjustment cost power\\in high-dimensional two-sample mean tests?}
\author{Pengfei Wang}
\date{}
\makeatletter
\def\ps@preprint{%
  \def\@oddhead{\small\itshape The power cost of covariance adjustment\hfil\upshape\thepage}%
  \let\@evenhead\@oddhead
  \let\@oddfoot\@empty\let\@evenfoot\@empty}
\def\preprinttitle#1{%
  \thispagestyle{empty}
  {\centering
   \vspace*{14pt}
   {\fontsize{16}{19}\selectfont\bfseries #1\par}\vskip 12pt
   {\large\scshape\@author\par}\vskip 4pt
   {\small\itshape National Institute of Education, Nanyang Technological University,\\
   1 Nanyang Walk, Singapore 637616, Singapore\\[2pt]
   \href{mailto:nie23.wp8738@e.ntu.edu.sg}{nie23.wp8738@e.ntu.edu.sg}\par}
   \vskip 12pt}}
\renewcommand{\maketitle}{\preprinttitle{\@title}}
\renewcommand{\section}{\@startsection{section}{1}{0pt}{-16pt plus -3pt minus -2pt}{5pt}%
 {\centering\normalfont\scshape}}
\renewcommand{\subsection}{\@startsection{subsection}{2}{0pt}{-9pt plus -2pt minus -1pt}{3pt}%
 {\centering\normalfont\itshape}}
\renewcommand{\@seccntformat}[1]{\csname the#1\endcsname.\enspace}
\makeatother
\renewenvironment{abstract}{\par{\centering\scshape Abstract\par}\nobreak\vspace{3pt}\noindent}{\par}
\newenvironment{keywords}{\par\vspace{8pt}\small\noindent\textit{Keywords.} }{\par}
\newtheoremstyle{result}{7pt}{7pt}{\itshape}{}{\scshape}{.}{.5em}{}
\theoremstyle{result}
\newtheorem{theorem}{Theorem}
\newtheorem{corollary}{Corollary}
\newtheorem{proposition}{Proposition}
\newcommand{\tbl}[2]{\centering\caption{#1}{\small #2\par}}
\newenvironment{tabnote}{\par\vspace{4pt}\begin{minipage}{\linewidth}\footnotesize}{\end{minipage}\par}
\AtBeginDocument{%
 \setlength{\abovedisplayskip}{7pt plus 2pt minus 2pt}%
 \setlength{\belowdisplayskip}{7pt plus 2pt minus 2pt}%
 \setlength{\abovedisplayshortskip}{2pt plus 1pt}%
 \setlength{\belowdisplayshortskip}{4pt plus 1pt}}
\hypersetup{pdftitle={When does covariance adjustment cost power in high-dimensional two-sample mean tests?},pdfauthor={Pengfei Wang}}
\begin{document}
\righthyphenmin=3
\maketitle\thispagestyle{empty}
\begin{abstract}
When two high-dimensional means differ in directions of moderate
variance, removing the leading principal components can greatly
increase power. How much of this gain remains when the directions
are unknown? For Gaussian samples, we obtain the asymptotic maximin
power among tests based on the residuals and one nonnegative
quadratic form in the mean contrast. Even an optimal choice of
weights and critical region can incur a strict loss at an unchanged
separation rate. With one dominant component the optimal region
may be a bounded interval. For a more restricted range of ranks, a single
quadratic form with negative weights attains the asymptotic maximin
power for known covariances against local shifts orthogonal to the
leading principal directions. The residuals suffice for estimating
the weights and calibrating the test. A rotation test controls the conditional
level even when the covariance matrices differ. For paired differences
of unequal scale, we estimate the background variation from
off-diagonal inner products. Sign changes give finite-sample level
control under symmetry. With conditionally centred, possibly skewed
factors, the test attains the limiting power for the background
coordinates alone even when the number of components increases
and its estimator is inconsistent.
\end{abstract}
\section{Introduction}
In many two-sample problems the number of variables measured on
each subject far exceeds the sample sizes. For example, in the
Norwegian study of \citet{Wacker2024PSC}, 43 patients with primary
sclerosing cholangitis had no ulcerative colitis and 177 had colitis.
After filtering, 13\,771 genes remained in each whole-blood expression
profile (\S\ref{sec:blood}). Of interest is whether the two groups
have the same mean expression profile.

Let $\bar y_i$ be the sample mean of $n_i$ independent observations
from a $p$-variate population with mean $\mu_i$ and covariance
$\Sigma_i$ $(i=1,2)$. For two independent samples we consider the null and alternative hypotheses
\[
 H_0\colon\ \mu_1=\mu_2,\qquad
 H_1\colon\ \mu_1\ne\mu_2 .
\]
When $p>n_1+n_2-2$, the pooled sample covariance matrix is singular
and Hotelling's $T^2$ is undefined even for $\Sigma_1=\Sigma_2$.
Allowing $\Sigma_1\ne\Sigma_2$ gives the high-dimensional
Behrens--Fisher problem.

One approach is to base the test on an estimator of
$\|\mu_1-\mu_2\|^2$ \citep{BaiSaranadasa1996,ChenQin2010}.
To see how the population covariance matrices affect such tests,
write $n=n_1+n_2$, $c_n=n_1n_2/n$ and
$X=\sqrt{c_n}(\bar y_1-\bar y_2)$. Let $s$ and $\Omega$ denote the
mean and covariance matrix of $X$. Under normality the null
distribution of $\|X\|^2$ is a weighted sum of independent $\chi^2_1$
variables with weights equal to the eigenvalues of $\Omega$.
When a few eigenvalues are large, the usual normal approximation
can be inaccurate. Normal reference methods
\citep{Zhang2021BF,ZhangZhu2022CQ,Zhu2024F} and resampling methods
\citep{WangXu2022,ChenShiYanZhang2026} allow for this effect on the
null distribution.

Even if the null distribution were known, large eigenvalues could
substantially reduce power. Under $H_1$ the expectation of $\|X\|^2$
increases by $\|s\|^2$, whereas its null variance is $2\tr(\Omega^2)$.
Consider, for example, $\Omega=I_p+p uu^{\mathrm T}$ with $\|u\|=1$ and
$u^{\mathrm T} s=0$. Projecting $X$ onto the orthogonal complement of $u$
preserves the increase in expectation and reduces the null variance
from $2\{p-1+(1+p)^2\}$ to $2(p-1)$. In practice $u$ is unknown.
If a unit vector $\widehat u$ estimated from the within-sample
residuals makes an angle $\psi$ with $u$, then under normality
\[
 \operatorname{var}_0\{X^{\mathrm T}(I_p-\widehat u\widehat u^{\mathrm T})X
                  \mid\widehat u\}
       =2\{p-2+(1+p\sin^2\psi)^2\}.
\]
If $\sin^2\psi$ is of order $1/n$, then $p^2\sin^4\psi$ is comparable
with $p$ at $p\asymp n^2$. Thus even consistent estimation of $u$
need not recover the power for a known direction.

For a fixed number of dominant components,
\citet[Theorems~4 and~5]{WangXu2018} identified the role of $p/n^2$
in the normal approximation after projection. For projection off
the residual span, \citet[Theorem~2 and Corollary~2]{WangXu2021}
derived the limiting null law and, under further conditions, the
local power of an upper-tail test. In the two-sample problem this
law can contain both a normal and a centred chi-squared component.
Other approaches include noise reduction \citep{AoshimaYata2018,Ishii2020}
and factor adjustment for individual coordinates \citep{He2020}.
For structured precision matrices \citet{Yang2024} estimate coefficients
in a linear combination of basis matrices.

The power of a quadratic form depends on the choice of its weights.
For $p/n$ tending to a positive constant,
\citet[Proposition~2.1]{LiRidge2020} considered a local minimax
criterion for choosing the ridge parameter. With a common dominant
direction and $n\ll p\ll n^2$, the fitted ridge test of
\citet[Theorem~2(ii)]{WangWeighted} attains the known-direction
power for local orthogonal shifts under the conditions given there.
Separation over the whole space \citep{Laurent2012,Blanchard2023}
also allows mean differences along the principal directions.

For orthogonal differences, could another choice of weights or
critical region recover the power available if the directions
were known? Theorem~\ref{thm:limit} gives the asymptotic maximin
power at each radius over all tests based on the residuals and
one nonnegative quadratic form in $X$. Its weight matrix may depend
on all the residuals. With $r$ variance increments of $p/r$ above
unit variance, a positive finite limit of $rp/n^2$ entails a strict
loss of power at an unchanged separation rate. Even at equal limiting
variance, one dominant component and many smaller components can give
different power bounds. With one component the optimal rejection
interval can depend on the alternative.

Projection gives zero weight to the estimated principal directions.
Some of the variation along the population directions then remains
in the orthogonal complement. A negative weight on each estimated
direction offsets this excess. To isolate the effect of nonnegativity,
we allow negative weights while retaining the same information,
namely the residuals and one quadratic form in $X$. We use some
residual contrasts to estimate the weights and the rest to
calibrate the test. For a smaller range
of ranks than in Theorem~\ref{thm:limit}, this change suffices to
recover the local power for known covariances
(Corollary~\ref{cor:signedsplit}). No separation between successive
population eigenvalues is required.

To use more contrasts for estimation, we combine the Behrens--Fisher reduction of
\citet{Scheffe1943} and \citet{Bennett1951} with rotation. Earlier high-dimensional
applications include a trace criterion \citep{Nishiyama2013}, removal
of leading components \citep{Ishii2019} and projection off paired
residuals \citep{Cao2020}. We use the spherical reference distribution
of \citet{WangSpherical}, estimating the weights afresh for each
contrast. For related score and rotation tests see
\citet{Lauter}, \citet{Langsrud}, \citet{Ding2012} and \citet{Solari}.

For paired differences, variation in scale between subjects
can dominate the diagonal of the Gram matrix. We estimate both the
principal subspace and the background variation from off-diagonal
inner products. Theorem~\ref{thm:pair} distinguishes the strength
needed for selection from that needed to affect power.
Several moderate components may together contribute as much to the
null variance as the background. We examine how skewness in their
scores affects calibration.
\section{Maximin power of tests based on a single quadratic form}
\subsection{The class of tests}
Let $y_{ij}$, $j=1,\ldots,n_i$, denote the observations in sample
$i$ $(i=1,2)$. Assume that both populations are normal.
With the notation of \S1 and $a_i=1-n_i/n$, we have
\begin{equation}\label{eq:model}
 X=\sqrt{c_n}(\bar y_1-\bar y_2)\sim N_p(s,\Omega),\quad
 s=\sqrt{c_n}(\mu_1-\mu_2),\quad \Omega=a_1\Sigma_1+a_2\Sigma_2 .
\end{equation}
A fixed orthonormal basis of the residual space in group $i$
gives $n_i-1$ residual contrasts $V_{ij}$. They are independent
$N_p(0,\Sigma_i)$ vectors, independent also of $X$. Let $R$ have
these $n-2$ columns. Write $\Phi$ for the standard normal distribution
function and $z_t=\Phi^{-1}(t)$.

We consider tests whose rejection probabilities are measurable
functions of $(R,T_A)$, where
\[
 T_A=X^{\mathrm T} A(R)X,\qquad A(R)\succeq0.
\]
The critical region may depend on $R$ and need not be an upper tail.
For example, multiplying the unstandardized statistic of
\citet{ChenQin2010} by $c_n$ gives $X^{\mathrm T} X-\sum_i a_i\tr\widehat\Sigma_i$,
where $\widehat\Sigma_i$ is the unbiased sample covariance matrix.
Thus $A=I_p$. The projection statistics of
\citet{WangXu2018,WangXu2021} and the fitted ridge ratio of
\citet{WangWeighted} also have this form. This classification
concerns the statistics, irrespective of their calibration.
For fixed $R$ the decision is unchanged on replacing $X$ by $-X$.
A correction involving separate estimates of the subject scores
\citep{AoshimaYata2018} need not have this form.

\subsection{Asymptotic maximin power}
Let $U$ have $r\ge1$ orthonormal columns and suppose
\begin{equation}\label{eq:lower-model}
 \Sigma_i=\beta_i I_p+\lambda_{\rm s}\gamma_i UU^{\mathrm T},\qquad
 \beta_i>0,\quad\gamma_i\ge0,\quad\gamma_1+\gamma_2>0 .
\end{equation}
The coefficients $\beta_i,\gamma_i$ are fixed and $\lambda_{\rm s}>0$ may
vary. Put $\beta_n=\sum_i a_i\beta_i$, $\gamma_n=\sum_i a_i\gamma_i$.
For squared radius $\omega=\|s\|^2$, define
\[
 \mathcal P_n(\omega)
 =\sup_{A,\phi}\ \inf_{\substack{U^{\mathrm T} U=I_r,\ U^{\mathrm T} s=0\\
                                  \|s\|^2=\omega}}
   \E_{U,s}\{\phi(R,T_A)\}.
\]
Here $0\le\phi\le1$ and $\sup_U\E_{U,0}\{\phi(R,T_A)\}\le\alpha$,
where $0<\alpha<1$. The weight and critical region may depend on
the covariance coefficients and $\omega$, but $U$ is unknown.
The upper bound below also holds at uniform asymptotic level
$\alpha$. If $\sup_U\E_{U,0}(\phi)\le\alpha+\epsilon_n$ with
$\epsilon_n\downarrow0$, replacing $\phi$ by
$\alpha\phi/(\alpha+\epsilon_n)$ gives level $\alpha$ and changes
power by $o(1)$ uniformly.

To describe the bound, put
\[
 \xi_n=\frac{\lambda_{\rm s}\gamma_n}
 {1+(\lambda_{\rm s}/p)\sum_i n_i\gamma_i/\beta_i},\qquad
 \sigma_{n,r}^2=p\beta_n^2+r\xi_n^2 .
\]
After projection off the residual span, $\xi_n$ measures the excess
variance remaining in each of the $r$ principal directions. The
two terms in $\sigma_{n,r}^2$ give the background and excess
contributions to the leading null variance divided by two.
For a random variable $W$, the largest power for testing its law
against a specified translation by $h$ at level $\alpha$ is
\[
 \mathcal E_\alpha(W,h)=
 \sup_{0\le f\le1,\ \E\{f(W)\}\le\alpha}\E\{f(W+h)\}.
\]
Let $Z$ be standard normal and $Z^{[r]}=(\chi^2_r-r)/\sqrt{2r}$
independent of $Z$, with $Z^{[\infty]}$ an independent standard normal.

\begin{theorem}\label{thm:limit}
Suppose \eqref{eq:lower-model} holds, $n\to\infty$, $n_i/n\to\pi_i>0$, $n=o(p)$,
$r=o(n)$ and $r\to r_0\in\{1,2,\ldots,\infty\}$. If
$\sqrt r\,\xi_n/\sigma_{n,r}\to b_*$ and
$\omega/(\sqrt2\,\sigma_{n,r})\to h<\infty$, then
\begin{equation}\label{eq:envelope}
 \lim\mathcal P_n(\omega)=\mathcal E_\alpha(W,h),\qquad
 W=\sqrt{1-b_*^2}\,Z+b_* Z^{[r_0]} .
\end{equation}
At each specified radius a residual projection attains the bound.
If $\omega/\sigma_{n,r}\to\infty$, the power of the upper-tail
projection test described below tends uniformly to one.
\end{theorem}

The bound is pointwise in the radius. The optimal critical region
may depend on $h$ and the covariance coefficients. Supplementary
\S2 allows unequal increments on possibly overlapping subspaces.

For $\Sigma_i=I_p+(p/r)UU^{\mathrm T}$ we have $\xi_n=p/(n+r)$. If
$\omega/\sqrt{2p}\to\theta>0$ and $rp/n^2\to t<\infty$, the bound is
$\mathcal E_\alpha(Z+\sqrt t\, Z^{[r_0]},\theta)$.
It decreases strictly from $\Phi(\theta-z_{1-\alpha})$ at $t=0$
to $\alpha$ as $t\to\infty$. For $r\to\infty$ it equals
$\Phi\{\theta/\sqrt{1+t}-z_{1-\alpha}\}$. The upper-tail test of
\citet[Corollary~2(ii)]{WangXu2021} attains this bound under their
additional assumptions (Supplementary \S2.5). In this model their
local power result requires $r\to\infty$ or $\sqrt{p-r}/(n-2)\to0$.
Neither condition holds when $r=1$ and $p=n^2$.
At $t=1$, $\theta=2$ and $\alpha=0.05$, the bounds for $r_0=1$ and $r_0=\infty$ are
$0.319$ and $0.409$, although the null variance is two and the
squared separation rate is $\sqrt p$ in both cases.
The strength of weaker components also matters. For instance,
$\xi_n\sim\lambda_{\rm s}\gamma_n$ if $n\lambda_{\rm s}/p\to0$.

To attain the bound, reserve $n_0$ pairs of residual contrasts for
calibration, where $n_0\to\infty$ and $n_0=o(n)$. Let $A_0$ project
onto the orthogonal complement of the span of the remaining contrasts.
Put $Y_j=\sqrt{a_1}V_{1j}-\sqrt{a_2}V_{2j}$ for the reserved pairs.
Under $H_0$, given $A_0$, the vectors $X,Y_1,\ldots,Y_{n_0}$ are
independent $N_p(0,\Omega)$. Hence, for $p>n-2-2n_0$,
\[
 P_{\rm res}=\frac{1+\sum_{j=1}^{n_0}
 \ind\{Y_j^{\mathrm T} A_0Y_j\ge X^{\mathrm T} A_0X\}}{n_0+1}
\]
is uniform on its grid. Under the local alternative,
$1-P_{\rm res}$ converges in distribution to $F_W(W+h)$, where
$F_W$ is the distribution
function of $W$. The upper tail $P_{\rm res}\le\alpha$ attains the
separation order. Reserving more contrasts leaves fewer for projection
(Supplementary \S5.5).

\begin{corollary}\label{cor:tail}
Under Theorem~\ref{thm:limit}, the upper-tail rule attains
\eqref{eq:envelope} for every $h>0$ if $b_*=0$ or $r_0\ge2$.
For $r_0=1$ and $b_*>0$ there is a critical shift $h_c\ge0$.
The upper tail is optimal for $h\ge h_c$. For $0<h<h_c$ the
optimal region is a bounded interval depending on $h$, and when
$h_c>0$ no one sequence of tests in the class attains the bound
at every radius. At $b_*=1$ and $r_0=1$,
$h_c=F_W^{-1}(1-\alpha)+1/\sqrt2$.
\end{corollary}

For a given $h$, the rule $v<P_{\rm res}\le v+\alpha$ has limiting power
\[
 F_W\{F_W^{-1}(1-v)-h\}-F_W\{F_W^{-1}(1-v-\alpha)-h\},
\]
with endpoint values taken by continuity. Maximize over $0\le v\le1-\alpha$
and take the first $\lfloor(n_0+1)\alpha\rfloor$ grid points above
the maximizer. The choice $v=0$ gives the upper tail, which is optimal
for $r_0\ge2$ by log-concavity \citep{SW2014}. For $r_0=1$ the
likelihood ratio can decrease in the right tail (Supplementary \S2.7).

\begin{figure}[tbp]
\centering
\describedfigure{\includegraphics[width=\linewidth]{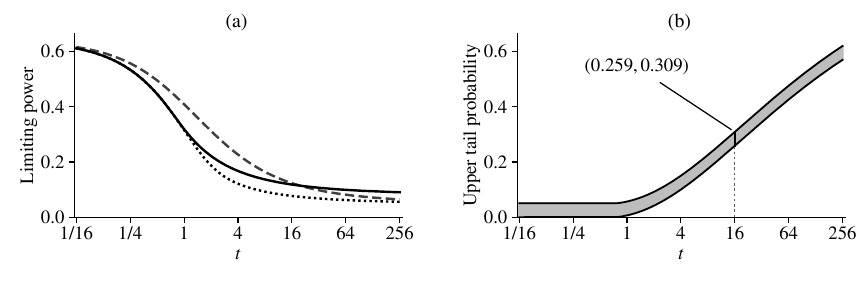}}{%
Power decreases as t increases. With one component the optimal interval moves away from zero and runs from 0.259 to 0.309 at t = 16.}
\caption{Limiting power at level $0.05$ for $\theta=2$, with
$t=\lim rp/n^2$ on a logarithmic scale. In (a) the solid and dashed
curves give the power bounds for $r_0=1$ and $r_0=\infty$, respectively.
The dotted curve gives the power of the upper-tail test for $r_0=1$.
In (b) the shaded interval gives the optimal limiting rejection
region for $P_{\rm res}$ with one component. The vertical line marks $t=16$.}
\label{fig:cost}
\end{figure}

For $\Sigma_i=I_p+p uu^{\mathrm T}$ and $\alpha=0.05$, the upper tail is
optimal for every positive shift when $t\le0.239$, and for
$\theta=2$ when $t\le0.653$, to three decimals (Fig.~\ref{fig:cost}).
At $t=16$ and $\theta=2$ its power is $0.077$ against $0.118$ for
the interval. Choosing the interval requires a specified alternative
even though $p/n^2$ is observable.

For $r=1$ and $\lambda_{\rm s}=p$, suppose $p/n^2\to\infty$ and
$\omega/\sqrt p\to c_1\in(0,\infty)$. Theorem~\ref{thm:limit}
gives $\mathcal P_n(\omega)\to\alpha$. A finite-sample bound in
total variation and a matching lower bound give the sharper result
$\mathcal P_n(\omega)-\alpha\asymp(n^2/p)^{1/4}$
(Supplementary \S\S1.3 and~2.6). The fourth root arises from
$\prb(\chi^2_1\le n/\sqrt p)\asymp(n^2/p)^{1/4}$.

\section{A quadratic form with negative weights}
\subsection{Adjustment for estimation of the principal directions}
Retain the Gaussian model \eqref{eq:model}. Take $d=\min(n_1,n_2)$,
$p\ge d\ge4$, and write $D_-$ for the matrix with rows $Y_j^{\mathrm T}$,
$1\le j<d$, where $Y_j=\sqrt{a_1}V_{1j}-\sqrt{a_2}V_{2j}$.
The rows are mutually independent with covariance $\Omega$ and are independent of $X$.
Let $\mu_1^-\ge\cdots\ge\mu_{d-1}^-$ and $q_1,\ldots,q_{d-1}$
denote the roots and orthonormal eigenvectors of $D_-D_-^{\mathrm T}$.
For a given $k\le d-3$ put $t_-=\sum_{j>k}\mu_j^-/(d-1-k)$.

Ordinary projection subtracts
$\sum_{j\le k}(q_j^{\mathrm T} D_-X)^2/\mu_j^-$ from $X^{\mathrm T} X$.
Each $\mu_j^-$ includes a contribution from the remaining coordinates.
Estimating this contribution by $t_-$ gives the centred statistic
\begin{equation}\label{eq:signed}
 T(e)=X^{\mathrm T} X-t_--\sum_{j\le k}
                  \frac{(q_j^{\mathrm T} D_-X)^2}{\mu_j^- -t_-}.
\end{equation}
The right singular vectors $D_-^{\mathrm T} q_j/\sqrt{\mu_j^-}$
now have weights $-t_-/(\mu_j^--t_-)$ for $j\le k$, and all other
directions have weight one. For a fixed $k$ this is the difference
of two nonnegative quadratic forms with residual weights, apart
from centring. 
Negative weights also arise in noise reduction \citep{AoshimaYata2018}.
In \citet[Theorem~3.1 and Appendix~A]{Ishii2020} the estimated
direction $\widetilde h$ has squared length
$\widehat\lambda/\widetilde\lambda$, so $I-\widetilde h\widetilde h^{\mathrm T}$
has a negative eigenvalue if $0<\widetilde\lambda<\widehat\lambda$.
For $k=1$, \eqref{eq:signed} likewise subtracts the mean of the
trailing roots. Their $F$ approximation at fixed sample sizes
requires the absolute inner product of the two leading population
eigenvectors to be bounded away from one (condition C-ii, p.~112).
This excludes the common direction in \eqref{eq:lower-model} for
$r=1$ and $\gamma_1\gamma_2>0$.
For negative regularization in classification see \citet{Chang2021}.

To see why the subtraction helps, put $D=(X,D_-^{\mathrm T})^{\mathrm T}$,
$e=(1,0,\ldots,0)^{\mathrm T}$, $G=DD^{\mathrm T}$ and $M=G-t_-I_d$.
If $U$ has columns $(0,q_j^{\mathrm T})^{\mathrm T}$, $j\le k$, then
\begin{equation}\label{eq:schur}
 T(e)=e^{\mathrm T}\{M-MU(U^{\mathrm T} MU)^{-1}U^{\mathrm T} M\}e .
\end{equation}
For a matrix $M$ of rank $k$ the expression in braces vanishes
whenever the inverse exists. If $M$ is a sum of a low-rank matrix
and a perturbation, the remaining variation depends on how the
perturbation enters both terms. Theorem~\ref{thm:power} quantifies
the resulting cancellation. Taking $U$ to be the first
$k$ eigenvectors of $G$ leaves $e^{\mathrm T} JMJ e$, where
$J=I_d-UU^{\mathrm T}$. A large shift can then make $Je$ nearly zero.

\subsection{Conditional calibration}
The distribution of \eqref{eq:signed} depends on the covariance
matrices. To avoid estimating its quantiles from a parametric model
we use the rotational invariance of $D$ under $H_0$. For a unit
vector $z$ let $N_z$ contain any orthonormal basis of $z^\perp$.
Define $T(z)$ by replacing $X$ and $D_-$ in \eqref{eq:signed} by
$D^{\mathrm T} z$ and $N_z^{\mathrm T} D$, respectively, recomputing all the
roots, directions and the centring constant. Only $G$ is needed.
The value of $k$ is common to all directions and may be a function of
the ordered roots $\lambda_1\ge\cdots\ge\lambda_d$ of $G$.
With $h_1,\ldots,h_B$ independent uniform unit vectors in $\R^d$,
independent of the sample, put
\begin{equation}\label{eq:rot}
 P_-^\circ=\{1+\textstyle\sum_{j=1}^B\ind(T(h_j)\ge T(e))\}/(B+1).
\end{equation}

\begin{theorem}\label{thm:cal}
For independent Gaussian samples under $H_0$, with $\Omega$ positive
definite and $0\le k\le d-3$ chosen as above,
\[
 \prb(P_-^\circ\le\alpha\mid\lambda_1,\ldots,\lambda_d)
 \le \lfloor(B+1)\alpha\rfloor/(B+1).
\]
\end{theorem}
\begin{proof}
Rotating $G$ and $z$ together leaves $T(z)$ unchanged. Conditional
on the roots the eigenvectors of $G$, with randomized signs, form
a Haar distributed orthogonal matrix. In this basis $e,h_1,\ldots,h_B$
have independent coordinate vectors, each uniform on the unit sphere. The scores in \eqref{eq:rot}
are therefore exchangeable. The roots are almost surely simple,
and ties in the scores count against rejection.
\end{proof}

To choose $k$, take $K=\min\{\lfloor d/3\rfloor,\lceil2\log d\rceil\}$.
For $0\le j\le\min(d-2,p-1)$ put $d_j=d-j$ and
\[
 b_j=\frac1{d_j}\sum_{i>j}\lambda_i,\qquad
 \widehat V_j=\frac{\sum_{i>j}(\lambda_i-b_j)^2}{(d_j-1)(d_j+2)},\qquad
 \widehat\sigma_j=\max\{\widehat V_j^{1/2},b_j/\sqrt{p-j}\}.
\]
The first two quantities estimate $\tr C$ and $\tr(C^2)$ for the
background covariance $C$ in \eqref{eq:cov} below. With $u_d=\sqrt d+\sqrt{2\log d}$,
let $\upsilon_{d,p}(j)=2u_d+\max\{u_d^2/\sqrt{p-j},\sqrt d(d/p)^{1/4}\}$.
We count the roots above a threshold fitted to the smallest $d-K$ roots,
\begin{equation}\label{eq:rule}
 c_j=b_j+\upsilon_{d,p}(j)\widehat\sigma_j,\quad
 N_j=\#\{i:\lambda_i>c_j\},\quad k=\min(K,N_K).
\end{equation}
The denominator in $\widehat V_j$ gives unbiasedness for $d_j$
independent centred Gaussian rows with covariance $C$ before selection.

A large principal root left among the smallest $d-K$ roots can
inflate $c_K$. Thus $k<K$ need not imply that $K$ was large enough.
A prespecified larger limit is appropriate if several components
are anticipated. In contrast, projection off the entire residual
span in \S2 does not require the dimension.

\subsection{Power with unknown and known covariances}
We now allow all tests of the full data, with known covariances
and a given $r$-dimensional subspace $\s$. In coordinates for
$\s\oplus\s^\perp$ write $D=[F,Y]$, with $F$ of size $d\times r$. Suppose
\begin{equation}\label{eq:cov}
 \Omega=\begin{pmatrix}A&H\\H^{\mathrm T}&C\end{pmatrix}\succeq cI_p,\qquad
 C\preceq C_0 I_{p-r}
\end{equation}
for fixed $c,C_0>0$. Here $A$ is the covariance block on $\s$
and its eigenvalues need have no upper bound. The space $\s$ may
contain distinct principal directions of the two populations and
need not be invariant under $\Omega$. For $r=0$ put $C=\Omega$.

For fixed covariances let $\mathcal M_\omega$ be the set of mean pairs
with $s\in\s^\perp$ and $\|s\|^2=\omega$. Let $\mathcal T_\alpha$
contain all possibly randomized tests of the full data with level at
most $\alpha$ at every common mean, allowing knowledge of
$\Sigma_1,\Sigma_2$ and $\s$. Write
$\mathcal B_n(\omega)=\sup_{\phi\in\mathcal T_\alpha}
\inf_{\mathcal M_\omega}\E(\phi)$ for their maximin power.

\begin{theorem}\label{thm:power}
Let $d,p,B\to\infty$, $d=o(p)$ and $K=o(\sqrt d)$. Take either $k=K$
specified in advance with $r\le K$, or \eqref{eq:rule} with $r+1\le K$.
Let $\mathcal C_n$ contain all triples $(\Sigma_1,\Sigma_2,\s)$
satisfying \eqref{eq:cov} and the corresponding dimension restriction.
Write $V=\tr(C^2)$ and $\pi(\omega,V)=\Phi\{\omega/\sqrt{2V}-z_{1-\alpha}\}$.
For every fixed $M_0<\infty$,
\begin{align*}
 &\sup_{\mathcal C_n}\ \sup_{0\le\omega\le M_0\sqrt p}
 \left\{|\mathcal B_n(\omega)-\pi(\omega,V)|
 +\sup_{\mathcal M_\omega}
   |\prb(P_-^\circ\le\alpha)-\pi(\omega,V)|\right\}\longrightarrow0 .
\end{align*}
For every $a_n\to\infty$,
$\inf_{\mathcal C_n}\inf_{\omega\ge a_n\sqrt p}
\inf_{\mathcal M_\omega}\prb(P_-^\circ\le\alpha)\to1$.
\end{theorem}

The restriction on the rank is important. For example, with balanced groups,
$r=\lfloor n^{1/3}\rfloor$, $p=\lfloor n^{5/3}\rfloor$ and
$\Sigma_i=I_p+(p/r)UU^{\mathrm T}$, the default logarithmic limit gives
power tending to $\alpha$ at $\omega=\theta\sqrt{2p}$. Taking
$K=\lceil2n^{1/3}\rceil$ instead gives the stated normal limit
(Supplementary \S3).

The main step in proving Theorem~\ref{thm:power} is an expansion of the score. Write $\eta=\tr C$. For $z=e$
at every orthogonal shift, and for $z=h_1,h_2$ at local shifts,
\begin{equation}\label{eq:core}
 T(z)=\|Y^{\mathrm T} z\|^2-\eta+
 \opb\{(K+1)\sqrt{p/d}+\omega\sqrt{d/p}\}.
\end{equation}
In the residual rows the $r$ principal coordinates of $D^{\mathrm T} z$
can be represented by a linear combination whose coefficient vector
has squared norm $\opb(r/d)$. Subtracting the fitted terms in
\eqref{eq:signed} leaves a quadratic form in this vector involving
only the smaller residual roots and the background variation.
Interlacing bounds the smaller roots even when $k\ne r$.
For $k>0$, the smallest denominator in \eqref{eq:signed} is at least
$\mu^-_{k+1}-t_-$. The spread of the trailing roots controls this
difference even if $\mu^-_k$ and $\mu^-_{k+1}$ are close.
Although $k$ may depend on $D^{\mathrm T} z$, the selected eigenvectors
lie in the span of the first $K$ eigenvectors of $N_z^{\mathrm T} G N_z$.
Given $z$, this larger subspace is independent of $D^{\mathrm T} z$.
At local shifts the error in \eqref{eq:core} is $\ops(\sqrt p)$
and the standardized background forms have independent normal limits.
For the upper bound, a mixture of shifts on the sphere in $\s^\perp$
reduces the full experiment to a small change of normal variances.
Details are in Supplementary \S3.

If the population covariances are equal, all $n-2$ orthonormal
residual contrasts may be used, with $d=n-1$. Their basis then
has no effect on the ideal rotation probability. With unequal
covariances we may average over independently chosen residual bases.
The mean of the probabilities has the same local limit by
\eqref{eq:core} and a mean-square argument in Supplementary \S3.
Twice the mean, truncated at one, has finite-sample validity
\citep{VovkWang2020}. At level $0.05$ and standardized shift two
this reduces limiting power from $0.639$ to $0.516$.

Theorem~\ref{thm:power} compares the rotation test with all tests
of the full data when both covariances and $\s$ are known.
Theorem~\ref{thm:limit} concerns tests based on $(R,T_A)$.
Rotation uses the whole Gram matrix to form its reference scores.
We next separate the gain from allowing negative weights from
any gain due to this additional information.

\subsection{A single form estimated from the residuals}
Reserve $n_0\ge1$ prespecified pairs of residual contrasts for calibration.
Use only the remaining $d_{-}=d-1-n_0$ rows in place of $D_-$ in
\eqref{eq:signed}, with $k=K$ prespecified and $0\le K\le d_{-}-2$.
Denote the resulting quadratic form, omitting the common centring,
by $Q(x)=x^{\mathrm T} A_-(R)x$. Rank $Q(X)$ from largest to smallest
among its value and the $n_0$ values of this same form on the reserved
contrasts. Only $(R,Q(X))$ is required.

\begin{corollary}\label{cor:signedsplit}
Under \eqref{eq:model} with $p\ge d$ and $\Omega$ positive definite, the null
rank is uniform conditional on the $d_{-}$ estimation rows.
Reject if the rank is at most $\lfloor(n_0+1)\alpha\rfloor$.
Under \eqref{eq:cov}, if $n_0,d_{-}\to\infty$, $d=o(p)$ and
$r\le K=o(\sqrt{d_{-}})$, this test has the uniform local power and
consistency of Theorem~\ref{thm:power}.
\end{corollary}

In particular, let $\mathcal P_n^\pm$ denote the envelope of
\S2.2 with $A(R)$ allowed to be any symmetric matrix. Under the
assumptions on the model and sample sizes in Theorem~\ref{thm:limit},
if $r=o(\sqrt d)$, then for every fixed $M_0<\infty$,
\[
 \sup_{0\le\omega\le M_0\sqrt p}
 \left|\mathcal P_n^\pm(\omega)-\pi\{\omega,(p-r)\beta_n^2\}\right|\to0 .
\]
For $\Sigma_i=I_p+p uu^{\mathrm T}$ at $t=1$, $\theta=2$ and $\alpha=0.05$ this
raises the bound from $0.319$ to $0.639$. The same upper rank rule works at every local radius,
even with a fixed fraction of the pairs reserved. The proof uses \eqref{eq:core}
for the observation and one reserved contrast
(Supplementary \S3.8).

\section{Paired differences of unequal scale}
\subsection{Estimation from off-diagonal inner products}
Let the rows of $D$ now be $d\ge3$ independent differences divided by
$\sqrt2$. An observation may occur in only one pair. Write
$e=d^{-1/2}(1,\ldots,1)^{\mathrm T}$, $G=DD^{\mathrm T}$ and $\E(D)=es^{\mathrm T}$.
For two samples paired in advance, $s=\sqrt{d/2}(\mu_1-\mu_2)$.
If $d=n_1<n_2$, then $\|s\|^2$ is only $n/(2n_2)$ times the
squared radius in \eqref{eq:model}. Further, equality of means
alone does not imply symmetry of the differences. Spatial signs
have also been used in high-dimensional location tests for elliptical
populations \citep{LiSpatial2016}. Here we keep the lengths of the
differences and use changes of sign for calibration.

If the background variance of pair $i$ is multiplied by $\sigma_i^2$,
its contribution to the conditional mean of $G_{ii}$ is
$\sigma_i^2\tr C$. Differences between these contributions can
be of order $p$. Under the null hypothesis the inner product of
two independent background rows fluctuates on the scale $\sqrt p$.
The diagonal of $G$ cancels when comparing sums of squares under
sign changes, yet it can dominate the estimation of the principal
directions. We therefore use the off-diagonal entries to estimate
the contribution of the principal components to the diagonal.

Write $\mathcal D(H)$ and $\mathcal O(H)=H-\mathcal D(H)$ for the
diagonal and off-diagonal parts of a symmetric matrix $H$. Let
$\Pi_q(H)$ project onto its eigenspaces with roots greater than $q$.
Then $H\Pi_q(H)$ is the contribution of these roots to $H$.
For diagonal imputation in heteroscedastic principal component
analysis see \citet{ZhangHetero}, and for successive reductions
of the threshold see \citet{ZhouDeflated,ZhouTensor}.

To choose the cutoff, we estimate the scale of the background
variation from the smaller roots of $G$ and refine this estimate
using residual inner products.
With $K_0=\min\{d-2,\lceil2\log d\rceil\}$ and $g_d=\sqrt{2\log d}$,
the initial estimate is
\begin{equation}\label{eq:threshold}
 \widehat T=\frac{1}{d-K_0}\sum_{j>K_0}\lambda_j(G),\qquad
 \widehat b_0=\sqrt{d/p}\,\widehat T .
\end{equation}
Trimming $K_0$ roots affects the initial scale only. The selected
dimension can exceed $K_0$. For a given scale $b'>0$, put
$q=g_db'$ and $B_0=\mathcal O(G)$. Let $m_0$ be the least
nonnegative integer such that $2^{m_0}q\ge\|B_0\|_{\op}$.
With $M_0=B_0$, estimate the diagonal at decreasing thresholds by
\begin{equation}\label{eq:impute}
 M_{j+1}=B_0+\mathcal D\{M_j\Pi_{2^{m_0-j}q}(M_j)\}
 \quad(0\le j\le m_0),\qquad M=M_{m_0+1}.
\end{equation}
For this $M$ write $\Pi_t=\Pi_t(M)$ and $k_t=\tr\Pi_t$.

The variance of an inner product of two independent centred background
rows is $V=\tr(C^2)$. The trace estimate in \eqref{eq:threshold}
can underestimate the noise scale by a factor close to
$\sqrt\kappa$, where $\kappa=pV/(\tr C)^2$. We therefore estimate
$V$ from residual inner products. For $j=0,1$ use
\eqref{eq:impute} with $b'=\widehat b_j$ and put
\[
 \widehat V_{j+1}=
 \frac{\|\mathcal O\{M-M\Pi_q\}\|_F^2}
 {(d-k_q)(d-k_q-1)},\qquad
 \widehat b_{j+1}=\sqrt{d\widehat V_{j+1}}.
\]
Both estimates of $V$ use the same off-diagonal inner products
in $B_0$. The denominator allows for the estimated dimension,
although selection can introduce bias. One update suffices for
consistency. The second aims to reduce bias when the initial
rank estimate is too large.

With $b'=\widehat b_2$ in \eqref{eq:impute}, keep $M$ fixed.
The cutoff $q_d=g_d\widehat b_2$ gives the estimated number of
components $\widehat r=k_{q_d}$. A large mean difference can
itself give rise to a leading root. To retain evidence of such a
difference, we replace each root above $t$ by $\ell_d=\widehat b_2/\sqrt{g_d}$.
For $z\in\{-1/\sqrt d,1/\sqrt d\}^d$ the score is
\begin{equation}\label{eq:signscore}
 S_t(z)=z^{\mathrm T} M_t^\dagger z,\qquad
 M_t^\dagger=M-M\Pi_t+\ell_d\Pi_t .
\end{equation}
The first two terms give the matrix in \eqref{eq:schur} with
$U$ an orthonormal basis for the range of $\Pi_t$. Here we centre
$G$ by the diagonal matrix $\mathcal D(G)-\mathcal D(M)$ and use
the same principal directions for all contrasts.

For symmetric differences we use $P^\dagger=P(q_d)$, where
\[
 P(t)=\frac{1+\sum_{j=1}^L\ind\{S_t(h_j)\ge S_t(e)\}}{L+1}
\]
and $h_1,\ldots,h_L$ are independent uniform sign directions,
independent of the sample. To assess sensitivity to $t$ we also
consider $P(q_d/\sqrt2)$ and
$P_{\max}=\max_{q_d/\sqrt2\le t\le q_d}P(t)$.
The latter requires rejection for every distinct projection
in this interval using the same signs.

Skewness can associate selection with the mean contrast under
the null hypothesis. For instance, if $Z_i$ are independent
standardized gamma scores of shape $a$, then
\[
 \operatorname{cov}\left(d^{-1/2}\sum_i Z_i,\,
              d^{-1/2}\sum_i(Z_i^2-1)\right)=\E(Z_1^3)=2/\sqrt a .
\]
A large negative sample mean may therefore coincide with a small
second moment, leaving a direction unselected despite its large
contribution to the squared contrast. To assess sensitivity to
individual roots under skewness, set $a_d=q_d/3$ and replace
$M_t^\dagger$ in \eqref{eq:signscore} by $f_d(M)$, where
\[
 f_d(x)=
 \begin{cases}
 \min(\ell_d,a_d),&x>a_d,\\
 \max(x,-a_d),&x\le a_d .
 \end{cases}
\]
Denote the resulting probability by $P_{\rm b}$. This lowers the
cutoff for positive roots and bounds negative roots below by $-a_d$.
Neither change affects $M$ or $\widehat r$. We chose $1/3$ in
preliminary simulations and assessed it on independent samples.
If $p\le K_0$, a scale is nonpositive or $k_q\ge d-1$ in any fit,
set all probabilities to one for that sample, observed or simulated.

\begin{proposition}\label{prop:sign}
If the null law is invariant under independent row sign changes,
then, conditionally on the orbit of $D$ under these changes,
the probability of rejection at level $\alpha$ using $P(uq_d)$
for fixed $1/3\le u\le1$, $P_{\rm b}$ or $P_{\max}$,
is at most $\lfloor(L+1)\alpha\rfloor/(L+1)$.
\end{proposition}
\begin{proof}
Changing signs conjugates all fitted matrices by the same diagonal
sign matrix. Each scale and dimension is invariant. The conjugation also commutes
with $f_d$ by spectral calculus, including at multiple roots.
Conditional on the orbit, independent uniform signs applied to an
orbit representative generate the observed data. Multiplying them
by each of the $L$ independent sign vectors gives, together with
the observed signs, $L+1$ independent uniform sign vectors. The upper
rank bound follows for each $P(uq_d)$ and $P_{\rm b}$, including ties, and hence for
$P_{\max}\ge P^\dagger$.
\end{proof}

\subsection{Principal variances and power}
In coordinates for $\s\oplus\s^\perp$ consider
\begin{equation}\label{eq:paired}
 D=[F,Y],\qquad F=ZA^{1/2},\qquad
 Y=es^{\mathrm T}+\operatorname{diag}(\sigma_i)\mathsf E C^{1/2}.
\end{equation}
Here $s$ denotes the coordinates of the shift in $\s^\perp$,
$\omega=\|s\|^2$ and $\rho_1\ge\cdots\ge\rho_r>0$ are the
eigenvalues of $A$. The pairs $(Z_i,\sigma_i)$, with $Z_i^{\mathrm T}$
row $i$ of $Z$, are independent and identically distributed, with
\[
 \E(Z_i)=0,\quad \E(Z_iZ_i^{\mathrm T})=I_r,\qquad
 0<\sigma_i\le C_0,\qquad \E(\sigma_i^2)=1.
\]
Let $r$ be fixed, possibly zero, or tend to infinity. For fixed $r$
assume a fixed distribution with
$\E(\|Z_i\|^{2+\epsilon})<\infty$ for some $\epsilon>0$.
For $r\to\infty$ assume uniformly bounded sixth moments of the
individual coordinates. The entries of $\mathsf E$ are independent,
centred, uniformly sub-Gaussian with variance one and independent of
the pairs. Let $cI\preceq C\preceq C_0 I$ and $V/p\to\nu^2>0$.

For fixed $r$, let $\rho_j/\sqrt p\to\gamma_j<\infty$ and
$\omega/\sqrt p\to m$. As $d,p,L\to\infty$ with $d=o(p)$, the
unadjusted sign test based on $z^{\mathrm T} Gz$ has limiting power
\begin{equation}\label{eq:rawlimit}
 1-F_\gamma\{F_\gamma^{-1}(1-\alpha)-m\},\qquad
 F_\gamma(x)=\prb\left\{\sqrt2\nu U_0+
                  \sum_{j=1}^r\gamma_j(U_j^2-1)\le x\right\},
\end{equation}
where the $U_j$ are independent standard normals. At $m>0$ this
is strictly below the normal power for the background alone if any
$\gamma_j>0$. The strength at which a component can be detected is
smaller. Write $s_d=g_d\sqrt{V/d}$.

\begin{theorem}\label{thm:pair}
Assume the distributional, moment and spectral conditions for
\eqref{eq:paired}. The restrictions on $r$, $\rho_j$ and $\omega$ used
for \eqref{eq:rawlimit} do not apply. Let $d,p,L\to\infty$, $d=o(p)$, $(r+1)g_d=o(\sqrt d)$,
$1\le K_0=o(d)$ and $\sum_{j=K_0}^r\rho_j=o(p)$, with an empty
sum equal to zero.
\par
{\rm (i)} At every sequence of orthogonal shifts,
$\widehat V_j/V=1+\opb\{d^{-1/2}+(r+1)g_d^2/d\}$ for $j=1,2$.
If $\omega=O(\sqrt p)$ and $\min_{j\le r}|\rho_j/s_d-1|$
is bounded away from zero (vacuously for $r=0$), then
$\prb\{\widehat r=\#\{j:\rho_j>s_d\}\}\to1$.
\par
{\rm (ii)} Suppose $\E(Z_i\mid\sigma_i)=0$.
Let $P$ be $P(uq_d)$ for a fixed $u\in[1/3,1]$, $P_{\max}$
or $P_{\rm b}$. If
$\omega/\sqrt p\to m<\infty$ then
\begin{equation}\label{eq:signpower}
 \prb(P\le\alpha)\longrightarrow
                 \Phi\{m/(\sqrt2\nu)-z_{1-\alpha}\}.
\end{equation}
If $\omega/\sqrt p\to\infty$, then $\prb(P\le\alpha)\to1$.
\par
{\rm (iii)} Without conditional centring, for $r=o(d^{1/3})$
and each choice of $P$ in {\rm(ii)}, $\limsup\prb_0(P\le\alpha)\le\alpha$.
For fixed positive $r$, the power conclusions in {\rm(ii)}
also hold without conditional centring if
$d^{1/3}\rho_r/\sqrt p\to\infty$.
\end{theorem}

Part (ii) permits skewness and makes no separation assumption at
$s_d$. It covers factors independent of scale, and also symmetric
centred rows under \eqref{eq:paired}. At $m=0$, \eqref{eq:signpower} gives asymptotic level
$\alpha$. Under sign invariance, Proposition~\ref{prop:sign}
also gives finite-sample level control. For part (iii) the remaining error in the observed score
contains a nonpositive quadratic form. Discarding it gives a
one-sided bound for level even when its magnitude is appreciable.
The inequality can be strict when factors and scales are dependent
(Supplementary \S4.8).

For mutually independent standardized gamma scores independent of
scale, each $P$ in (ii) satisfies
$\prb(P\le\alpha)=\pi(\omega,V)+o(1)$ uniformly over shapes at least
$a_0>0$, $r\le r_d$, $0<\rho_j\le C_1\sqrt p$ and
$0\le\omega\le C_2\sqrt p$. Here $\pi$ is as in Theorem~\ref{thm:power},
$(r_d+1)g_d=o(\sqrt d)$, and $a_0,C_1,C_2$ and the spectral, scale
and sub-Gaussian bounds in \eqref{eq:paired} are common to the
class (Supplementary \S4.3).

The tail sum in the theorem allows $r>K_0$ for moderate
variances. It vanishes if $r<K_0$, irrespective of the strengths.
The test can attain the limiting power based on the background
coordinates alone even when it underestimates the number of
components. For example, under part (ii), take principal variances
$p,\sqrt p,s_d/2$. Under local alternatives $\widehat r$ tends to
two, whereas three roots exceed $q_d/3$ with probability tending to
one. Both choices yield the same limiting power.

Conversely, several individually weak components can together
reduce the power of the unadjusted test. Let the factors be
independent standard normals independent of the scales, let
$r\to\infty$ and take $\rho_j=\sqrt{p/r}$ for all $j$.
Each variance is $o(\sqrt p)$, yet their squared sum is $p$.
At $\nu=1$ and $m=2\sqrt2$, unadjusted power at level
$0.05$ tends to $0.409$, compared with $0.639$ after adjustment.
More generally, $\sum_j\rho_j^2/p\to\eta>0$ and
$\max_j\rho_j=o(\sqrt p)$ in this Gaussian factor example replace
$\nu^2$ by $\nu^2+\eta$ in the unadjusted limit.

To see why part (ii) holds, put $Y_0=Y-es^{\mathrm T}$. Under local
alternatives, for $z=e$ or an independent sign direction, the score
apart from a common centring term is
\[
 z^{\mathrm T}\mathcal O(Y_0Y_0^{\mathrm T})z+\omega(e^{\mathrm T} z)^2+\ops(\sqrt p).
\]
An operator norm bound on the fitted subspace alone would be too
crude. Deleting one row and column at a time bounds the individual
coordinates in a series expansion of the eigenvector equation.
Conditional centring then controls the projection onto the factor
scores even when some roots are close to the cutoff. For larger
shifts the positive replacement in \eqref{eq:signscore} is essential.
Supplementary \S4 proves the expansion and the power assertions.

The power in \eqref{eq:signpower} corresponds to equal weighting of
the pairs in the background coordinates. It agrees with Theorem~\ref{thm:power} for homogeneous Gaussian
samples of equal size. Known unequal scales can give higher power.
When variances $1/2$ and $3/2$ occur equally often, inverse-variance
weighting increases the precision of the estimated common mean by
a factor tending to $4/3$.

\subsection{Calibration for a specified family of skewed distributions}
A specified family of null laws permits Monte Carlo calibration of the
sign rank \citep{Dufour2006}.
For $P^\dagger$ or $P_{\rm b}$ let $J$ be the upper count,
including the observation, plus an independent uniform $(0,1)$
variate to break ties. Fix a finite family $\mathcal F$ of candidate null laws of $G$ in advance.
Independently of the observation, simulate $N_0$ independent
copies $J_{Fb}$ under each $F\in\mathcal F$, repeating the
fit, sign draws and tie breaking.
Use the probability
\[
 \max_{F\in\mathcal F}\frac{1+\sum_{b=1}^{N_0}\ind(J_{Fb}\le J)}
                               {N_0+1}.
\]
If $\mathcal F$ contains the true null law of $G$, exchangeability
gives a uniform rank for that law. Averaging over the simulations,
the probability of rejection is at most
$\lfloor(N_0+1)\alpha\rfloor/(N_0+1)$. This guarantee need not
extend to intermediate parameter values. A common orthogonal
transformation of the $p$ variables leaves $G$ unchanged.
For skewed factor scores, rotating the eigenvectors of $A$ while
keeping the law of $Z$ fixed can change the law of $ZAZ^{\mathrm T}$.
Under the uniform gamma
conditions above, calibration preserves limiting power if
$|\mathcal F|=o(N_0)$
and all candidates satisfy the same bounds (Supplementary \S4.5).

\section{Numerical comparisons}
\subsection{Gaussian samples with unequal covariance matrices}
Throughout this section we report rejection percentages at nominal
level $0.05$. Within each comparison we use the same samples and,
for tests with the same randomization scheme, the same reference
directions.

We first take $n_1=n_2=d=40$, $p=64d^2$,
$\Sigma_1=\operatorname{diag}(\rho I_r,3I_{p-r})/2$ and
$\Sigma_2=\operatorname{diag}(3\rho I_r,I_{p-r})/2$. Thus
$\Omega=\operatorname{diag}(\rho I_r,I_{p-r})$. The shift is along
one background coordinate, with $\theta=\omega/\sqrt{2(p-r)}$.

To isolate the effect of the weights, we compared \eqref{eq:signed}
with ordinary projection, replacing $\mu_j^- -t_-$ by $\mu_j^-$
in every direction. Both tests used the same rank selected with
$K=8$, the same centring and the same $B=199$ random directions.
Selection and calibration use the whole Gram matrix in both tests,
so the ordinary projection comparison does not measure the bound in
Theorem~\ref{thm:limit}. We also used signed weights with $k=r$,
the upper rank of $z^{\mathrm T} Gz$ and, for a known subspace, the upper
$\chi^2_{p-r}$ probability of $\|Y^{\mathrm T} e\|^2$.

\begin{table}[tbp]
\setlength{\tabcolsep}{1pt}
\tbl{Rejection percentages in 2000 Gaussian samples per design}{%
\begin{tabular*}{\linewidth}{@{}r@{\extracolsep{\fill}\hspace{7pt}}c@{\hspace{8pt}}rrrrr@{\hspace{8pt}}rrrrr@{\hspace{7pt}}rr@{}}
&&\multicolumn{5}{c}{Size (\%)}&\multicolumn{5}{c}{Power (\%) at $\theta=2$}&\multicolumn{2}{c}{Power difference}\\
$r$&$\rho/\sqrt p$&Raw&Ordinary&Fixed&Selected&Known&Raw&Ordinary&Fixed&Selected&Known&Estimate&s.e.\\[3pt]
1&0.5&5.30&5.10&5.25&5.20&5.00&52.30&53.30&59.60&59.40&62.85&6.10&0.77\\
1&1&5.40&5.15&4.90&4.90&5.15&31.95&36.50&59.90&59.90&63.25&23.40&1.13\\
1&2&4.70&4.75&4.75&4.75&4.80&14.15&17.45&58.15&58.15&62.30&40.70&1.22\\
1&320&5.15&4.90&5.60&5.60&5.70&5.25&6.25&59.95&59.95&62.90&53.70&1.22\\[3pt]
3&0.5&4.75&4.85&5.20&4.85&4.85&37.75&40.05&55.25&53.15&64.35&13.10&0.96\\
3&1&4.65&4.30&4.40&4.40&4.35&17.50&19.55&56.40&56.45&65.15&36.90&1.22\\
3&2&5.75&5.65&4.40&4.40&4.90&9.90&11.35&57.00&57.00&66.55&45.65&1.26\\
3&320&4.60&4.80&4.90&4.90&4.40&4.60&5.25&55.20&55.20&61.90&49.95&1.22\\
\end{tabular*}}\label{tab:normal}
\begin{tabnote}
Raw and Ordinary denote the tests based on the squared length and
ordinary projection. Fixed and Selected use signed weights at the true
and estimated ranks. Known uses the background coordinates alone.
The power difference (Selected minus Ordinary) and its paired Monte
Carlo standard error (s.e.) are in percentage points.
\end{tabnote}
\end{table}

With one principal variance $\rho=p$, the change of denominator
raised power from $6.25\%$ to $59.95\%$ (Table~\ref{tab:normal}).
With the subspace known, power was $62.90\%$. With three variances $\sqrt p/2$,
the selected rank was too small in $68.05\%$ of samples at $\theta=2$.
Using the true rank increased power by $2.10$ percentage points
(paired standard error $0.56$), leaving a further $9.10$ points
between this test and the known subspace. The Supplementary Material
compares joint estimation from all rows and examines the effect of
the upper limit on the rank.

We also held the estimation and calibration contrasts fixed as
in Corollary~\ref{cor:signedsplit}. With $n=320$, $p=n^2$,
$r=K=1$ and $\Sigma_i=I_p+p uu^{\mathrm T}$, ordinary and signed
projection gave powers of $7.35\%$ and $59.95\%$ at
$\omega=2\sqrt{2p}$. Both tests rejected in $4.73\%$ of the null samples.
Here ordinary projection estimates the direction from only
80 paired contrasts (Supplementary \S5.1).

Changing $K$ from eight to twelve for nine principal variances
of size $p$ raised power from $6.05\%$ to $42.70\%$. Even this
larger value was well below $62.75\%$ for a known subspace.
Variation in scale between subjects also affected the null rejection probability.
In two groups of 43
with $p=13\,771$ and one variance $p$, a coefficient of variation
of $0.10$ in the subjects' background variances reduced the null
rejection percentage for rotation from $5.30$ to $0.60$. Power
fell from $60.10\%$ to $25.80\%$, whereas $P^\dagger$ gave
$59.55\%$ and $59.30\%$ (Supplementary \S5).

\subsection{Moderate principal variances and variation in scale}
We generated paired differences from \eqref{eq:paired} with
$A=\rho I_r$, $C=I_{p-r}$ and independent standard normal entries
in $Z$ and $\mathsf E$. Independently, each $\sigma_i^2$ took values $0.7$
and $1.3$ with equal probabilities. As in the Gaussian comparison,
$\theta=\omega/\sqrt{2(p-r)}$ and the shift is in one background
coordinate. We used $L=499$ and 2000 samples for $d=40$, and
1000 for $d=80$. In the fixed-rank comparison we used the same
imputed matrix $M$, replacing its largest $r$ roots by $\ell_d$
at the final step only.

\begin{table}[tbp]
\setlength{\tabcolsep}{2pt}
\tbl{Rejection percentages for paired differences with $p=64d^2$}{%
\begin{tabular*}{\linewidth}{@{}r@{\extracolsep{\fill}}rc@{\hspace{10pt}}rrr@{\hspace{11pt}}rrr@{\hspace{10pt}}rr@{}}
&&&\multicolumn{3}{c}{Size (\%)}&\multicolumn{3}{c}{Power (\%) at $\theta=2$}&&\\
$d$&$r$&$\rho/\sqrt p$&Raw&Fixed&Selected&Raw&Fixed&Selected&$\widehat r<r$&s.e.\\[3pt]
40&0&--&4.75&4.75&4.75&61.95&61.95&61.95&0.00&0.00\\[3pt]
40&1&0.5&4.55&4.65&4.55&51.90&59.20&58.85&18.15&0.30\\
40&1&1&4.15&4.80&4.80&30.25&60.10&60.05&0.10&0.05\\
40&1&2&4.25&4.80&4.80&11.65&60.80&60.80&0.00&0.00\\
40&1&320&5.00&4.75&4.75&5.05&60.95&60.95&0.00&0.00\\[3pt]
40&3&0.5&4.95&5.05&5.20&37.30&55.20&53.85&80.95&0.71\\
40&3&1&4.60&4.65&4.65&17.40&56.25&56.30&1.80&0.09\\
40&3&2&4.35&5.50&5.50&8.80&56.20&56.20&0.00&0.00\\
40&3&320&4.70&5.55&5.55&4.70&55.95&55.95&0.00&0.00\\[3pt]
80&3&0.5&4.40&6.30&6.30&40.50&60.10&59.80&7.40&0.26\\
80&3&1&5.60&5.40&5.40&18.50&60.80&60.80&0.00&0.00\\
\end{tabular*}}\label{tab:moderate}
\begin{tabnote}
Raw denotes the unadjusted test. Fixed and Selected use $r$ and
$\widehat r$, respectively, in the final adjustment. The penultimate
column gives the percentage of samples with $\widehat r<r$ at $\theta=2$.
The final column gives the paired standard error (s.e.) of the power
difference (Selected minus Fixed), in percentage points.
\end{tabnote}
\end{table}
At $d=40$ with three variances $\sqrt p$ the unadjusted test
rejected in $17.40\%$ of samples under the alternative, compared
with $56.30\%$ after adjustment (Table~\ref{tab:moderate}).
Halving the variances led to underestimation of the dimension in
$80.95\%$ of samples. Yet using the true final rank increased power
by only $1.35$ percentage points (paired standard error $0.71$).
With one principal variance of $\sqrt p$ and $\theta=16$, the test
rejected in 29 of 2000 samples when the selected roots were set to
zero and in all 2000 when they were replaced by $\ell_d$.

\begin{figure}[tbp]
\centering
\describedfigure{\includegraphics[width=.98\linewidth]{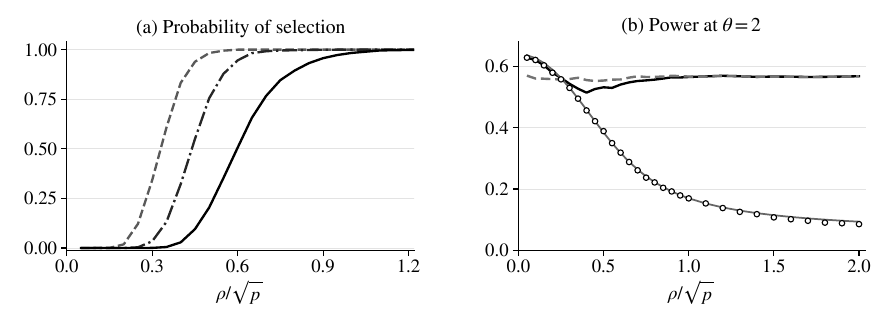}}{%
As the principal variances increase, the probability of selecting all three components approaches one. Unadjusted power falls, whereas power with estimated rank approaches that with rank fixed at three.}
\caption{Three principal variances of size $\rho$ with $d=40$,
$p=64d^2$ and $\theta=2$. Each point is based on 2000 samples with
common random numbers across values of $\rho$. In (a) the dashed,
dot-dashed and solid curves give the probabilities of selecting at
least one, two and three components, respectively. In (b) the thick
solid and dashed curves give power with the rank estimated and fixed
at three, respectively. Open circles give unadjusted power and the
thin solid curve its limit in \eqref{eq:rawlimit}.}\label{fig:moderate}
\end{figure}

Estimating the rank can give higher power than fixing it at its true value.
At $\rho=0.1\sqrt p$ in Fig.~\ref{fig:moderate}, no root was selected
in $99.95\%$ of samples. Power was $62.05\%$, compared with $56.00\%$
on removing three components. Supplementary \S5.2 gives an example
with unequal principal variances.

\subsection{Background variation and several moderate components}
We varied $\kappa=pV/(\tr C)^2$ by giving one tenth of the unshifted
background coordinates larger variances. We kept
$\theta=\omega/\sqrt{2V}$ fixed. At $d=40$ and $\kappa$ close to
eight, the mean estimated rank in the absence of principal components
was $11.88$ with the initial scale estimate and less than $0.01$ after
two updates. Power increased from $31.93\%$ to $61.00\%$. With three
principal variances of $\sqrt p$, power increased from $30.87\%$ to
$52.73\%$ (paired standard error of the difference $1.54$ points).
Using the lower endpoint $q_d/\sqrt2$ gave $56.87\%$.
The gain from updating was small for a spherical background.

\begin{table}[tbp]
\setlength{\tabcolsep}{1.5pt}
\tbl{Rejection percentages for several moderate principal variances with $C=I_{p-r}$}{%
\begin{tabular*}{\linewidth}{@{}r@{\extracolsep{\fill}}rcr@{\hspace{11pt}}rr@{\hspace{11pt}}rrrrr@{\hspace{9pt}}r@{}}
&&&&\multicolumn{2}{c}{Size (\%)}&\multicolumn{5}{c}{Power (\%) at $\theta=2$}&\\
$d$&$r$&$f$&$N$&High&Low&Raw&High&Low&Fixed&Background&s.e.\\[3pt]
40&9&1&2000&5.75&6.05&11.45&34.35&38.65&39.75&60.55&0.77\\
80&9&1&1200&5.58&5.58&13.17&53.08&53.17&53.17&61.58&0.08\\
160&9&1&1000&4.70&4.70&11.30&58.30&58.30&58.30&62.20&0.00\\[3pt]
40&6&0.5&2000&5.25&5.60&27.55&42.40&47.65&50.40&62.55&0.85\\
80&6&0.5&1200&5.42&5.42&29.83&56.83&58.00&57.92&63.50&0.61\\
160&6&0.5&1000&5.10&5.10&26.30&58.90&58.90&58.90&63.00&0.00\\[3pt]
40&6&$1/\sqrt{6}$&1500&5.13&5.33&35.47&43.53&47.93&49.87&61.13&1.00\\
80&6&$1/\sqrt{6}$&1200&4.67&4.75&34.83&52.75&57.33&57.58&64.92&0.95\\
160&6&$1/\sqrt{6}$&1000&5.20&5.20&35.00&57.60&57.50&57.50&61.60&0.10\\[3pt]
40&3&$1/\sqrt{3}$&1000&4.60&4.40&33.30&52.50&54.60&54.30&62.20&0.80\\
80&4&$1/\sqrt{4}$&1000&4.40&4.40&32.10&59.50&60.20&60.20&63.90&0.39\\
160&5&$1/\sqrt{5}$&1000&5.00&5.00&33.70&61.20&61.20&61.20&60.90&0.00\\
\end{tabular*}}\label{tab:many}
\begin{tabnote}
Here $f=\rho/\sqrt p$ and $N$ is the number of samples.
High and Low use cutoffs $q_d$ and $q_d/\sqrt2$, respectively.
Raw denotes the unadjusted test, Fixed uses the true final rank and
Background uses the background coordinates alone. The final column gives the
paired standard error (s.e.) of the power difference (Low minus High),
in percentage points.
\end{tabnote}
\end{table}

With nine variances $\sqrt p$ and $d=40$, the lower cutoff raised
power by $4.30$ points (Table~\ref{tab:many}). Even with the true
final rank, power fell short of that based on the background
coordinates alone by $20.80$, $8.42$ and $3.90$ percentage points
at $d=40,80,160$, respectively. The corresponding values of
$(r+1)g_d/\sqrt d$ were $4.29,3.31,2.52$. This ratio tends to
zero in Theorem~\ref{thm:pair} but gives no numerical bound on the loss.

\subsection{Skewness and several moderate components}
We first took standardized $\chi^2_1$ scores in the differences.
With six principal variances of $\sqrt p$ and $d=40$, the tests
based on $P^\dagger$, $P(q_d/\sqrt2)$ and $P_{\max}$ rejected
in $9.43\%$, $5.70\%$ and $4.92\%$ of null samples, respectively.
Their powers were $41.38\%$, $34.97\%$ and $31.70\%$.
At a common estimated size of $5\%$, the corresponding powers
were $25.35\%$, $32.54\%$ and $31.84\%$. Much of the apparent
advantage of the upper cutoff was due to overrejection.

For standardized gamma scores of shape $0.2$, with the same six
variances and $d=40$, the null rejection percentages in 8000
samples were $13.25$ for $P^\dagger$, $4.75$ for $P(q_d/3)$ and
$5.68$ for $P_{\rm b}$. At a common estimated size of $5\%$ their
powers were $21.92\%$, $28.40\%$ and $28.85\%$. Lowering the cutoff
for positive roots thus accounted for $6.48$ of the $6.93$ points
gained (paired standard error of the total gain $0.95$ points).
Bounding negative roots contributed little. With nine components
$P_{\rm b}$ still rejected in $6.03\%$ of null samples.
At $d=160$ with six components the size-adjusted powers of
$P^\dagger$ and $P_{\rm b}$ were $59.40\%$ and $56.85\%$
(standard error of the difference $1.83$ points).

These size-adjusted comparisons use the null law of each design.
For calibration over a specified family (\S4.3), we took $d=40$,
$r=3,6,9$ and a common principal variance of $\sqrt p/2$ or $\sqrt p$.
Over the six gamma laws the calibrated bounded test had null
rejection percentages from $3.40$ to $4.60$. With six variances
$\sqrt p$ its power was $25.98\%$, compared with $21.16\%$ for the
original score under the same calibration (Supplementary \S5.9).

Skewness of the observations need not imply skewness of the
differences. For three standardized Bernoulli factors of success
probability $0.05$, $P_{\max}$ rejected in $9.50\%$ of null
samples when the differences had these factors and in $4.20\%$
when two exchangeable subjects per pair had them.

\section{Whole-blood gene expression in cholangitis}\label{sec:blood}
\subsection{Comparison by colitis status}
Of the 220 patients with primary sclerosing cholangitis in GSE177044
\citep{Wacker2024PSC}, 43 had no ulcerative colitis and 177 had colitis.
We retained the 13\,771 genes with at least ten counts in at least 43
patients. For count $b$ and total count $N$ before filtering we used
$\log_2(1+10^6b/N)$.

After centring within groups, the coefficients of variation of squared
profile lengths were $0.387$ and $0.515$, respectively. In each group
both the mean and the centred Gram roots are preserved by rotations
of the rows fixing the constant vector. Under Gaussian sampling with
fixed genes, these rotations also preserve the distribution. None of
1999 independent Haar rotations per group gave as large a coefficient.
Since filtering used the data, we treat this as a diagnostic. It casts
doubt on Gaussian calibration, so we used sign changes within pairs.

We formed 43 disjoint pairs in each of 200 matchings, sampling
patients with colitis uniformly without replacement within ten
strata defined by sex and sequencing plate. Write $n_{ih}$ and
$\bar y_{ih}$ for the sample size and mean in group $i$ and stratum
$h$, with group 1 denoting patients without colitis. Averaged over all
possible matchings, the mean paired difference is
$\sum_h(n_{1h}/43)(\bar y_{1h}-\bar y_{2h})$. Equality of the marginal
means in \S1 implies neither a zero population contrast with these
weights nor symmetry of the paired differences.

We used 1999 common sign draws per matching
for $P^\dagger$, $P_{\max}$ and the unadjusted test based on $z^{\mathrm T} Gz$.
Updating the scale twice reduced the number of selected roots from
12--15 to 7--9. With $\widehat T$ the mean of the smallest 35 roots of
$G$, the dispersion estimate $\widehat\kappa=p\widehat V_2/\widehat T^2$
had median $5.63$ and quartiles $5.22$ and $6.08$. Trimming can depress
$\widehat T$ and inflate this measure of dispersion.

At $5\%$, $P^\dagger$, $P_{\max}$ and the unadjusted test rejected
for 11, eight and six matchings, respectively. Doubling the mean $p$-value and truncating
at one \citep{VovkWang2020} gave combined $p$-values of $0.813$,
$0.838$ and $0.585$ in the same order. We regard these comparisons as
descriptive. Combining dependent $p$-values requires valid
calibration for each matching, and matching alone cannot ensure
symmetry. For example, time since diagnosis of cholangitis was
$5.67$ years shorter for patients without colitis, on averaging
the complete-pair differences over the 200 matchings.

At these dimensions the power of a single paired comparison can
depend appreciably on the number of principal components. With eight
hypothetical normal factors of variance $20\sqrt p$ and $\kappa$ near $5.6$, $P^\dagger$ rejected in $43.00\%$ of
samples at $\theta=2$, compared with $5.12\%$ without adjustment and
$60.84\%$ using the background coordinates alone (Supplementary
Material). These probabilities concern a specified shift and one
pairing. The power of the combined test for colitis status is unknown.

\subsection{Sensitivity to the direction of an imposed shift}
We used a random subsample of 59 patients with colitis to estimate
the principal directions. We retained the 11\,795 genes with at least
ten counts in at least 30 of these profiles. On the same logarithmic
scale we estimated the covariance trace $T$ and the first nine
principal directions.
Let $v_1$ be the first direction and $v_\perp$ the unit vector obtained
by projecting independent random signs off all nine directions and
normalizing. Combining these 59 patients with the 43 without
colitis, we regressed each gene's expression on colitis status and
the ten stratum indicators. The normalized vector $v_c$ of colitis
coefficients had squared projection length $0.177$ on the
subspace spanned by the nine estimated directions.

We randomly allocated the remaining 118 patients with colitis to two
ordered groups of 59, pairing by position. We added
$\sqrt{2\omega/59}\,v$ to each profile in the first group. Each of
1000 allocations used 199 common sign draws for all shifts and all three
tests. Without a shift the design permits sign changes within pairs.
\begin{table}[htbp]
\setlength{\tabcolsep}{5pt}
\tbl{Rejection percentages at level $5\%$ in 1000 allocations of 118 profiles}{%
\begin{tabular*}{\linewidth}{@{}l@{\extracolsep{\fill}}rrrrr@{}}
Direction & $\omega/T$ & Unadjusted & $P^\dagger$ & $P_{\max}$ & s.e.\\[3pt]
None &0 &5.0 &5.4 &2.8 &1.00\\
$v_\perp$ &0.10 &6.3 &97.3 &97.1 &0.94\\
$v_c$ &0.10 &6.5 &88.1 &85.9 &1.31\\
$v_1$ &0.10 &10.2 &11.0 &7.2 &1.40\\[3pt]
$v_\perp$ &0.25 &11.8 &100.0 &100.0 &1.02\\
$v_c$ &0.25 &13.2 &100.0 &100.0 &1.07\\
$v_1$ &0.25 &19.4 &26.7 &20.4 &1.84\\
\end{tabular*}}\label{tab:psc31}
\begin{tabnote}
The last column gives the paired Monte Carlo standard error (s.e.) of
the difference in rejection percentages ($P^\dagger$ minus the unadjusted
test), in percentage points.
\end{tabnote}
\end{table}

At $\omega/T=0.10$, $P^\dagger$ increased the rejection percentage
by $91.0$ points along $v_\perp$, $81.6$ along $v_c$ and $0.8$ along
$v_1$ (Table~\ref{tab:psc31}). With $P_{\max}$ the gain along $v_c$
was $79.4$ points, with a loss of $3.0$ points along $v_1$.
These comparisons condition on the profiles and the subsample
used to estimate the directions. Even along $v_c$ we imposed the
shift, so the results do not estimate power against an actual
difference by colitis status.

\section{Discussion}
For $\Sigma_i=I_p+(p/r)UU^{\mathrm T}$, the loss of local power with
a single nonnegative quadratic form depends on both $rp/n^2$
and the shape of the null distribution. With one dominant
component, even the form of the optimal critical region can change.

Theorem~\ref{thm:limit} and Corollary~\ref{cor:signedsplit}
isolate the effect of nonnegativity. Both allow all the residuals
and one quadratic form in the mean contrast. For sufficiently small
ranks, negative weights recover the local power for known covariances.
Under normality we favour rotation, which uses all subjects in the
contrast and all paired residuals to estimate the weights.

For independent symmetric differences, $P^\dagger$ controls the
level in finite samples even when scales differ. We recommend
$P^\dagger$ in this case and use $P_{\max}$ and $P_{\rm b}$ to
assess sensitivity to the cutoff and to individual roots.
With skewed differences, finite-sample control requires further
information on the null law. At $d=40$ with six principal variances
of $\sqrt p$ and standardized gamma scores of shape $0.2$,
$P^\dagger$ rejected in $13.25\%$ of null samples at the nominal
$5\%$ level. With six or nine such components, lowering the cutoff
for positive roots accounted for most of the gain in size-adjusted
power. Pairing unrelated
observations can reduce the sample size and need not yield symmetric
differences. Tests for orthogonal shifts may have little power against
differences along the leading directions.

\section*{Statement on AI use}
During the preparation of this work the author used OpenAI Codex
(GPT-6) and ChatGPT 6.3 Astra (OpenAI) in order to assist with the literature
review, theoretical derivations and checks, simulation design and
implementation, data analysis and revision of the manuscript.
The author takes full responsibility for the content of the publication.

\section*{Acknowledgements}
This research received no specific grant. The author declares no competing interests.

\section*{Data availability}
The gene expression data are publicly available
from the Gene Expression Omnibus under accession number GSE177044.
The computer code used to obtain the numerical results is available
from the author upon reasonable request.

\section*{Supplementary material}
The supplementary material contains proofs
and further numerical comparisons.

\begingroup
\appendix
\small
\renewcommand{\theHequation}{Appendix.\arabic{equation}}
\renewcommand{\theequation}{A\arabic{equation}}
\section{Proof of the power bound}
\begin{proof}[Proof of Theorem~\ref{thm:limit}]
Let $\sigma=\sigma_{n,r}$ and let $P$ project off the residual
span. A Schur complement gives
$\lambda_{\rm s}\gamma_n U^{\mathrm T} PU=\xi_n\{I_r+\ops(1)\}$
in operator norm (Supplementary \S2.2).
The same relation holds with $n_0=o(n)$ pairs reserved. Of the
nonzero roots of $P\Omega P$, $r$ equal
$\beta_n+\xi_n\{1+\ops(1)\}$ and the rest equal $\beta_n$.
Given the residuals used for projection, the conditional null law of
$\{X^{\mathrm T} PX-\tr(P\Omega)\}/(\sqrt2\,\sigma)$ converges in probability
to the law of $W$. Since $s^{\mathrm T} Ps=\omega\{1+\ops(1)\}$ and
$s^{\mathrm T} P\Omega Ps=\opb(\omega)$, the empirical distribution
from the reserved pairs gives the power assertion in \S2.2.

For the converse take $U$ uniform and $s$ conditionally uniform
on the specified sphere given $U$. Choose $A$ from $R$ and condition
on $R,U$. For $A\ne0$ normalize $\tr A=p$. Write $\lambda_j$ for the
decreasing roots of $\Omega^{1/2}A\Omega^{1/2}$ and $V^2=\sum_j\lambda_j^2$.
For $V>M\sigma$, the noncentral chi-squared representation and
Supplementary \S1.1 bound the conditional total variation distance
between the mixture and the null by $O(M^{-1/2})$.

Given $R$ and $(I_p-P)U$, the orientation of $PU$ is uniform in
the residual complement. Since $V\ge\beta_n\|A\|_F$, we may first
work on the larger $R$-measurable event $0<\|A\|_F\le M\sigma/\beta_n$
without conditioning on $V$. The restriction of
$A$ to that complement loses at most $\sqrt n\|A\|_F=o(p)$ in
trace. Projecting off the columns of $A^{1/2}(I_p-P)U$ costs at most
$\sqrt r\|A\|_F$ more. Concentration of quadratic forms on the
sphere and the variational principle, followed by restriction to
$0<V\le M\sigma$, give for each fixed $M>0$
\[
 \mathbf 1_{\{0<V\le M\sigma\}}
 \sum_{j=1}^r(\xi_n-\lambda_j)_+^2=\ops(\sigma^2).
\]
Thus on $0<V\le M\sigma$, apart from a set of probability $o(1)$,
the sum is at most $\epsilon_n\sigma^2$ for some deterministic
$\epsilon_n\downarrow0$. Along any sequence satisfying both bounds,
$\sum_j\lambda_j=p\beta_n+O(\sqrt r\,V)$. Pass to a subsequence
with $V/\sigma\to v$ and $\lambda_j/\sigma\to t_j$ for each fixed $j$.
The centred, scaled null form has limit
\[
 \left(v^2-\sum_jt_j^2\right)^{1/2}Z+
 2^{-1/2}\sum_jt_j(\chi^2_{1,j}-1)
\]
with independent summands. For fixed $r$ the first $r$ limits $t_j$
dominate $b_*/\sqrt r$, and Cauchy--Schwarz applied to the remaining
trace gives normal variance at least $1-b_*^2$. For growing $r$, the roots beyond $r$ give the same lower bound.
For fixed $k$, the spectral bound gives
$\liminf_n\sum_{k<j\le r}\lambda_j^2/\sigma^2\ge b_*^2$. Thus the normal
variance is at least one.

By the ratio of Laplace transforms, increasing a chi-squared
scale amounts to adding independent noise. Each limit is therefore
a convolution of the law of $W$ with another probability measure.
The translation bound gives convergence in total variation. Under
the mixture the independent increment in the noncentral chi-squared
representation converges in probability to $h$ on this scale, giving
the same convolution with $W+h$.

For each $c\ge0$ a common convolution cannot increase the supremum
of power minus $c$ times size. The subsequence argument gives this
bound up to a uniform $o(1)$ on the indicated set. Average over
$(R,U)$, let $M\to\infty$ and take the infimum over $c\ge0$.
The Neyman--Pearson lemma gives the upper bound in \eqref{eq:envelope}.
\end{proof}

{\fontsize{9}{10.4}\selectfont

}

\clearpage
\endgroup
\makeatletter
\@removefromreset{equation}{section}
\setcounter{section}{0}
\setcounter{subsection}{0}
\setcounter{equation}{0}
\setcounter{table}{0}
\setcounter{figure}{0}
\renewcommand{\thesection}{\arabic{section}}
\renewcommand{\theequation}{S\arabic{equation}}
\renewcommand{\thetable}{S\arabic{table}}
\renewcommand{\thefigure}{S\arabic{figure}}
\renewcommand{\theHsection}{supp.\arabic{section}}
\renewcommand{\theHsubsection}{\theHsection.\arabic{subsection}}
\renewcommand{\theHequation}{supp.\arabic{equation}}
\renewcommand{\theHtable}{supp.\arabic{table}}
\renewcommand{\theHfigure}{supp.\arabic{figure}}
\normalsize
\pdfbookmark[0]{Supplementary material}{suppstart}
\preprinttitle{Supplementary material for\\[3pt]\@title}
\makeatother
\section{Two bounds for quadratic forms}
\subsection{Translation of a weighted sum of squares}
Let $W_0=\sum_j w_j(Z_j^2-1)$, where
$\sum_jw_j^2=1$, the $w_j$ are nonnegative and the $Z_j$ are
independent standard normals. The total variation distance between
the laws of $W_0$ and $W_0+t$ is at most $C\sqrt{|t|}$, by
\citet[Corollary~4.2]{Kosov2018} applied to a polynomial of degree
two and variance two under Gaussian measure. We give a direct proof.
It suffices to consider $0<t\le1$. If some $w_j\ge1/3$, convolution contracts total variation and the density of $w_j Z_j^2$ decreases on the positive half-line. The distance is thus at most $\prb(w_j Z_j^2\le t)\le C_2\sqrt t$. Otherwise, concavity of $x\mapsto\log(1+4z^2x)$ on $[0,1/9]$ gives
\[
 |\E\{\exp(\mathrm i zW_0)\}|
 =\prod_j(1+4z^2w_j^2)^{-1/4}
 \le(1+4z^2/9)^{-9/4}.
\]
Fourier inversion gives a density with uniformly bounded derivative, since the upper bound times $|z|$ is integrable. On $[-t^{-1/3},t^{-1/3}]$ the integral of the absolute difference between the densities of $W_0$ and $W_0+t$ is therefore at most $C_3 t^{2/3}$. Their tail probabilities outside this interval are of the same order by the second moment bound $\E\{(W_0+t)^2\}=2+t^2$. This proves the translation bound.

\subsection{The expected trace ratio}
In model (2) of the paper take $r=1$, $U=u$, $\lambda_{\rm s}=p$,
$n_i\ge2$ and $n_i/n\ge\epsilon>0$ for $i=1,2$. Then
$\gamma_n\ge\epsilon(\gamma_1+\gamma_2)>0$.
For $A=A(R)\succeq0$ put $f_A=\|A\|_F$ and
$V_A=\|\Omega^{1/2}A\Omega^{1/2}\|_F$, where
$\Omega=\beta_n I_p+p\gamma_n uu^{\mathrm T}$.
Thus $V_A\ge\max(\beta_n f_A,p\gamma_n u^{\mathrm T} Au)$.
Under the uniform prior on $u$ we show that
$\E(\tr A/V_A)\le C_4\min(\sqrt p,n)$, taking $0/0=0$.
The first bound follows from $\operatorname{tr}A\le\sqrt p f_A$. For the second, on $\operatorname{tr}A\le4nf_A$ the ratio is at most $4n/\beta_n$. It remains to consider $\operatorname{tr}A>4nf_A$, which requires $p>16n^2$.

Let $\mathcal V$ be the column space of $R$, $P$ the projection onto $\mathcal V^\perp$ and $m_R=p-n+2=\dim(\mathcal V^\perp)$ almost surely. Write $u=x+\sqrt\zeta\,q$ with $x=(I-P)u$ and $\zeta=1-\|x\|^2$. The event $\zeta=0$ has probability zero since $R$ has a density for each $u$. Conditional on $R,x$, $q$ is uniform on the unit sphere in $\mathcal V^\perp$. In fact the likelihood of $R$ given $u$ depends on $u$ only through $R^{\mathrm T} u$ and the prior is uniform.

Let $Q$ project onto the span of $A^{1/2}x$, taking $Q=0$ when this vector vanishes, and let $H_R$ denote the restriction of $PA^{1/2}(I-Q)A^{1/2}P$ to $\mathcal V^\perp$. Projecting $A^{1/2}u$ off $A^{1/2}x$ gives
\[
 u^{\mathrm T} Au\ge\zeta q^{\mathrm T} H_Rq,\qquad
 0\preceq H_R\preceq f_A I_{m_R},\qquad
 \operatorname{tr}H_R\ge\operatorname{tr}A-(\sqrt{n-2}+1)f_A .
\]
For the trace bound, removal of $\mathcal V$ costs at most $\|I-P\|_F f_A$, and subtraction of the term involving $Q$ costs at most $\|A\|_{\rm op}\le f_A$. For $g\sim N_{m_R}(0,I_{m_R})$, independence of direction and length, followed by integration of the Laplace transform, gives
\begin{align*}
 \E\{(q^{\mathrm T} H_R q)^{-1}\mid R,x\}
 &=(m_R-2)\E_g\{(g^{\mathrm T} H_Rg)^{-1}\}\\
 &=(m_R-2)\int_0^\infty\prod_j(1+2t\lambda_j(H_R))^{-1/2}\,dt\\
 &\le\frac{m_R-2}{\operatorname{tr}H_R-2f_A}
 \le\frac{2m_R}{\operatorname{tr}A}.
\end{align*}
Indeed concavity of $\log(1+2ty)$ on $[0,f_A]$ bounds the integrand by $(1+2tf_A)^{-\operatorname{tr}H_R/(2f_A)}$, and the trace assumption gives $\operatorname{tr}H_R-2f_A\ge\operatorname{tr}A/2$. Thus on $\operatorname{tr}A>4nf_A$ the conditional expectation of $\operatorname{tr}A/V_A$ is at most $2m_R/(p\gamma_n\zeta)$.

To evaluate $\E(\zeta^{-1})$, fix $u$, rotate it to the first axis and divide each residual column from group $i$ by $\sqrt{\beta_i}$, leaving its span unchanged. The first row $z^{\mathrm T}$ has independent normal entries of variances $1+p\gamma_i/\beta_i$. The remaining $(p-1)\times(n-2)$ matrix $N_R$ has independent standard normal entries and is independent of $z$. The projection formula gives
\[
 \zeta=1-z^{\mathrm T}(N_R^{\mathrm T} N_R+zz^{\mathrm T})^{-1}z
      =\{1+z^{\mathrm T}(N_R^{\mathrm T} N_R)^{-1}z\}^{-1}.
\]
Given $z$, the quadratic form in the last expression has law $\|z\|^2/\chi^2_{m_R}$. To see this, rotate $z$ to the first coordinate and take the Schur complement of the Gram matrix of the last $n-3$ columns of the rotated $N_R$. The squared residual length of its first column then has $p-1-(n-3)=m_R$ degrees of freedom. Hence
\[
 \E(\zeta^{-1})=1+
 \frac{\sum_i(n_i-1)(1+p\gamma_i/\beta_i)}{p-n}\le C_5 n ,
\]
using $p>16n^2$. This proves the trace bound.

\subsection{The finite-sample bound}
Let $r=1$, $U=u$, $\lambda_{\rm s}=p$ and $n_i/n\ge\epsilon>0$.
Then $\sigma_{n,1}\asymp\Delta_n=\max(\sqrt p,p/n)$.
Write $P^A_{u,s}$ for the law of $(R,T_A)$, $\omega_{\mathcal U}$
for uniform measure on ordered orthonormal pairs $(u,v)$ in $\R^p$ and
$d_{\rm TV}(P,Q)=\sup_E|P(E)-Q(E)|$.

For the model (2) and the class of tests of \S2.1 of the paper
take $p\ge2$, $n_i\ge2$, $n_i/n\ge\epsilon>0$, any such weight,
$b\in\R$ and $\rho\ge0$. Then
\[
 \int d_{\rm TV}\bigl(P^A_{u,bu+\rho v},P^A_{u,0}\bigr)
 \,d\omega_{\mathcal U}(u,v)
 \le C_1\left(\frac{|b|}{\sqrt p}+\frac{\rho}{\sqrt{\Delta_n}}\right).
\]
The constant depends only on $\epsilon,\beta_i,\gamma_i$.
For an equivariant weight $A(OR)=OA(R)O^{\mathrm T}$ for every orthogonal
$O$, the bound holds at every pair.

\begin{proof}
Write $\beta_n=\sum_i a_i\beta_i$ and $\gamma_n=\sum_i a_i\gamma_i$. For fixed $u$, $X$ is independent of $R$ and has covariance $\Omega=\beta_n I_p+p\gamma_n uu^{\mathrm T}$. Given $R$, put
\[
 f_A=\|A\|_F,\qquad V_A=\|\Omega^{1/2}A\Omega^{1/2}\|_F.
\]
If $V_A=0$, then $A=0$ and $T_A$ is constant. Ratios with denominator $V_A$ are taken to be zero in this case.

We first bound the effect of translation on the null law. For independent standard normals $Z_j$, let $W_0=\sum_j w_j(Z_j^2-1)$ with $w_j\ge0$ and $\sum_j w_j^2=1$. Uniformly in the weights,
\[
 d_{\rm TV}\{\mathcal L(W_0),\mathcal L(W_0+t)\}\le C_7\sqrt t,\qquad t\ge0.
\]
A large weight gives this bound by convolution with a multiple of
$\chi_1^2$. If all weights are small, Fourier inversion gives a
density with uniformly bounded derivative. Details are in \S1.1.

For $V_A>0$ diagonalize $\Omega^{1/2}A\Omega^{1/2}/V_A$ with eigenvalues $w_j$ and write $(\eta_j)$ for the coordinates of $\Omega^{-1/2}s$ in this eigenbasis. Conditional on $R$ for fixed $u$, the null law of $T_A/V_A-\sum_jw_j$ is that of $W_0$. Under the alternative its law is that of $W_0+U_0$, where $U_0\ge0$ is independent of $W_0$ and has conditional mean
$\sum_jw_j\eta_j^2=s^{\mathrm T} As/V_A$.
Indeed $(Z_j+\eta_j)^2$ has the law of a central $\chi^2_1$ plus a sum of $N_j$ independent central $\chi^2_2$ variables, with $N_j$ Poisson of mean $\eta_j^2/2$. The equality follows by multiplying moment generating functions, taking the Poisson counts and all chi-squared variables independent. Mixing the translation bound over $U_0$, integrating over the common residual law and applying Jensen's inequality bounds the integrated distance in the proposition by
\[
 C_7\{\E(s^{\mathrm T} As/V_A)\}^{1/2},
\]
where the expectation now includes $(u,v)\sim\omega_{\mathcal U}$ and $s=bu+\rho v$.

Expansion of the squared Frobenius norm gives
\[
 V_A^2=\beta_n^2 f_A^2+2\beta_n p\gamma_n\|Au\|^2+
             (p\gamma_n u^{\mathrm T} Au)^2 .
\]
In particular $V_A\ge\beta_n f_A$ and $V_A\ge p\gamma_n u^{\mathrm T} Au$. We claim that
\[
 \E\{\operatorname{tr}A/V_A\}\le C_4\min(\sqrt p,n).
\]
The $\sqrt p$ bound follows by Cauchy--Schwarz. For the other
bound we need only consider $\tr A>4nf_A$. Under the uniform
prior, conditional on $R$ and the projection of $u$ onto the span
of $R$, the residual component of $u$ has uniform direction in
its complement. Write $\zeta$ for its squared length. Integrating
over that direction bounds the conditional expectation of
$\tr A/V_A$ by $2(p-n+2)/(p\gamma_n\zeta)$. The residual geometry
gives $\E(\zeta^{-1})=O(n)$. Section~1.2 supplies both calculations.

Finally, given $R,u$, $v$ is uniform on the unit sphere in $u^\perp$. The mixed term averages to zero. Since $\beta_n$ and $\gamma_n$ are bounded away from zero,
\[
 \E(s^{\mathrm T} As/V_A)
 \le\frac{b^2}{p\gamma_n}+\frac{\rho^2}{p-1}\E\{\operatorname{tr}(A)/V_A\}
 \le C_6\left\{\frac{b^2}{p}+\frac{\rho^2}{\max(\sqrt p,p/n)}\right\}.
\]
Taking square roots proves the bound with $C_1=C_7\sqrt{C_6}$. For an equivariant weight a simultaneous rotation sends $(R,T_A)$ to $(OR,T_A)$, a measurable bijection. The distance is then constant over ordered orthonormal pairs. For an arbitrary weight the infimum of power is bounded by average power under $\omega_{\mathcal U}$, which is at most the average null rejection probability plus the integrated distance.
\end{proof}

\section{Power of quadratic forms}
\subsection{The power bound with unequal covariance matrices}
We allow the two principal subspaces to differ. Let the columns
of $U$ be an orthonormal basis for their joint span. In place of
(2) we consider
\[
 \Sigma_i=\beta_i I_p+\lambda_{\rm s} U\Gamma_i U^{\mathrm T}
 \quad(i=1,2),\qquad
 \Omega=\beta_n I_p+\lambda_{\rm s} U\Gamma U^{\mathrm T},\quad
 \Gamma=\sum_i a_i\Gamma_i .
\]
The symmetric $r\times r$ matrices $\Gamma_i$ may vary with $n$,
are nonnegative definite and have bounded norms. We assume
$\Gamma_1+\Gamma_2\succeq cI_r$ for some fixed $c>0$.
A direction may occur in just one sample, and $\Gamma_1$ and
$\Gamma_2$ need not commute. As in Theorem~1, $U$ is unknown,
$U^{\mathrm T} s=0$, $n\to\infty$, $n_i/n\to\pi_i>0$, $n=o(p)$,
$r=o(n)$ and $r\to r_0\in\{1,2,\ldots,\infty\}$.

The amount of excess variance left after projection depends on
the numbers of residual contrasts in the two samples. Define
\[
 J_n=\sum_i(n_i/n)\Gamma_i/\beta_i,\qquad
 M_n=(I_r+n\lambda_{\rm s} J_n/p)^{-1}.
\]
Write $\xi_{1,n}\ge\cdots\ge\xi_{r,n}$ for the roots of
$\lambda_{\rm s}\Gamma^{1/2} M_n\Gamma^{1/2}$. In this proof let
\[
 \sigma^2=p\beta_n^2+\sum_{j=1}^r\xi_{j,n}^2,\qquad
 a=\lim\beta_n\sqrt p/\sigma,\qquad
 b_j=\lim\xi_{j,n}/\sigma\quad (r_0<\infty).
\]
Assume these limits exist, passing to subsequences as necessary.
Both $J_n$ and $\Gamma$ have eigenvalues bounded above and away from
zero. The $\xi_{j,n}$ are therefore uniformly comparable to
$\lambda_{\rm s}/(1+n\lambda_{\rm s}/p)$. In particular
\[
 \sigma=O(\sqrt p+p\sqrt r/n),\qquad \sqrt n\,\sigma=o(p).
\]
For $r\to\infty$ the largest $\xi_{j,n}/\sigma$ is $O(r^{-1/2})$.
For $\omega/(\sqrt2\,\sigma)\to h<\infty$ we shall prove that
$\mathcal P_n(\omega)\to\mathcal E_\alpha(W,h)$ with
\[
 W=\begin{cases}
 a Z+2^{-1/2}\sum_{j=1}^{r_0} b_j(\mathcal X_j-1), & r_0<\infty,\\
 Z, & r_0=\infty,
 \end{cases}
\]
where $Z$ is standard normal and $(\mathcal X_j)_{j\ge1}$ is an
independent sequence of $\chi^2_1$ variables independent of $Z$.
In the first case
$a^2+\sum_j b_j^2=1$. For $\Gamma_i=\gamma_i I_r$ all the roots
are $\xi_n$ of the paper, giving (3).

We first obtain the limiting null and alternative distributions
for a residual projection. To show that its maximum power cannot
be improved, we bound the leading eigenvalues for an arbitrary
weight matrix in \S2.3. Section~2.4 then shows how these bounds
imply a power comparison for all measurable rejection regions.

\subsection{Projection off the residual span}
We may use all the residual contrasts for projection or reserve
$n_0=o(n)$ pairs for calibration. Accordingly let $m_i=n_i-1$ or
$m_i=n_i-1-n_0$ and let $P$ project onto the orthogonal complement
of the span of the $\ell=m_1+m_2$ contrasts used for projection.
The diagonal entries of $K_U=U^{\mathrm T} P U$ are the squared
lengths of the projected basis vectors.

We work in coordinates with first $r$ axes given by $U$.
Dividing each residual column from sample $i$ by $\sqrt{\beta_i}$
leaves $P$ unchanged. Denote the first $r$ rows of the resulting matrix by $F$
and the remaining $p-r$ rows by $N_R$. The entries of $N_R$ are
independent standard normals, independent of $F$. The matrix
inversion lemma gives
\[
 K_U=I_r-F(F^{\mathrm T} F+N_R^{\mathrm T} N_R)^{-1}F^{\mathrm T}
     =\{I_r+F(N_R^{\mathrm T} N_R)^{-1}F^{\mathrm T}\}^{-1}.
\]
We claim that
\[
 \|M_n^{-1/2}K_U M_n^{-1/2}-I_r\|_{\op}=o_{\rm P}(1).
\]
Indeed $N_R^{\mathrm T} N_R/p=I_\ell+o_{\rm P}(1)$ in operator norm.
Within group $i$, the columns of $F$ have covariance
$B_i=I_r+\lambda_{\rm s}\Gamma_i/\beta_i$. After multiplication by
$B_i^{-1/2}$ their empirical second moment is $I_r+o_{\rm P}(1)$
in the same norm. For both assertions apply the chi-squared tail
bound $2\exp(-c'kt^2)$ for a relative departure $0<t<1$ with $k$
degrees of freedom to a $1/4$-net of a sphere of dimension $o(k)$.
The net has at most $9^{o(k)}$ elements. It follows in quadratic
form order that $I_r+F(N_R^{\mathrm T} N_R)^{-1}F^{\mathrm T}$ lies between
$1\pm o_{\rm P}(1)$ times $I_r+\sum_i m_iB_i/p$. Put
$\varepsilon_n=\max_i\{(n_i-m_i)/n_i\}=o(1)$. Since each
$\Gamma_i$ is nonnegative definite,
\[
 0\preceq\frac{\lambda_{\rm s}}p
       \sum_i(n_i-m_i)\frac{\Gamma_i}{\beta_i}
 \preceq\varepsilon_n(M_n^{-1}-I_r).
\]
Also $(\ell/p)I_r\preceq(n/p)M_n^{-1}$. Thus
\[
 (1-\varepsilon_n)M_n^{-1}
 \preceq I_r+\sum_i m_i B_i/p
 \preceq(1+n/p)M_n^{-1}.
\]
The relative errors tend to zero even if $\lambda_{\rm s}$ is
unbounded. Inversion reverses these inequalities and gives the claim
without simultaneous diagonalization of the $\Gamma_i$.

On the range of $P$ there are $p-\ell-r$ roots of $P\Omega P$ equal
to $\beta_n$. The others are $\beta_n$ plus the roots of
$\lambda_{\rm s}\Gamma^{1/2}K_U\Gamma^{1/2}$, which equal
$\xi_{j,n}\{1+o_{\rm P}(1)\}$ uniformly in $j$.
Consequently, under the null hypothesis, for each $x\in\R$,
\[
 \prb_0\left\{\left.
 \frac{X^{\mathrm T} PX-\tr(P\Omega)}{\sqrt2\,\sigma}\le x
 \,\right|\,P\right\}=F_W(x)+\ops(1),
\]
where $F_W$ is the distribution function of $W$. For fixed $r$
the $p-\ell-r$ equal eigenvalues give the normal term by the
chi-squared central limit theorem. The remaining $r$ terms
converge separately. For $r\to\infty$ the largest weight divided
by $\sigma$ tends to zero and the sum of the squared ratios tends
to one, so the fourth moment condition suffices.

For $U^{\mathrm T} s=0$, invariance under rotations fixing $U$ gives
\[
 \E\{s^{\mathrm T}(I_p-P)s\}\le \ell\omega/(p-r),\qquad
 \E(\|U^{\mathrm T} Ps\|^2)\le
 \frac{\omega}{p-r}\E\{\tr(K_U-K_U^2)\}.
\]
Even for unbounded $\lambda_{\rm s}$, on events with probability tending to
one we have $\lambda_{\rm s}\|K_U\|_{\op}\le C p/n$ by the claim above.
These events are rotation invariant. Applying the second bound with
their indicators shows that $\lambda_{\rm s}\|U^{\mathrm T} Ps\|^2=O_{\rm P}(\omega r/n)$.
Consequently $s^{\mathrm T} Ps=\omega\{1+o_{\rm P}(1)\}$ and
$s^{\mathrm T} P\Omega Ps=O_{\rm P}(\omega)$. Writing $X=s+X_0$
gives
\[
 X^{\mathrm T} PX=X_0^{\mathrm T} PX_0+2s^{\mathrm T} PX_0+s^{\mathrm T} Ps .
\]
Given $P$, the middle term has mean zero and variance
$4s^{\mathrm T} P\Omega Ps=o_{\rm P}(\sigma^2)$ when $\omega=O(\sigma)$.
The last term divided by $\sqrt2\,\sigma$ tends to $h$ in probability.
The same centring and scaling as under the null thus give the
limit $W+h$.
Simultaneous rotation of $U$, $s$ and the observations leaves
the form unchanged. For any two admissible $(U,s)$ at the same
radius an orthogonal matrix carries one pair into the other.
Hence the distribution of the form at a given radius is the same
for all admissible pairs.

With $n_0\to\infty$ reserved pairs, the empirical distribution of
their centred and scaled forms converges uniformly in probability
to $F_W$, by conditional independence, a finite quantile grid and
continuity. The common random centring leaves the ranks unchanged.
It follows that $1-P_{\rm res}$ converges in distribution to $F_W(W+h)$.
Since $W$ has a positive density on the interior of its support,
which is either the line or a right half-line, the latter law is
absolutely continuous with respect to uniform measure.
For every $\epsilon>0$ the most powerful region on the probability
scale can thus be approximated by a finite union of intervals of
total length less than $\alpha$, losing at most $\epsilon$ in
power. For example, first reduce its measure slightly, then use
regularity of the two measures. Under the null, for $p>\ell$ the forms are conditionally
independent with the same continuous distribution given $P$.
Each rank therefore has probability $1/(n_0+1)$. Hence the rank rule has level at
most $\alpha$ for all large $n$. For smaller $n$ the rejection region may contain
at most $\lfloor\alpha(n_0+1)\rfloor$ ranks, with no rejection for a zero
projection. A diagonal argument gives an attaining sequence at each
specified local alternative. Indeed, for each $j$ take a region with loss
less than $1/j$ and choose increasing $n_j$ such that for all
$n\ge n_j$ its rank rule has size at most $\alpha$ and power
within $2/j$ of the bound. Use this rule for $n_j\le n<n_{j+1}$.
Null calibration uses no covariance parameters. The optimal choice
of intervals can depend on the parameters and the radius.
For $\omega/\sigma\to\infty$ the same bounds show that the observed
form diverges on this scale after centring, whereas the empirical
upper quantile is tight. This proves uniform consistency.

\subsection{A lower bound on the large eigenvalues of an arbitrary form}
For the upper bound take $U$ uniform on the set of orthonormal
$r$-frames and, given $U$, take $s$ uniform on the sphere of squared
radius $\omega$ in its complement. The minimum power is bounded above by the power averaged over
these choices. For an upper bound we may also allow the rejection
region to depend on $U$ once the weight $A=A(R)$ has been chosen.
The joint law of $(R,U)$ is the same under both hypotheses.

In the rest of the proof $P$ uses all $n-2$ residual contrasts.
If $A\ne0$, multiplying $T_A$ by $p/\tr A$ leaves the information
in $(R,T_A)$ unchanged, so we take $\tr A=p$. If $A=0$, the
conditional laws of $T_A$ coincide.

Write $\lambda_j$ for the decreasing eigenvalues of
$\Omega^{1/2}A\Omega^{1/2}$, equivalently of $A^{1/2}\Omega A^{1/2}$,
and put $V^2=\sum_j\lambda_j^2$. Thus $2V^2$ is the null variance
of $T_A$ given $(R,U)$. We compare the leading $r$ roots with the
excess variances $\xi_{j,n}$ from residual projection. For every
fixed $M>0$ we shall show that
\[
 \ind\{0<V\le M\sigma\}\sum_{j=1}^r(\xi_{j,n}-\lambda_j)_+^2
        =o_{\rm P}(\sigma^2).
\]
Here $x_+=\max(x,0)$. The bound allows some of the leading roots
to fall below $\xi_{j,n}$, provided the sum of squared shortfalls is
negligible relative to $\sigma^2$. Section~2.4 treats $V>M\sigma$
separately.

Since $A^{1/2}\Omega A^{1/2}\succeq\beta_n A$, we have
$V\ge\beta_n\|A\|_F$. We first work on the larger event
$\mathcal A_M=\{0<\|A\|_F\le M\sigma/\beta_n\}$.
This event is determined by $R$. Conditioning further on
$V\le M\sigma$ could change the distribution of the unobserved
part of $U$.

Let $U_0=(I_p-P)U$. Given $(R,U_0)$ we know
$K_U=I_r-U_0^{\mathrm T} U_0$, which is positive definite almost surely
for all large $n$ by the inverse formula in \S2.2.
The likelihood of $R$ depends on $U$ only through $U^{\mathrm T} R=U_0^{\mathrm T} R$.
Thus the conditional law of $U$ is invariant under rotations
fixing the residual span pointwise. These rotations act transitively
on the orthonormal $r$-frames in the range of $P$. Consequently
$Q=PU K_U^{-1/2}$ is conditionally uniform on those frames.

To bound $U^{\mathrm T} AU$ from below, let $\Pi_0$ project onto the
column space of $A^{1/2}U_0$. Since $U=U_0+QK_U^{1/2}$, we have
\[
 \begin{aligned}
 U^{\mathrm T} AU
 &\succeq U^{\mathrm T} A^{1/2}(I_p-\Pi_0)A^{1/2}U\\
 &=K_U^{1/2}Q^{\mathrm T} BQK_U^{1/2},
 \end{aligned}
\]
where $B$ is the restriction of $PA^{1/2}(I_p-\Pi_0)A^{1/2}P$
to the range of $P$. Given $(R,U_0)$ both $K_U$ and $B$ are fixed.
The projections $I_p-P$ and $\Pi_0$ have ranks at most $n-2$ and
$r$, respectively. By Cauchy--Schwarz,
\[
 p-(\sqrt{n-2}+\sqrt r)\|A\|_F\le\tr B\le p,\qquad
 \|B\|_F\le\|A\|_F .
\]

Put $m_R=p-n+2$. A diagonal entry of $Q^{\mathrm T} BQ$ has conditional
mean $\tr B/m_R$ and variance at most $2\|B\|_F^2/\{m_R(m_R+2)\}$.
For two distinct columns $q_i,q_j$, conditioning on $q_i$ gives
$\E\{(q_i^{\mathrm T} Bq_j)^2\mid R,U_0\}\le\|B\|_F^2/\{m_R(m_R-1)\}$.
Consequently the conditional expectation of
$r^{-1}\|Q^{\mathrm T} BQ-I_r\|_F^2$ is bounded by
\[
 \left(\frac{\tr B}{m_R}-1\right)^2+
 \left\{\frac{2}{m_R(m_R+2)}+
 \frac{r-1}{m_R(m_R-1)}\right\}\|B\|_F^2=o(1)
\]
uniformly on $\mathcal A_M$, since $\sqrt n\,\sigma=o(p)$
and $r=o(n)$. Conditional Markov's inequality gives
$\ind_{\mathcal A_M}\|Q^{\mathrm T} BQ-I_r\|_F=o_{\rm P}(\sqrt r)$.

For a rectangular matrix $L$, the positive roots of $LL^{\mathrm T}$ and
$L^{\mathrm T} L$ coincide with multiplicity. Apply this identity with
$L=\lambda_{\rm s}^{1/2}A^{1/2}U\Gamma^{1/2}$. The first $r$ roots of
$LL^{\mathrm T}$, including any zeros, are those of $L^{\mathrm T} L$. The
variational principle therefore gives, for $j\le r$,
\[
 \lambda_j\ge\lambda_j(L^{\mathrm T} L)\ge
 \lambda_j\{\lambda_{\rm s}\Gamma^{1/2}K_U^{1/2}Q^{\mathrm T} BQ
 K_U^{1/2}\Gamma^{1/2}\}.
\]
The Hoffman--Wielandt
inequality gives, on $\mathcal A_M$,
\[
 \sum_{j=1}^r(\xi_{j,n}-\lambda_j)_+^2\le
 \|\lambda_{\rm s}\Gamma^{1/2}
 (K_U^{1/2}Q^{\mathrm T} BQ K_U^{1/2}-M_n)\Gamma^{1/2}\|_F^2
 =o_{\rm P}(\sigma^2).
\]
To see the last equality, the norm before squaring is at most
\[
 \lambda_{\rm s}\|\Gamma\|_{\op}
 \{\|K_U\|_{\op}\|Q^{\mathrm T} BQ-I_r\|_F+
                     \sqrt r\,\|K_U-M_n\|_{\op}\}.
\]
By \S2.2, $\|K_U-M_n\|_{\op}=o_{\rm P}(\|M_n\|_{\op})$
and $\sqrt r\,\lambda_{\rm s}\|M_n\|_{\op}=O(\sigma)$ by the
comparability of the $\xi_{j,n}$.
Both terms after multiplication are therefore $o_{\rm P}(\sigma)$
on $\mathcal A_M$. Restricting to $0<V\le M\sigma$ proves the
claim for arbitrary residual-dependent weights.

\subsection{Comparison with a translation experiment}
Condition on $(R,U)$ and write $T=X^{\mathrm T} AX$. Let $P_0^T$ be its
conditional null law and $P_1^T$ its law after mixing over $s$.
The level constraint applies after averaging over the residuals.
To compare the conditional laws without imposing a conditional
level constraint, we consider the greatest possible difference
between power and $c$ times size. For two laws $P,Q$ and $c\ge0$
write
\[
 D_c(P,Q)=\sup_{0\le f\le1}\left(\int f\,dQ-c\int f\,dP\right).
\]
Here $f$ is the conditional probability of rejection. Applying the same
randomization under both laws cannot increase $D_c$, since
averaging a decision over that randomization gives a test based on
the original observation. Also, $D_c$ is continuous in total variation
in each argument. For bounded $V/\sigma$, we shall show that
the two laws along suitable subsequences converge after centring
and scaling to those of $W$ and $W+h$ convolved with a common law.

First consider forms with a large conditional variance. The conditional
version of the noncentral chi-squared argument in \S1.3 gives
\[
 d_{\rm TV}(P_0^T,P_1^T)
 \le C\{\omega p/((p-r)V)\}^{1/2}
\]
on nonzero forms, since $\E_s(s^{\mathrm T} As)\le\omega p/(p-r)$.
Thus on $V>M\sigma$ the two laws differ by at most $C'/\sqrt M$.
In particular $D_c$ there is at most $(1-c)_++C'/\sqrt M$.

For $0<V\le M\sigma$, \S2.3 gives a deterministic
$\epsilon_n\downarrow0$ such that, apart from a set of
probability $o(1)$,
\[
 \sum_{j=1}^r(\xi_{j,n}-\lambda_j)_+^2\le\epsilon_n\sigma^2.
\]
Consider any deterministic sequence of forms and orientations
satisfying these two bounds. We have
\[
 \tr(A\Omega)=p\beta_n+O(\sqrt r\,V)=p\beta_n+o(p),
\]
since the nonnegative rank-$r$ contribution is dominated by
$A^{1/2}\Omega A^{1/2}$. Pass to a subsequence along which
$V/\sigma\to v$ and $\lambda_j/\sigma\to t_j$ for each fixed $j$.
Then $\sum_jt_j^2\le v^2$. Under the null hypothesis,
$\{T-\tr(A\Omega)\}/(\sqrt2\,\sigma)$ converges in distribution to
\[
 L=\left(v^2-\sum_jt_j^2\right)^{1/2}Z+
         2^{-1/2}\sum_{j\ge1}t_j(\mathcal X_j-1).
\]
For a proof, retain the first $k$ terms and expand the logarithm
of the characteristic function of the remainder. At argument $z$
its quadratic term is $-z^2\sum_{j>k}\lambda_j^2/(2\sigma^2)$.
The absolute remainder for large $k$ is bounded by
$C_z M^2\lambda_{k+1}/\sigma\le C_z M^3/\sqrt{k+1}$.
Let $n$ and then $k$ tend to infinity. The displayed series converges
in mean square.

We next compare the variance of the normal term in $L$ with
that in $W$. For fixed $r_0$ the bound of \S2.3 gives $t_j\ge b_j$
for $j\le r_0$. For fixed $k\ge r_0$ the sum of the first $k$ roots
is at most $\sqrt k\,V=o(p)$. Hence
\[
 v^2-\sum_{j\le k}t_j^2
 =\lim_n\frac{\sum_{j>k}\lambda_j^2}{\sigma^2}
 \ge\lim_n\frac{(\sum_{j>k}\lambda_j)^2}{(p-k)\sigma^2}
 =a^2.
\]
Letting $k\to\infty$ gives the required variance bound.

When $r\to\infty$ the first $r$ roots sum
to at most $\sqrt r\,V=o(p)$. The same argument now gives
$\sum_{j>r}\lambda_j^2/\sigma^2\ge a^2-o(1)$.
For fixed $k$ a second contribution comes from $k<j\le r$.
Indeed
\[
 \left(\sum_{k<j\le r}\lambda_j^2\right)^{1/2}
 \ge \left(\sum_{k<j\le r}\xi_{j,n}^2\right)^{1/2}
      -\left\{\sum_{j\le r}(\xi_{j,n}-\lambda_j)_+^2\right\}^{1/2}.
\]
After division by $\sigma$, the right-hand side tends to
$\sqrt{1-a^2}$ since $\max_j\xi_{j,n}/\sigma\to0$.
Adding the two lower bounds for the disjoint sums of squares
gives $v^2-\sum_{j\le k}t_j^2\ge1$ for every $k$.
Thus $v^2-\sum_jt_j^2\ge1$.

In both cases $L$ has the law of $W$ plus independent noise.
For the normal part this follows by adding variances. For the
remaining terms, if $x>y>0$, the ratio of the Laplace transforms
of $x\mathcal X_1$ and $y\mathcal X_1$ at $z\ge0$ equals
\[
 \left(\frac{1+2yz}{1+2xz}\right)^{1/2}
 =\exp\left\{\int_0^\infty(e^{-zu}-1)
       \frac{e^{-u/(2x)}-e^{-u/(2y)}}{2u}\,du\right\}.
\]
The measure in the exponent is finite and nonnegative, giving the
Laplace transform of a compound Poisson variable. Subtracting the
means preserves the convolution statement. The cases $x=y$ and
$y=0$ are immediate.

To compare arbitrary measurable rejection regions we need convergence
in total variation. For this deterministic
sequence the centred forms belong to the second Wiener chaos and
$L$ is nondegenerate, so the result follows from \citet{NourdinPoly2013}.
For a direct argument, $v\ge1$ and \S1.1 give a uniform translation
bound $C|t|^{1/2}$ for the
standardized forms for all large $n$. Convolution with an independent
$N(0,\varepsilon^2)$ variable changes their laws by $O(\sqrt\varepsilon)$
in total variation. For fixed $\varepsilon$ the smoothed densities
converge pointwise, hence in $L^1$ by Scheff\'e's lemma. The limit
$L$ has a density and convolution approximates it in $L^1$ as
$\varepsilon$ decreases to zero.

Under the mixed alternative the same centred statistic converges
in total variation to $L+h$. To see this, the Poisson representation
in \S1.3 adds to a null draw an independent random variable
whose conditional mean and variance, given $s$, are $s^{\mathrm T} As$
and $4s^{\mathrm T} A\Omega As$. In the complement of $U$,
\[
 \E_s(s^{\mathrm T} As)=\frac{\omega\{p-\tr(U^{\mathrm T} AU)\}}{p-r}
                 =\omega\{1+o(1)\},\qquad
 \operatorname{var}_s(s^{\mathrm T} As)
       \le\frac{2\omega^2\|A\|_F^2}{(p-r)(p-r+2)}=o(\sigma^2).
\]
The approximation to the mean uses
$\tr(U^{\mathrm T} AU)\le\sqrt r\,\|A\|_F=o(p)$.
The bound $\tr(A\Omega A)\le V^2/\beta_n$ also gives
$\E_s(s^{\mathrm T} A\Omega As)\le\omega V^2/\{(p-r)\beta_n\}=o(\sigma^2)$.
Let $D_n$ denote the addition divided by $\sqrt2\,\sigma$. With
$R,U$ fixed, conditioning first on $s$ gives
\[
 \begin{aligned}
 \E\{(D_n-h)^2\mid R,U\}
  &=\left\{\frac{\E_s(s^{\mathrm T} As)}{\sqrt2\,\sigma}-h\right\}^2\\
  &\quad+\frac{\operatorname{var}_s(s^{\mathrm T} As)
       +4\E_s(s^{\mathrm T} A\Omega As)}{2\sigma^2}=o(1).
 \end{aligned}
\]
The squared bias tends to zero since $\omega/(\sqrt2\,\sigma)\to h$.
The two variance terms tend to zero by the preceding bounds.
Write $Q_n$ for the law of the centred and scaled null form and
take $L$ independent of $D_n$. Since the addition is independent of
the null draw, the standardized alternative law has total variation
distance from $\mathcal L(L+h)$ at most
\[
 d_{\rm TV}\{Q_n,\mathcal L(L)\}+
 \E[d_{\rm TV}\{\mathcal L(L+D_n\mid D_n),\mathcal L(L+h)\}].
\]
The second term tends to zero by $D_n\to h$ in probability,
translation continuity in $L^1$ and boundedness. This
argument includes $a=0$, since $L$ still has a density.

Thus along the chosen subsequence the limiting laws are those
of $L$ and $L+h$. They are obtained by adding the same independent
noise to $W$ and $W+h$, respectively. For fixed $c\ge0$ and $M>0$
this gives
\[
 \limsup_{n\to\infty}\E\{D_c(P_0^T,P_1^T)\}
 \le D_c\{\mathcal L(W),\mathcal L(W+h)\}+C'/\sqrt M .
\]
Indeed, a violation of the convolution bound by a fixed amount on
$0<V\le M\sigma$ outside the exceptional set would yield a deterministic
subsequence with a common convolution in the limit, a contradiction.
The exceptional set contributes $o(1)$. On $V>M\sigma$ use the bound
$(1-c)_++C'/\sqrt M$ and on the zero form use $(1-c)_+$.
The limiting experiment itself has $D_c\ge(1-c)_+$.

For each $n$ choose a test with minimum power at least
$\mathcal P_n(\omega)-1/n$. Its null rejection probability need
only be bounded by $\alpha$ after integration over $R$ for each
$U$. Integrating the conditional comparison against the common
law of $(R,U)$ bounds the minimum power by the prior average and gives
\[
 \mathcal P_n(\omega)-1/n\le c\alpha+\E\{D_c(P_0^T,P_1^T)\}.
\]
Taking the upper limit in $n$ at fixed $c,M$, then letting
$M\to\infty$ and finally minimizing over $c\ge0$, we obtain
\[
 \limsup_n\mathcal P_n(\omega)
 \le\inf_{c\ge0}\left[c\alpha+
 D_c\{\mathcal L(W),\mathcal L(W+h)\}\right]
 =\mathcal E_\alpha(W,h).
\]
The equality follows from the Neyman--Pearson lemma. The rank
construction of \S2.2 attains this bound, proving Theorem~1.

\subsection{Strict loss of power at the known-direction scale}
Take $\beta_i=\gamma_i=1$, $\lambda_{\rm s}=p/r$. Then $\xi_n=p/(n+r)$.
For $\omega/\sqrt{2p}\to\theta>0$ and $rp/n^2\to t<\infty$,
rescaling (3) gives the experiment with null variable
$W_t=Z+\sqrt t\,Z^{[r_0]}$ and additive shift $\theta$.
For $0\le t_1<t_2<\infty$ the law of $W_{t_2}$ is that of
$W_{t_1}$ plus independent noise with a density component positive
on a right half-line. This follows from the preceding Laplace
transform identity for finite $r_0$, and from normal convolution
otherwise. The density $f$ of $W_{t_1}$ is positive and real analytic
by Gaussian convolution. For each $c\ge0$ the function
$f(x-\theta)-cf(x)$ cannot vanish identically, by integration
and nonperiodicity. Thus the most powerful level-$\alpha$ decision
at $t_1$ is unique up to null sets and takes values zero and one.
If power were unchanged at $t_2$, averaging an optimal decision there
over the added noise would give this indicator almost everywhere.
At a point of acceptance and a point of rejection the decision at
$t_2$ would then have to be zero and one almost everywhere on two
overlapping half-lines. This is impossible. Finally
$Z^{[r_0]}$ has a density, so the translation by $\theta/\sqrt t$
vanishes in total variation as $t\to\infty$. For a sequence with
$rp/n^2\to\infty$ the same conclusion follows from (3) with $h=0$.

In the common covariance model above, take two groups and unit
tail eigenvalues in Theorem~2(i) of \citet{SuppWangXu2021}. With $m=n-2$,
the fraction of the limiting null variance due to the leading roots is
the limit of
$\{r(p-r)^2/m^2\}/\{p-r+r(p-r)^2/m^2\}$, namely $t/(1+t)$
for finite $t$. Thus, under their conditions, standardization gives
the law of $W_t/\sqrt{1+t}$. Their local power result additionally
requires $r\to\infty$ or $\sqrt{p-r}/m\to0$.
For $r=1$ and $p=n^2$ neither holds. The bound
$s^{\mathrm T} P\Omega Ps=O_{\rm P}(\omega)$ in \S2.2 controls the
cross term for orthogonal shifts in this case. For
$r=\lceil\log n\rceil$ and $p=\lfloor n^2/r\rfloor$,
their Corollary~2(ii) gives upper-tail power
$\Phi(\theta/\sqrt2-z_{1-\alpha})$ for orthogonal shifts,
which equals the bound in (3) for this sequence. The comparison
in \S2.4 is needed to bound the power of other weights and critical
regions.

\subsection{Sharpness of the finite-sample exponent}
Suppose $n\to\infty$, $n_i/n\to\pi_i>0$, $r=1$, $\lambda_{\rm s}=p$, $p/n^2\to\infty$ and
$\omega/\sqrt p\to c_1\in(0,\infty)$. The inequality in \S1.3 gives the upper
bound in the paper. For the reverse bound take $P$ from all $\ell=n-2$
residuals and set
\[
 S=\{X^{\mathrm T} PX-\beta_n(p-\ell-1)\}/\sqrt p,\qquad
 d_n=(\beta_n+p\gamma_n u^{\mathrm T} Pu)/\sqrt p .
\]
Under the null $S=B_n+d_nY$ where
$B_n=\beta_n\{\chi^2_{p-\ell-1}-(p-\ell-1)\}/\sqrt p$,
$Y\sim\chi^2_1$ and $d_n$ are independent. Here $B_n$ has a
nondegenerate normal limit and $d_n=O_{\rm P}(\sqrt p/n)$.

The law of $S$ is the same for every orientation at a given radius.
Mix the shift uniformly in $u^\perp$, and couple it to
$\sqrt{\omega/(p-1)}\,g$ by using the direction of a standard
normal $g$ in this complement. The expected distance between the
two shifts is $O(\sqrt{\omega/p})$ by the radial second moment.
The total variation error is of this order by the normal shift
bound. The new covariance is
$\Omega+\omega(I_p-uu^{\mathrm T})/(p-1)$. Replacing it by
$(1+\varepsilon_n)\Omega$, with
$\varepsilon_n=\omega/\{\beta_n(p-1)\}$, costs $O(\varepsilon_n)$
in total variation, since only one normal variance changes by
this relative amount. Neither replacement changes the residual law.
Thus under the alternative $S$ has, up to total variation error
$O(p^{-1/4})$, the law of
$(1+\varepsilon_n)S_0+\omega(p-\ell-1)/\{(p-1)\sqrt p\}$ for a
null draw $S_0$.
The increase in $\prb(S>0)$ is at least
$\prb(-c_1/2<S_0\le0)-O(p^{-1/4})$ for all large $n$.
The event
\[
 -c_1/2<B_n<-c_1/4,\qquad d_n\le C\sqrt p/n,\qquad
 Y<c_1 n/(4C\sqrt p)
\]
has probability bounded below by a positive multiple of
$(n^2/p)^{1/4}$ for sufficiently large fixed $C$.
The approximation error is of smaller order. The decision with
rejection probability
$\alpha+\min(\alpha,1-\alpha)\{\ind(S>0)-\prb_0(S>0)\}$
has level $\alpha$ for every $u$, as the null probability is
orientation invariant. Its power proves the asserted order.

\subsection{When an upper tail is most powerful}\label{sec:rankone}
We prove Corollary~1 for the equal increments in (2). When
$2\le r_0<\infty$, the $\chi^2_{r_0}$ and normal densities are both
log-concave. Log-concavity is preserved under translation, positive
rescaling and convolution. Thus for $r_0\ge2$ the likelihood ratio
for a positive translation is nondecreasing on the null support.
This also holds in the normal cases $b_*=0$ and $r_0=\infty$.

For a single component with $0<b_*<1$ we examine the shape
of the likelihood ratio directly. Put $a=\sqrt{1-b_*^2}$, $\lambda=a/(\sqrt2 b_*)$ and
\[
 g(x)=\int_0^\infty u^{-1/2}\exp\{-(x-u)^2/2\}\,du .
\]
Write
\[
 Y=\frac{W+b_*/\sqrt2}{a}=Z+\frac{\chi^2_1}{2\lambda},
 \qquad \Delta=\frac h a .
\]
The density $f$ of $Y$ is proportional to
$\int_0^\infty u^{-1/2}\exp\{-(y-u)^2/2-\lambda u\}\,du$.
Completing the square gives $f(y)\propto e^{-\lambda y}g(y-\lambda)$.
Hence, with $x=y-\lambda$,
\[
 \frac{f(y-\Delta)}{f(y)}
   = e^{\lambda\Delta}R(x),\qquad R(x)=\frac{g(x-\Delta)}{g(x)} .
\]
It suffices to order the observations by $R(x)$.

Integrating the derivative with respect to $u$ of
$u^{1/2}\exp\{-(x-u)^2/2\}$ gives
$g''+xg'+g/2=0$. We have $g'(x)>0$ for $x\le0$ and
$g(x)\sim(2\pi/x)^{1/2}$ as $x\to\infty$, by splitting the
integral at $x/2$ and using dominated convergence above that point.
At each stationary point $g''<0$, so there is a unique mode $m_g$.
For $\ell=g'/g$ we have
\[
 \ell'(x)=-1/2-\ell(x)\{x+\ell(x)\},\qquad
 x+\ell(x)=\frac{\int_0^\infty u^{1/2}e^{-(x-u)^2/2}\,du}{g(x)}>0 .
\]
Thus $\ell$ is strictly decreasing up to the mode.
It follows that $D(x)=\ell(x-\Delta)-\ell(x)$ is positive for
$x\le m_g+\Delta$, using the opposite signs on the two sides
of the mode. Beyond this point $R>1$ and $R\to1$. Since
$D=(\log R)'$ and $D'(x)=\Delta\ell(x)<0$ at every zero there,
$R$ increases to a unique maximum and then decreases to one.
As $x\to-\infty$ the bound $R(x)\le e^{x\Delta-\Delta^2/2}$
follows from the integrands.

Let $q$ be the upper $\alpha$ quantile of $Y-\lambda$.
If $R(q)\le1$, every value above $q$ has a likelihood ratio at least
as large as every value below it. If $R(q)>1$, the likelihood ratio
for sufficiently large $x$ is smaller than that for some $x<q$.
The upper tail is therefore most powerful precisely when $R(q)\le1$.
Otherwise the region of largest likelihood ratios is a bounded
interval of null mass $\alpha$. In particular, one
upper tail suffices for all shifts if and only if $q\le m_g$.
If $q>m_g$, let $q_{\rm L}<m_g$ be the unique solution of
$g(q_{\rm L})=g(q)$. The optimal region is a bounded interval for
$0<h<a(q-q_{\rm L})$ and an upper tail for $h\ge a(q-q_{\rm L})$.
Thus $h_c=0$ if $q\le m_g$ and $h_c=a(q-q_{\rm L})$ otherwise.

At $b_*=1$, write $l=-1/\sqrt2$
and let $F$ denote the distribution function of $W$. On $x>l+h$
the likelihood ratio decreases strictly. If $F(l+h)<1-\alpha$,
the unique optimum up to null sets is
$[l+h,F^{-1}\{F(l+h)+\alpha\}]$. Otherwise the upper tail has
power one.

These distinctions apply to the whole class of tests. Take two
shifts with different, almost surely unique optimal regions.
In \S2.4 replace the conditional alternative law by the average
of the two corresponding laws. The weight matrix is the same for
both alternatives, so the subsequence selected from the null
eigenvalues is common to both. Total variation convergence for
each shift gives convergence for the mixture. The same convolution
acts on both translated laws and the null law,
so the limiting upper bound for the mean of the two minimum powers
is the Neyman--Pearson power against their mixture. This is strictly
smaller than the mean of the two separate bounds. Equality would
require the optimal test against the mixture to be optimal for both
shifts. This proves nonattainment by a common sequence whenever the
optimal regions differ, including at $b_*=1$ for two sufficiently
small positive shifts.

For the example following (3), $a=1/\sqrt{1+t}$,
$\lambda=1/\sqrt{2t}$ and $\Delta=\theta$ for $0<t<\infty$.
For level $0.05$ the equation $q=m_g$ gives $t=0.23908$ to five
decimals, since $m_g=0.76495$ and the centred quantile $q$ increases continuously from
$-\infty$ to infinity with $t$. At fixed $\theta=2$ the optimal region changes from
an upper tail to a bounded interval as $t$ increases past $0.65264$.
Conversely, fixing $t=1$ gives $q-q_{\rm L}=2.82723$ to five decimals.
The optimal region is then bounded at $\theta=2$ and is an upper
tail at $\theta=3$. In Fig.~1 of the paper we solve for equal likelihood ratios at
the two endpoints and null mass $0.05$ whenever the interval is
bounded. We evaluate the distribution function by conditioning
on $Z$ and substituting $Z=y-v^2$ for $Z\le y$. Doubling the
number of probability intervals in the separate calculation in
\S5.4 gives the same powers to six decimals at the four tabulated
values of $t$.

Finally, letting $t$ increase in the limiting experiment is distinct
from taking a joint limit in $n,p$. With $r_0=1$ and fixed $\theta>0$
the excess of optimal power over $\alpha$ has order $t^{-1/4}$.
Indeed, translation of $\sqrt{t/2}\,\chi^2_1$ by $\theta$ has total
variation distance $\prb(\chi^2_1\le\theta\sqrt{2/t})$ from its null
law by monotonicity of the density. Adding $Z$ can only reduce this
distance. For a lower bound use the randomization in \S2.6 with
$S=Z+\sqrt{t/2}\,\chi^2_1$. The event $-\theta/2<Z<-\theta/4$,
$\sqrt{t/2}\,\chi^2_1<\theta/4$ gives a gain of the stated order.
For $r_0=\infty$ the excess is asymptotic to
$\phi(z_{1-\alpha})\theta/\sqrt t$. Thus the ordering at $t=1$
for the example in the paper must eventually reverse.

\section{Signed residual projection under normality}\label{sec:gproof}
\subsection{Conditional level and notation}
Write $D=[F,Y]$ in coordinates for $\s\oplus\s^\perp$, with mean
matrix $es^{\mathrm T}$ and independent Gaussian rows of common covariance
$\Omega$. Its blocks are $A,H,H^{\mathrm T},C$ in that order. We put
$s=(0,s_\perp^{\mathrm T})^{\mathrm T}$, $\omega=\|s_\perp\|^2$, $\eta=\tr C$ and
$V=\tr(C^2)$. The spectral assumptions $\Omega\succeq c I_p$ and
$C\preceq C_0 I_{p-r}$ give $V\asymp p$ when $r=o(p)$. No upper bound
on the eigenvalues of $A$ is used.

Let $N_z$ have orthonormal columns spanning the complement of a unit
vector $z\in\R^d$. Denote the ordered eigenpairs of
$N_z^{\mathrm T} GN_z$ by $(\mu_j(z),q_j(z))$, $G=DD^{\mathrm T}$, and let
$t(z)$ be the average of the roots after the first $k$. The score is
\[
 T(z)=z^{\mathrm T} Gz-t(z)-
 \sum_{j\le k}\frac{\{q_j(z)^{\mathrm T} N_z^{\mathrm T} Gz\}^2}{\mu_j(z)-t(z)} .
\]
For $p\ge d$ and positive definite $\Omega$, the roots of $G$ and
of the finitely many compressions used in the test are almost surely
simple. In particular the denominators are positive for $1\le k\le d-3$.
The empty sum is zero. Changing the basis $N_z$ leaves $T(z)$ unchanged.
If $G$ and $z$ are replaced by $OGO^{\mathrm T}$ and $Oz$ for an orthogonal
$O$, one can use $ON_z$ in the new calculation. Since the common rank
is a function of the ordered roots of $G$, the score is again unchanged.

Given these roots, $T(z)$ therefore depends only on the coordinates
of $z$ in an eigenbasis of $G$. Under the null hypothesis, orthogonal
invariance of the rows permits a Haar distributed eigenbasis, obtained
by randomizing the signs of the ordered eigenvectors. In this basis
the coordinates of $e$ are uniform on the sphere. The coordinates of
the independent uniform directions $h_1,\ldots,h_B$ are also uniform
and independent of those of $e$ and of one another. Hence, conditionally
on the roots, the scores are identically distributed and independent.
The upper rank, with ties counted against rejection, gives
\[
 \prb(P_-^\circ\le\alpha\mid\lambda_1,\ldots,\lambda_d)
 \le \frac{\lfloor(B+1)\alpha\rfloor}{B+1}.
\]

\subsection{An expansion allowing an incorrectly selected dimension}
For power let $z=e$ or one of the independent reference directions.
Condition on $z$ and rotate the rows by the orthogonal matrix with first
row $z^{\mathrm T}$ and remaining rows $N_z^{\mathrm T}$. In this subsection let
\[
 X_z=D^{\mathrm T} z,\quad X_{\perp z}=Y^{\mathrm T} z,\quad
 D_-=N_z^{\mathrm T} D=[F_-,Y_-],\quad a_z=e^{\mathrm T} z,\quad a_-=N_z^{\mathrm T} e .
\]
Thus $X_z$ and $D_-$ are independent given $z$, with means $a_zs$
and $a_-s^{\mathrm T}$. Write $F_-=ZA^{1/2}$ and $F^{\mathrm T} z=A^{1/2}g$.
The entries of $Z$ and $g$ are independent standard normals, though
$Z$ may be dependent on $Y_-$ and $g$ on $X_{\perp z}$. Put
\[
 u=Z(Z^{\mathrm T} Z)^{-1}g,\qquad F_-^{\mathrm T} u=F^{\mathrm T} z,\qquad
 \|u\|^2=g^{\mathrm T}(Z^{\mathrm T} Z)^{-1}g=\opb(r/d).
\]
Indeed $\|Z^{\mathrm T} Z/d-I_r\|_{\op}=\ops(1)$, since the expectation of
its squared Frobenius norm is $O((r^2+r)/d)$ and $r\le K=o(\sqrt d)$.
Take $u=0$ when $r=0$. The representation uses all $r$ columns of
$Z$ whatever the value of $k$.

Suppress $z$ in $t(z)$ and $q_j(z)$ and put
\[
 \begin{aligned}
 Q&=(q_1,\ldots,q_k),\qquad J=I_{d-1}-QQ^{\mathrm T},\\
 W&=D_-D_-^{\mathrm T}-tI_{d-1},\qquad E=Y_-Y_-^{\mathrm T}-tI_{d-1},\\
 L&=Q^{\mathrm T} WQ,\qquad v=Q^{\mathrm T}(Y_-X_{\perp z}-Eu).
 \end{aligned}
\]
Since $W-E=F_-F_-^{\mathrm T}$ and $Q^{\mathrm T} WJ=0$, we have
$Q^{\mathrm T} D_-X_z=LQ^{\mathrm T} u+v$ and
$\|F^{\mathrm T} z\|^2=u^{\mathrm T}(W-E)u$. Expanding the correction in $T(z)$
gives
\begin{equation}\label{eq:g31identity}
 T(z)+t-\|X_{\perp z}\|^2
  =u^{\mathrm T} JWJu-u^{\mathrm T} Eu-2u^{\mathrm T} Qv-v^{\mathrm T} L^{-1}v .
\end{equation}
Terms involving $Q$ or $L$ vanish for $k=0$. This identity removes
the potentially unbounded eigenvalues of $A$ from the first-order
term. Bounds on the retained roots and the selected denominators
suffice to control the remainder.

\subsection{Bounds on the roots}
Write $\omega_-=\|a_-\|^2\omega$, $D_0=\sqrt{pd}+\omega_-$,
$Y_-=Y_c+a_-s_\perp^{\mathrm T}$, $E_c=Y_cY_c^{\mathrm T}-\eta I_{d-1}$ and
$E_0=Y_-Y_-^{\mathrm T}-\eta I_{d-1}$. For a unit vector $b$, $b^{\mathrm T} E_cb$
is a sum of independent centred chi-squared variables with one
degree of freedom, weighted by the eigenvalues of $C$. Their moment
generating functions and $\|C\|_{\op}\le C_0$ give
\[
 \prb(|b^{\mathrm T} E_cb|>x)\le 2\exp\{-c_1\min(x^2/p,x)\}
\]
for a fixed $c_1>0$. The maximum absolute quadratic form on a
$1/4$-net of at most $9^{d-1}$ points is at least $\|E_c\|_{\op}/2$.
It follows that $\|E_c\|_{\op}=\opb(\sqrt{pd})$, since $d=o(p)$.
The mean perturbation has rank at most two and norm at most
$2\|a_-\|\|Y_cs_\perp\|+\omega_-=\opb(\sqrt{d\omega_-}+\omega_-)$.
Also $\tr E_c$ has variance $2(d-1)V$. Consequently
\[
 \|E_0\|_{\op}+|\tr E_0|=\opb(D_0).
\]

If $k=K\ge r$ is fixed in advance, adding $F_-F_-^{\mathrm T}$ to
$Y_-Y_-^{\mathrm T}$ puts all roots beyond $k$ within $\|E_0\|_{\op}$ of $\eta$
by interlacing. For the adaptive rule assume $K\ge r+1$. Project the
columns of $Y$ off $s_\perp$ by postmultiplication with the orthogonal
projection onto $s_\perp^\perp$, using the identity when $s_\perp=0$.
The projected rows are centred and the loss in trace is at most $C_0$.
The same net argument therefore gives
$\lambda_d(G)\ge\eta-\opb(\sqrt{pd})$. On the orthogonal complement
of $e$ and the columns of $F$, the quadratic form of $G$ agrees with
that of the centred background Gram matrix. By the variational
principle $\lambda_{K+1}(G)\le\eta+\opb(\sqrt{pd})$ at every shift.
Hence the tail mean $b_K$ differs from $\eta$ by $\opb(\sqrt{pd})$,
and the tail dispersion divided by $(d-K-1)(d-K+2)$ is $\opb(p)$
when dispersion is measured by the sum of squared deviations.
The lower bound $b_K/\sqrt{p-K}$ for the estimated scale is also
$\opb(\sqrt p)$. The multiplier of that scale is $O(\sqrt d)$, so
the threshold $c_K$ is $\eta+\opb(\sqrt{pd})$. When $k<K$,
$\lambda_{k+1}(G)\le c_K$. Thus for either outcome of the adaptive
rule all compressed roots beyond $k$ lie within $\opb(\sqrt{pd})$
of $\eta$, by interlacing. This is the only bound on the quality of
selection used below.

In both cases $J(D_-D_-^{\mathrm T}-\eta I)J$ has norm $\opb(D_0)$. Its
difference from $E_0$ equals
\[
 F_-F_-^{\mathrm T}-\sum_{j\le k}(\mu_j(z)-\eta)q_jq_j^{\mathrm T} ,
\]
of rank at most $r+k$ and norm $\opb(D_0)$. Taking traces yields
\begin{equation}\label{eq:g31trace}
 t-\eta=\opb\{(K+1)D_0/d\},\qquad
 \|JWJ\|_{\op}+\|E\|_{\op}=\opb(D_0).
\end{equation}

Suppose now that $\omega_-=O(\sqrt p)$. This includes $z=e$ at every
shift. We show that the selected denominators, when present, have
reciprocals of order at most $(pd)^{-1/2}$ in probability. First,
$\tr(E_c^2)/(d^2V)\to1$ in probability. The diagonal squares have
total expectation $2(d-1)V$. Each off-diagonal square has expectation
$V$ and second moment $3\{V^2+2\tr(C^4)\}$, by conditioning on one
row. Disjoint pairs are independent, so that the sum of the
off-diagonal squares has variance $O(d^3V^2)$. The difference of
$J(D_-D_-^{\mathrm T}-\eta I)J$ from $E_c$ has rank at most $r+k+2$ and
norm $\opb(\sqrt{pd})$. Its squared Frobenius norm is consequently
$\opb\{(K+1)pd\}=\ops(d^2V)$. Subtracting $(d-1-k)(t-\eta)^2$
to centre the tail roots costs $\ops(d^2V)$ by \eqref{eq:g31trace}.
Thus, for $x_j=\mu_j(z)-t$, $j>k$,
\[
 \sum_{j>k}x_j=0,\qquad
 (d^2V)^{-1}\sum_{j>k}x_j^2=1+\ops(1),
 \qquad \max_{j>k}|x_j|=\opb(\sqrt{pd}).
\]
For $k>0$,
\[
 \mu_k(z)-t\ge\max_{j>k}x_j\ge
 \frac{\sum_{j>k}x_j^2}{2(d-1-k)\max_{j>k}|x_j|},
\]
by summing positive parts. This proves
$\|L^{-1}\|_{\op}=\opb\{(pd)^{-1/2}\}$ without requiring separation
between successive roots.

\subsection{Approximation of the observed and reference scores}
The selected rank may depend on $X_z$. Let $Q_K$ contain the first
$K$ eigenvectors of $D_-D_-^{\mathrm T}$. Its column space depends only on
$D_-$ and contains the columns of $Q$. Conditionally on $D_-$ and $z$,
\[
 \E\{\|Q_K^{\mathrm T} Y_-(X_{\perp z}-a_zs_\perp)\|^2\mid D_-,z\}
 \le C_0K\|Y_-\|_{\op}^2.
\]
Here $\|Y_-\|_{\op}^2=\opb(p+\omega_-)$ and
$\|Y_-s_\perp\|^2=\opb(d\omega+\omega_-\omega)$.
Bounding $\|Eu\|^2$ by $\|E\|_{\op}^2\|u\|^2$ now gives
\[
 \|v\|^2=\opb\{(K+1)(p+\omega_-)+d\omega+\omega_-\omega\},
\]
since $\omega_-\le\omega$. These bounds use no independence between
$u$ and $X_{\perp z}$.

For the observed direction at every $\omega$, and for reference
directions when $\omega=O(\sqrt p)$, we have
$\|v\|^2=\opb\{(K+1)p+d\omega\}$. In \eqref{eq:g31identity}
the first two terms are $\opb(K\sqrt{p/d})$, and the third is
$\opb\{(K+1)\sqrt{p/d}+\sqrt{K\omega}\}$. The inverse bound applies
to the last term. Using $2\sqrt{K\omega}\le K\sqrt{p/d}+\omega\sqrt{d/p}$
and \eqref{eq:g31trace} gives
\begin{equation}\label{eq:g31rate}
 T(z)=z^{\mathrm T} YY^{\mathrm T} z-\eta+
 \opb\{(K+1)\sqrt{p/d}+\omega\sqrt{d/p}\}.
\end{equation}
In particular the error is $\ops(\sqrt p)$ for local shifts.

Suppose $\omega/\sqrt p\to\infty$. Then
$\|Y^{\mathrm T} e\|^2-\eta=\omega+\opb(\sqrt p+\sqrt\omega)$, so
$T(e)/\omega\to1$ in probability. For $z=h_1$ an upper bound
suffices. In \eqref{eq:g31identity} the last term is nonpositive.
The two quadratic forms in $u$ and the centring error are
$\opb\{(K+1)(\sqrt{pd}+\omega)/d\}=\ops(\omega)$.
The cross term is bounded in absolute value by $2\|u\|\|v\|$, of order
\[
 \opb\{(K+1)\sqrt{(p+\omega)/d}+\sqrt{K\omega}+
               \omega\sqrt{K/d}\}=\ops(\omega)
\]
since $K=o(\sqrt d)$ and $d=o(p)$. Finally $h_1^{\mathrm T} e=\opb(d^{-1/2})$
and $h_1^{\mathrm T} YY^{\mathrm T} h_1-\eta=\opb(\sqrt p+\omega/d)$.
It follows that $\prb\{T(h_1)\ge T(e)\}\to0$.
Taking expectations in the definition of $P_-^\circ$ proves
$P_-^\circ\to0$ in probability as $B\to\infty$.

\subsection{Local power and uniformity}
Let $Z_z=(z^{\mathrm T} YY^{\mathrm T} z-\eta)/\sqrt{2V}$ and suppose
$V/p\to\nu^2$ and $\omega/\sqrt p\to m<\infty$.
For $z=e,h_1,h_2$ these three variables tend jointly to independent
unit-variance normals with means $m/(\sqrt2\,\nu),0,0$. To see this,
condition on the directions and diagonalize $C$. The covariances
between the standardized centred noise forms are squared inner
products of the directions, tending to zero in probability off the
diagonal. For any fixed linear combination the contributions of
different coordinates are independent with sum of fourth moments
$O\{\tr(C^4)/V^2\}=O(p^{-1})$. The linear terms in the normalized
forms have variance $O(\omega/p)$ and each reference shift is
multiplied by $(h_j^{\mathrm T} e)^2$. The joint limit follows by the
central limit theorem and bounded convergence of conditional
characteristic functions.

Put $f=1-\Phi$, $U_D=\prb\{T(h_1)\ge T(e)\mid D\}$ and let
$Z_0\sim N\{m/(\sqrt2\,\nu),1\}$. By \eqref{eq:g31rate}, joint
convergence and conditional independence,
\[
 \begin{aligned}
 \E(U_D^2)&=\prb\{T(h_1)\ge T(e),\ T(h_2)\ge T(e)\}
                \longrightarrow \E\{f(Z_0)^2\},\\
 \E\{U_D f(Z_e)\}
 &=\E[\ind\{T(h_1)\ge T(e)\}f(Z_e)]\longrightarrow \E\{f(Z_0)^2\}.
 \end{aligned}
\]
The same limit holds for $\E\{f(Z_e)^2\}$. Thus $U_D-f(Z_e)\to0$
in mean square. Conditionally on $D$ the uncorrected proportion of
exceedances has mean $U_D$ and variance at most $1/(4B)$, and the
rank correction is at most $1/(B+1)$. Consequently
\begin{equation}\label{eq:g31ms}
 \E[\{P_-^\circ-f(Z_e)\}^2]\longrightarrow0,\qquad
 \prb(P_-^\circ\le\alpha)\longrightarrow
 \Phi\{m/(\sqrt2\,\nu)-z_{1-\alpha}\}.
\end{equation}
The mean-square assertion also applies to an arithmetic mean over
any prespecified number of residual basis pairs chosen independently
of the observations. Indeed $Z_e$ is common to the pairs, and Jensen's
inequality bounds the mean squared error by the average of the
individual errors, identical by Gaussian invariance. This yields
asymptotic level $\alpha$ for the mean without a finite-sample guarantee.

Fix the spectral constants and the sequences $d,p,B,K$ of the Gaussian
power theorem. Along any sequence of admissible covariance matrices,
subspaces and orthogonal shifts with $0\le\omega\le M\sqrt p$,
\[
 c^2(1-K/p)\le V/p\le C_0^2 .
\]
Any subsequence admits a further subsequence on which $V/p\to\nu^2>0$
and $\omega/\sqrt p\to m\in[0,M]$. By \eqref{eq:g31ms} the rejection
probability and $\Phi\{\omega/\sqrt{2V}-z_{1-\alpha}\}$ then have the
same limit. A failure of uniform convergence would furnish a sequence
along which their difference stays bounded away from zero, a
contradiction. The upper bound derived below for the known-covariance experiment
applies along the same subsequences. As $P_-^\circ$ has level at most
$\alpha$, its minimum power is bounded above by $\mathcal B_n(\omega)$,
so both have the stated uniform limit. The consistency argument
holds along every sequence with $\omega/\sqrt p\to\infty$, giving
the uniform assertion for $\omega\ge a_n\sqrt p$ whenever $a_n\to\infty$.

\subsection{The upper bound with known covariance matrices}
Work on the convergent subsequence of the preceding subsection.
Write $\theta=m/(\sqrt 2\,\nu)$. For $\omega=0$ the bound is immediate.
For the upper bound, fix a common null mean $\mu$ and choose
\[
 \mu_1=\mu+a_1\Sigma_1\Omega^{-1}s/\sqrt{c_n},\qquad
 \mu_2=\mu-a_2\Sigma_2\Omega^{-1}s/\sqrt{c_n}.
\]
Exponential tilting by $s^{\mathrm T}\Omega^{-1}X-s^{\mathrm T}\Omega^{-1}s/2$ as log likelihood ratio produces exactly these means. For $s\in\s^\perp$ the likelihood ratio is that of a shift in $X_\perp-H^{\mathrm T} A^{-1}X_{\s}$ with covariance $C_*=C-H^{\mathrm T} A^{-1}H$. For $r=0$ let $C_*=C$. By the Schur complement $cI\preceq C_*\preceq C$. The correction has bounded norm and rank at most $r=o(p)$, so $\tr(C_*^2)/p\to\nu^2$.

Draw $g\sim N_{p-r}\{0,\omega C_*^2/\tr(C_*^2)\}$. In principal coordinates
its second moments match those of the random sign mixture of
\citet[\S7.1.1]{SuppLaurent2012}. For $\omega>0$ rescale $g$ to length
$\sqrt\omega$. The mean squared change is at most $\operatorname{var}(\|g\|^2)/\omega=O(\omega/p)=o(1)$. A change of shift by $v$ changes the law in total variation by at most $\|C_*^{-1/2}v\|/2$, so it suffices to consider the unscaled mixture. After whitening its variance increments are $t_i=\omega\lambda_i(C_*)/\tr(C_*^2)$, with $\max_i t_i=o(1)$ and $\sum_i t_i^2\to 2\theta^2$. In whitened principal coordinates $Z_i$ the log likelihood ratio is
\[
 \tfrac12\sum_i\{t_i Z_i^2/(1+t_i)-\log(1+t_i)\}.
\]
Under the null $Z_i$ are independent standard normals, and under the mixture they have variances $1+t_i$. Taylor expansion, $\sum_i t_i^3=o(1)$ and the central limit theorem give limits $N(-\theta^2/2,\theta^2)$ and $N(\theta^2/2,\theta^2)$, respectively, when $\theta>0$. For $\theta=0$ the relative entropy vanishes. The Neyman--Pearson upper bound on average power is consequently $\Phi(\theta-z_{1-\alpha})$. This bounds the infimum for every test in $\mathcal T_\alpha$.

\subsection{When the upper limit on the rank is too small}\label{sec:cap}
Suppose $n_1=n_2=d$, $d=o(p)$, $r\to\infty$, $r=o(d)$ and
$\Sigma_1=\Sigma_2=\Omega=I_p+(p/r)UU^{\mathrm T}$. Take $U^{\mathrm T} s=0$,
$\omega=O(\sqrt p)$ and $B\to\infty$. If $1\le K=o(\sqrt r)$,
the rejection probability of the signed rotation test tends to
$\alpha$ for any common choice $0\le k\le K$, including a choice
based on the ordered roots of $G$.

To see this, write $v_n=\{\tr(\Omega^2)\}^{1/2}\sim p/\sqrt r$.
For $z=e,h_1,h_2$ use the notation of \S\ref{sec:gproof}.
The principal block $F_-$ is a $(d-1)\times r$ standard normal
matrix multiplied by $\sqrt{1+p/r}$. Since $r=o(d)$, the net
bound in \S2.2 gives $\lambda_r(F_-F_-^{\mathrm T})\ge dp/(2r)$ with
probability tending to one, and $\|F_-\|_{\op}^2=\opb(dp/r)$.
Also $\|Y_-\|_{\op}^2=\opb(p)$ by the background bound in \S3.3.
Thus $\mu_K(z)\ge dp/(2r)$ with probability tending to one and
$\mu_1(z)=\opb(dp/r)$. Given $z$, the mean of all $d-1$ roots
has expectation $\tr\Omega+O(\omega/d)$ and variance
$O(v_n^2/d+\omega/d^2)$, since $\Omega s=s$. Removing any
$k\le K$ largest roots changes this mean by $\opb(Kp/r)$. Hence
\[
 t(z)=\tr\Omega+\opb(v_n/\sqrt d+\omega/d+Kp/r)
     =\tr\Omega+\ops(v_n).
\]
Uniformly over $j\le K$, the multipliers $\mu_j(z)/\{\mu_j(z)-t(z)\}$
are $1+\ops(1)$. If $\Pi_K$ projects onto the first $K$ right
singular vectors of $D_-$, the correction is bounded above by
$\{1+\ops(1)\}\|\Pi_K X_z\|^2$. Conditional on $D_-,z$,
the expectation of this squared length is at most
$K\|\Omega\|_{\op}+\omega=o(v_n)$. This bound uses the deterministic
upper limit $K$ and so allows $k$ to depend on $X_z$.

Consequently $T(z)=\|X_z\|^2-\tr\Omega+\ops(v_n)$.
Since $\|\Omega\|_{\op}/v_n\to0$ and $\omega/v_n\to0$,
the three scores divided by $\sqrt2\,v_n$ have independent
standard normal limits. Indeed the fourth moment bound in \S3.5
is now $O\{\tr(\Omega^4)/v_n^4\}=o(1)$ and the linear terms have
variance $O(\omega/v_n^2)$. The same argument with two reference
directions gives the claimed limiting rejection probability.

For example, take $r=\lfloor n^{1/3}\rfloor$,
$p=\lfloor n^{5/3}\rfloor$ and $\omega=\theta\sqrt{2p}$,
where $\theta>0$. Then $rp/n^2\to1$. The bound in Theorem~1
is $\Phi(\theta/\sqrt2-z_{1-\alpha})$, whereas the default
$K\sim2\log d$ gives limiting power $\alpha$ for the signed test.
With $K=\lceil 2n^{1/3}\rceil$ the adaptive test instead has
limiting power $\Phi(\theta-z_{1-\alpha})$ by Theorem~3.

\subsection{A single form with residual weights}\label{sec:signedsplit}
Fix the split and the rank $K$ before observing the data. Let $T$
contain the $d_{-}$ estimation rows and write $W_0=X$, with
$W_1,\ldots,W_{n_0}$ the reserved contrasts. Given $T$, the $W_j$
are independent Gaussian vectors with covariance $\Omega$, and
only $W_0$ can have nonzero mean. For the eigenpairs $(\mu_j,q_j)$
of $TT^{\mathrm T}$ in decreasing order put
\[
 A_-=I_p-\sum_{j\le K}\frac{T^{\mathrm T} q_jq_j^{\mathrm T} T}{\mu_j-\bar\mu},
 \qquad \bar\mu=(d_{-}-K)^{-1}\sum_{j>K}\mu_j.
\]
The denominators are positive almost surely. As $A_-$ equals the
identity on the orthogonal complement of the row span of $T$,
the conditional law of $Q(W_j)=W_j^{\mathrm T} A_-W_j$ is continuous.
Under the null these laws coincide, proving conditional uniformity.
All reference scores depend only on $R$.

Let $B_j$ denote the coordinates of $W_j$ in $\s^\perp$ and put
$Z_j=(\|B_j\|^2-\eta)/\sqrt{2V}$. For $j=0,1$, apply
\eqref{eq:g31rate} in the observed direction to the matrix formed
by placing $W_j^{\mathrm T}$ above $T$, with $d$ there replaced by $d_{-}+1$.
The shift is zero for $j=1$. Uniformly along admissible sequences,
\[
 Q(W_j)-\bar\mu=\|B_j\|^2-\eta+
   \opb\{(K+1)\sqrt{p/d_{-}}+\ind_{\{j=0\}}\omega\sqrt{d_{-}/p}\}.
\]
At local shifts the remainder is $\ops(\sqrt p)$. On a subsequence
with $\omega/\sqrt{2V}\to a$, the independent variables $Z_0,Z_1$
converge jointly to independent normals with means $a,0$ and unit
variances, by the calculation in \S3.5. Hence the indicators of
$Q(W_1)\ge Q(W_0)$ and $Z_1\ge Z_0$ differ with probability tending
to zero. By exchangeability of the reserved contrasts the expected
fraction of differing indicators tends to zero, regardless of $n_0$.
Conditional on $W_0$ the average of the background indicators has
variance at most $1/(4n_0)$ and mean $1-\Phi(Z_0)+\ops(1)$ by uniform
convergence of the null distribution function of $Z_1$. The rank
divided by $n_0+1$ therefore differs from $1-\Phi(Z_0)$ by $\ops(1)$.
This gives power tending to $\Phi(a-z_{1-\alpha})$. Compactness of
the standardized local shifts gives uniformity as in \S3.5.

For $\omega/\sqrt p\to\infty$, the same expansion gives
$\{Q(W_0)-Q(W_1)\}/\omega\to1$ in probability. The expected
normalized rank is bounded by $1/(n_0+1)+\prb\{Q(W_1)\ge Q(W_0)\}$
and tends to zero along every such sequence. Finally, for the model
of Theorem~1 with $r=o(\sqrt d)$ one may take $n_0=\lfloor d/2\rfloor$ and $K=r$.
For any fixed $U$, a level-$\alpha$ rule based on $(R,Q(X))$ is
a full-data test of level $\alpha$ at every common mean, since
the law of these observations is translation invariant. Its
minimum power cannot exceed $\mathcal B_n(\omega)$ for this $U$.
Since $C=\beta_n I_{p-r}$, the upper bound of Theorem~3 and
the preceding lower bound coincide uniformly at local radii.

\section{Power of the sign test}\label{sec:proofsign}
\subsection{A representation valid at every distance}
Use the notation of the paired model in the paper. All limits below are
along arbitrary sequences of orthogonal shifts. Write $b=\sqrt{pd}$,
$g=g_d=\sqrt{2\log d}$, $R_*=r+1$, $Y_0=Y-es^{\mathrm T}$ in the complementary coordinates,
and $\Upsilon=\operatorname{diag}(\sigma_i)$. Here and below $s$ in
these coordinates has dimension $p-r$. Put $v=s/\sqrt\omega$ for
$\omega>0$ and take an arbitrary deterministic unit vector $v$ for
$\omega=0$. With $w=Y_0v$ and $u=w+\sqrt\omega e$, we have
\[
 G=S+Y_0(I-vv^{\mathrm T})Y_0^{\mathrm T},\qquad S=FF^{\mathrm T}+uu^{\mathrm T},\qquad
 B_0=\mathcal O(G)=S+H_0-\mathcal D(S),
\]
where $H_0=\mathcal O\{Y_0(I-vv^{\mathrm T})Y_0^{\mathrm T}\}$.
The whole column in the direction $v$ has been put in $S$. Thus the
error bound on $H_0$ does not depend on how large $\omega$ is.
The symbols $\mathcal D$ and $\mathcal O$ denote the diagonal and
off-diagonal parts of a square matrix, respectively.

Let $C_v=C^{1/2}(I-vv^{\mathrm T})C^{1/2}$, with the symmetric square root.
Its norm is bounded, $\tr C_v\asymp p$ and
$\tr(C_v^2)=\tr(C^2)+O(1)$. Conditional on the scales and factors, the
quadratic form of $\mathsf E C_v\mathsf E^{\mathrm T}-\tr(C_v)I_d$ in a fixed unit direction $l$
has coefficient matrix $ll^{\mathrm T}\otimes C_v$ in the independent
standardized entries of $\mathsf E$. The Hanson--Wright inequality
\citep{Rudelson2013} bounds its absolute tail at $x>0$ by
$2\exp\{-c_1\min(x^2/p,x)\}$. A $1/4$-net of size at most $9^d$
bounds the norm by twice the maximum absolute form on the net. Thus
\[
 \|Y_0(I-vv^{\mathrm T})Y_0^{\mathrm T}-(\tr C_v)\Upsilon^2\|_{\op}
   =\opb(b),\qquad \|H_0\|_{\op}=\opb(b).
\]
Taking the off-diagonal part at most doubles the norm.
The trace of the first uncentred matrix divided by $d$ is
$\tr(C_v)\{1+\ops(1)\}$ by the law of large numbers and $b=o(p)$.
Its largest root is $\opb(p)$. Write $S$ as the sum of $uu^{\mathrm T}$ and the
components of $FF^{\mathrm T}$ in a population eigenbasis of $A$. Retain
$uu^{\mathrm T}$ and the first $\min(r,K_0-1)$ factor contributions.
The omitted matrix is nonnegative with expected trace
$d\sum_{j\ge K_0}\rho_j=o(dp)$. Adding this matrix to the background
changes its trace by $\ops(dp)$. The retained matrix has rank
at most $K_0$. By interlacing the sum of the smallest $d-K_0$
roots of $G$ is bounded below by the corresponding background sum
and above by the full background trace plus the omitted trace.
The lower bound differs from the background trace by
$\opb(K_0p)=\ops(dp)$. Thus
\begin{equation}\label{eq:bh}
  \widehat b_0/b=\tr(C)/p+\ops(1).
\end{equation}
By \eqref{eq:bh} the initial cutoff is comparable with $gb$ with
probability tending to one, with fixed constants of comparison.

Write $P_S$ for the projection on the range of $S$ and
$\mu=\max_i(P_S)_{ii}$. We show that $g^2\mu\to0$ in probability.
Let $Z$ have rows $Z_i^{\mathrm T}$ and set $P$ equal to the projection
on its columns, with $P=0$ for $r=0$. We have
$\|Z^{\mathrm T} Z/d-I_r\|_{\op}=\ops(1)$ by the law of large numbers
for fixed $r$. If $r\to\infty$, the expected squared Frobenius
norm of this difference is $O(r^2/d)=o(1)$ by the uniform moment
bound. For fixed $r$, $\max_i\|Z_i\|^2=\opb(d^{2/(2+\epsilon)})$.
For increasing $r$, $\E(\|Z_i\|^6)=O(r^3)$ by convexity, so
$\max_i\|Z_i\|^2=\opb(rd^{1/3})$. In either case
$\max_iP_{ii}\le \max_i\|Z_i\|^2/\lambda_r(Z^{\mathrm T} Z)=\ops(g^{-2})$
when $r>0$. For $z=e$ or an independent uniform sign direction,
$\|Pz\|=\opb(\sqrt{R_*/d})$ since $\E(\|Z^{\mathrm T} z\|^2)=r$.
Conditionally on $Z,\Upsilon$, the entries of $w$ are independent,
centred and uniformly sub-Gaussian, with variances
$\sigma_i^2v^{\mathrm T} Cv$. Thus
\[
 \|w\|^2/d=v^{\mathrm T} Cv+\ops(1),\quad \max_i|w_i|=\opb(\sqrt{\log d}),
 \quad e^{\mathrm T} w=\opb(1),\quad \|Pw\|=\opb(\sqrt{R_*}).
\]
It follows that $\|(I-P)u\|^2$ is bounded below by a positive constant
times $d+\omega$ with probability tending to one. As
$|(Pu)_i|\le\sqrt{P_{ii}}\|Pu\|$ and
$\|Pu\|^2=\opb\{R_*(1+\omega/d)\}$, the largest squared coordinate
of $(I-P)u/\|(I-P)u\|$ is $\opb\{(\log d+R_*)/d\}$, by also using
$\max_i|u_i|^2=\opb(\log d+\omega/d)$. This proves the assertion
about $\mu$.

\subsection{A simultaneous bound for the fitted diagonal}
We give the details since the different principal variances can grow
at unrelated rates. In this subsection norms without subscripts on
matrices are operator norms. For a threshold $q>0$ let
$A_q=(S+W_0)\Pi_q(S+W_0)$ be the sum of the eigencomponents with roots
strictly greater than $q$. If $\|W_0\|\le q/2$, then
$\operatorname{rank}A_q\le r+1$, $\|A_q-S\|\le3q/2$ and
\begin{equation}\label{eq:detdiag}
 \|\mathcal D(A_q-S)\|\le 3\mu q+2\|W_0\|^2/q.
\end{equation}
Indeed let $U$ and $\Lambda$ be the selected eigenvectors and roots.
Putting $Q_S=I-P_S$ gives
$Q_SU=Q_SW_0U\Lambda^{-1}$,
$\|Q_S A_q\|\le\|W_0\|$ and
$\|Q_S A_q Q_S\|\le\|W_0\|^2/q$.
Splitting a coordinate vector between $P_S$ and $Q_S$ bounds
the diagonal error by
$3\mu q/2+2\sqrt\mu\|W_0\|+\|W_0\|^2/q$.
The claims follow also if no root exceeds $q$.

For this bound let $t$ denote any imputation cutoff comparable to
$gb$ with probability tending to one. Write $J=m_0$.
At step $j$ write $M_j=S+H_0+\Delta_j$, where $\Delta_j$ is
diagonal and $\Delta_0=-\mathcal D(S)$. Set $q_0=2^Jt$,
$q_j=2^{-j}q_0$ for $0\le j\le J$ and $q_{J+1}=t/2$ for the bound
only. Before step $j$ put $x_j=\|\Delta_j\|/q_j$, and put
$l=\|H_0\|/t$. From
$(1-\mu)\|S\|\le\|B_0\|+\|H_0\|$ and $q_0\ge\|B_0\|$ we have
$x_0\le\mu(1+l)/(1-\mu)$. As long as $x_j+l\le1/2$,
\eqref{eq:detdiag} gives
\[
 x_{j+1}\le6\mu+4(x_j+l)^2\le 6\mu+8x_j^2+8l^2.
\]
For $\mu+l^2$ sufficiently small the interval
$[0,20(\mu+l^2)]$ contains $x_0$, implies $x_j+l\le1/2$, and is
mapped into itself by the last bound. This occurs with probability
tending to one. The argument holds for the random number of steps
on the same event. Since $l=\opb(1/g)$, the final matrix has the form
\begin{equation}\label{eq:finaldiag}
 M=S+H_0+\Delta,\qquad
 \|\Delta\|_{\op}=\opb(b/g),\qquad \|\Delta\|_F=\opb(t\sqrt{R_*}).
\end{equation}
For the last assertion, $\Delta=\Delta_{J+1}=\mathcal D(A_t-S)$, where
the matrix $A_t-S$ has rank at most $2(r+1)$ and norm at most $3t/2$.
Thus $\|\Delta z\|\le\|\Delta\|_F/\sqrt d=\opb(g\sqrt{R_*p})$
and $z^{\mathrm T}\Delta z=\tr(\Delta)/d$ is common to all sign directions.

We next justify both updates, including at diverging shifts. Let
$B=S-M\Pi_t$. Since $\|M-S\|_{\op}=\opb(b)=\ops(t)$,
at most $R_*$ roots exceed $t$ with probability tending to one
and the remaining roots lie in $[-t,t]$. Consequently
$\|B\|_{\op}=\opb(t)$ and $\rk(B)\le2R_*$ on events with
probability tending to one. We have the identity
\[
 \mathcal O\{M-M\Pi_t\}=H_0+\mathcal O(B).
\]
For $V=\tr(C^2)$, conditionally on $\Upsilon$,
\begin{align*}
 \E(\|H_0\|_F^2\mid\Upsilon)
 &=\tr(C_v^2)\sum_{i\ne j}\sigma_i^2\sigma_j^2,\\
 \operatorname{var}(\|H_0\|_F^2\mid\Upsilon)&=O(d^2p^2+d^3p).
\end{align*}
Indeed, for the same unordered pair, the fourth moment of an
inner product is $O(p^2)$ by conditioning on one row and using the
fourth moment bound for linear combinations. Disjoint pairs are
independent. For pairs with only index $i$ in common, conditional
independence given row $i$ reduces the covariance of the squares
to a bounded multiple of $\operatorname{var}(\mathsf E_i C_v^2 \mathsf E_i^{\mathrm T})$,
which is $O(\tr C_v^4)=O(p)$ by independence and bounded fourth
moments. Here $\mathsf E_i$ is row $i$ of $\mathsf E$. Hence
\[
 \frac{\|H_0\|_F^2}{d^2V}=
 1+\frac{2}{d}\sum_{i=1}^d(\sigma_i^2-1)+\opb(d^{-1}).
\]
This uses bounded scales, $d=o(p)$ and $\tr(C_v^2)=V+O(1)$.
The cross term is bounded using the nuclear norm,
$|\tr(H_0 B)|\le\|H_0\|_{\op}\|B\|_*=\opb(R_*bt)$.
Also $\|\mathcal O(B)\|_F^2=\opb(R_*t^2)$, and division by
$(d-k_t)(d-k_t-1)$ instead of $d^2$ introduces a relative
error $\opb(R_*/d)$. This proves for the first update
\begin{equation}\label{eq:scale32}
 \frac{\widehat V_j}{V}-1=
 \frac2d\sum_{i=1}^d(\sigma_i^2-1)+\opb(R_*g^2/d).
\end{equation}
Since $R_*g^2/d=o(1)$, the next cutoff is again comparable with
$gb$. Repeating the argument proves \eqref{eq:scale32} for $j=2$
and \eqref{eq:finaldiag} for the last fit, without any independence
between fits. All exceptional conventions have probability tending
to zero. In particular $q_d/(ds_d)\to1$ in probability and
$\ell_d$ is comparable with $b/\sqrt g$.

For the bounded score we need only one more observation.
Since $S\succeq0$, \eqref{eq:finaldiag} gives
\[
 (-\lambda_d(M))_+\le\|H_0+\Delta\|_{\op}=\opb(b),\qquad
 \frac{q_d}{gb}=\nu+\ops(1),\qquad
 \ell_d/q_d=g^{-3/2}.
\]
Hence, along every sequence
of orthogonal shifts, with probability tending to one
\[
 f_d(M)=M-M\Pi_{q_d/3}+\ell_d\Pi_{q_d/3}.
\]
On this one event the scores agree for every sign direction, even
if the number of draws increases arbitrarily fast. All arguments
below for the cutoff $q_d/3$ therefore apply to the bounded score.

\subsection{Selection and power under conditional centring}
For $\omega=O(\sqrt p)$, $\|M-FF^{\mathrm T}\|_{\op}=\opb(b)$ by
\eqref{eq:finaldiag}. Applying the variational principle to
$A^{1/2}(Z^{\mathrm T} Z/d)A^{1/2}$ bounds the $j$th nonzero root of
$FF^{\mathrm T}$ between $d\rho_j(1\pm\|Z^{\mathrm T} Z/d-I_r\|_{\op})$.
Hence, simultaneously for $j\le r$,
\[
 \lambda_j(M)/q_d=(\rho_j/s_d)\{1+\ops(1)\}+\opb(1/g),
 \qquad \lambda_{r+1}(M)/q_d\le\opb(1/g).
\]
The errors are uniform over these indices. This proves part (i)
since the ratios are separated from one. For $r=0$ only the
last inequality is needed.

We now prove part (ii) without any separation assumption.
Let $\E(Z_i\mid\sigma_i)=0$. This condition follows in particular
from symmetry of the centred rows under the stated factor model.
Write $Y_{0,i}$ for the centred background row. Invariance of the
joint distribution of $(F_i,Y_{0,i})$ under a change of sign and
invertibility of $A^{1/2}$ give, for every integer $k\ge0$,
\[
 0=\E[Z_i\|Y_{0,i}\|^{2k}]
   =\E[Z_i\sigma_i^{2k}]\,\E(\|\mathsf E_i C^{1/2}\|^{2k}).
\]
The last factor is finite and strictly positive. Polynomials are
dense in the continuous functions on $[0,C_0^2]$, and $\sigma_i$
is positive, proving the conditional moment restriction.

Suppose $\omega=o(gb)$. From here on let $t$ denote any final cutoff
in $[q_d/3,q_d]$, $\widehat P=\Pi_t$ and $\widehat S=M\Pi_t$.
The replacement $\ell_d$ is always based on the same final scale.
Use $b=\sqrt{pd}$ and $\tau=cgb/16$. Since $V/p\ge c^2(1-r/p)$,
$t\ge2\tau$ with probability tending to one. Also $t=\opb(\tau)$
and $\ell_d=\opb(\tau)$. Write $P$ for projection onto the columns of $Z$, $Q=I-P$,
$H=\mathcal O(Y_0Y_0^{\mathrm T})$ and
\[
 \Delta_*=\Delta+\mathcal D(ww^{\mathrm T}),\qquad
 R=\sqrt{\omega}(ew^{\mathrm T}+we^{\mathrm T})+\omega ee^{\mathrm T},\qquad
 M=FF^{\mathrm T}+H+\Delta_*+R .
\]
Here $\Delta$ is the fitted diagonal error in \eqref{eq:finaldiag},
and $w=Y_0v$ as in the representation of $S$. The preceding
estimates give $\|H\|_{\op}=O_{\mathrm P}(b)$,
$\|\Delta_*\|_F=\opb(\tau\sqrt{R_*})$,
$\|\Delta_*\|_{\op}=o_{\mathrm P}(\tau)$ and
$\|R\|_{\op}=O_{\mathrm P}(\sqrt{d\omega}+\omega)=o_{\mathrm P}(\tau)$.
For the diagonal adjustment use $\max_i |w_i|=O_{\mathrm P}(\sqrt{\log d})$
and $\sum_i w_i^4=O_{\mathrm P}(d)$, which follow from the uniform
sub-Gaussian bound.

Take $z=e$ or an independent uniform sign direction. Put
$T=H/\tau$ and $x_j=T^j z$. We first show
\begin{equation}\label{eq:weighted32}
 \sum_{j\ge0}2^{-j}\|x_j\|_\infty=O_{\mathrm P}(d^{-1/2}),\qquad
 \sum_{j\ge0}2^{-j}\|Px_j\|=\opb(\sqrt{R_*/d}).
\end{equation}
Define the sums to be zero if $\|T\|_{\op}>1/2$, an event of vanishing
probability. Delete row and column $i$ of $T$ to obtain $T_i$, and
write $\beta_i$ for the remainder of column $i$ after deleting coordinate
$i$. The zero diagonal gives the exact recursion
\[
 (x_{j+1})_i=\beta_i^{\mathrm T} T_i^j z_{-i}
       +\sum_{k=0}^{j-1}(\beta_i^{\mathrm T} T_i^k \beta_i)(x_{j-1-k})_i.
\]
For a fixed sufficiently large constant $K_1$, the event
$\mathcal A=\{\|T\|_{\op}\le1/2,\ \|Y_0\|_{\op}\le K_1\sqrt p\}$
has probability tending to one, by the same net estimate as for
$H_0$. It implies
$\mathcal A_i=\{\|T_i\|_{\op}\le1/2,\
\|Y_{0,-i}\|_{\op}\le K_1\sqrt p\}$.
Conditionally on the scales, $\mathsf E_{-i}$ and $z$,
\[
 \beta_i^{\mathrm T} T_i^j z_{-i}
   =\tau^{-1}Y_{0,i}Y_{0,-i}^{\mathrm T} T_i^j z_{-i}
\]
is centred and, on $\mathcal A_i$, has sub-Gaussian norm at most
$K_2 2^{-j}\sqrt p/\tau$. The event $\mathcal A_i$ is measurable
under the conditioning. A union bound followed by integration gives
\[
 \E[\ind_{\mathcal A}\max_i |\beta_i^{\mathrm T} T_i^j z_{-i}|]
 \le K_3 2^{-j}\sqrt{p\log d}/\tau=O(2^{-j}/\sqrt d).
\]
On $\mathcal A$, $|\beta_i^{\mathrm T} T_i^k \beta_i|\le 2^{-k-2}$.
Multiplying the recursion by $2^{-(j+1)}$ and summing, the convolution
contributes at most $\sum_{k\ge0}2^{-2k-4}=1/12$ times the first sum in
\eqref{eq:weighted32}. Since $\|z\|_\infty=d^{-1/2}$, absorption and
Markov's inequality prove the first assertion.

Given the scales, $\mathsf E$ and $z$, the vectors $Z_i$ are conditionally
independent and centred. Thus
\[
 \E[\|Z^{\mathrm T} x_j\|^2\mid \Upsilon,\mathsf E,z]
 \le \|x_j\|_\infty^2\sum_i \E[\|Z_i\|^2\mid\sigma_i].
\]
The sum on the right is $\opb(dR_*)$ by its expectation.
Conditional Cauchy--Schwarz and the first bound give
$\sum_j2^{-j}\|Z^{\mathrm T} x_j\|=\opb(\sqrt{R_*})$ by the conditional Markov
inequality. The event $\mathcal A$ used above involves no factor scores
given the scales. Since $Z^{\mathrm T} Z/d\to I_r$ in probability, the second
assertion follows.

Let $\widehat S=U\Lambda U^{\mathrm T}=M\Pi_t$ and
$\widehat P=UU^{\mathrm T}$. The equation for its eigenvectors and
$HQ=QH+PH-HP$ give for every $x$
\[
 \Lambda U^{\mathrm T} Qx=U^{\mathrm T}\{PH-HP+(\Delta_*+R)Q\}x+U^{\mathrm T} QHx.
\]
On $\mathcal A\cap\{t\ge2\tau\}$ iteration yields
\[
 \widehat S Qz
  =U\sum_{j\ge0}(\tau\Lambda^{-1})^j U^{\mathrm T}
                       \{PH-HP+(\Delta_*+R)Q\}x_j.
\]
The remainder after $k\ge1$ terms is
$U\Lambda^{1-k}U^{\mathrm T} QH^kz$, of norm at most
$\tau 2^{1-2k}$, irrespective of the largest selected root. With no
selected roots the left side is zero. For the first term use
$PHx_j=\tau Px_{j+1}$ and for the diagonal part use
\[
 \|\Delta_* Qx_j\|\le
 \|\Delta_*\|_F\|x_j\|_\infty+\|\Delta_*\|_{\op}\|Px_j\|.
\]
Thus \eqref{eq:weighted32} gives
\[
 \|\widehat S Qz\|=O_{\mathrm P}(D_1),\qquad
 D_1=\tau\sqrt{R_*/d}+\sqrt{d\omega}+\omega.
\]
In particular $D_1^2/\tau=o(\sqrt p+\omega)$ since
$\tau R_*/d=o(\sqrt p)$, $d=o(\tau)$ and $\omega=o(\tau)$.
The perturbation of $FF^{\mathrm T}$ in $M$ has norm $o_{\mathrm P}(t)$.
Consequently $B=FF^{\mathrm T}-\widehat S$ has norm $O_{\mathrm P}(t)$,
by truncation of the spectrum of $M$. Splitting $z=Pz+Qz$,
using $BQz=-\widehat S Qz$ and
$0\le z^{\mathrm T} Q\widehat S Qz\le\|\widehat S Qz\|^2/t$, gives
\[
 |z^{\mathrm T} Bz|=O_{\mathrm P}(\tau R_*/d+D_1\sqrt{R_*/d}+D_1^2/\tau)
                 =o_{\mathrm P}(\sqrt p+\omega).
\]
The same order follows for $\ell_d\|\widehat Pz\|^2$ from
$\|\widehat P Qz\|\le\|\widehat S Qz\|/t$.
Finally $z^{\mathrm T} Rz=\omega(e^{\mathrm T} z)^2+O_{\mathrm P}(\sqrt\omega)$
and $z^{\mathrm T}\Delta_*z=\tr(\Delta_*)/d$. Since
$z^{\mathrm T}(H-H_0)z=(w^{\mathrm T} z)^2-\|w\|^2/d=O_{\mathrm P}(1)$ and
$\tr(\Delta_*-\Delta)/d=O_{\mathrm P}(1)$, this proves
\eqref{eq:signexpand}. The local limit and both consistency regimes
now follow as in Supplementary \S\S4.5--4.6. The argument uses no
independence between the fitted scale, the diagonal and the data.

To verify the uniform assertion for gamma scores, let
$X\sim{\rm Gamma}(a,1)$ with shape $a\ge a_0>0$ and unit scale.
For $(X-a)/\sqrt a$ the cumulant of order $j\ge2$ is
$(j-1)!\,a^{1-j/2}$. Its sixth moment is
$15+130/a+120/a^2$, uniformly bounded. The moment bounds of
\S4.1 for increasing rank therefore also apply to bounded ranks
and varying shapes. Let $r\le r_d$ with $(r_d+1)g=o(\sqrt d)$.
Under the common bounds in \S4.2 of the paper,
$\sum_j\rho_j\le C_1r_d\sqrt p=o(p)$, and independence of the
scales gives conditional centring.
For fixed $D>0$, the sum of squared variances of components
near or below the selection threshold satisfies
\[
 V^{-1}\sum_{\rho_j\le D s_d}\rho_j^2
 \le D^2 r_d g^2/d=o(1).
\]
This population bound alone would not justify data-dependent
selection. The expansion above controls the error in the observed
direction as well. If the asserted approximation failed uniformly,
some sequence would have error bounded away from zero. Since
$0\le\omega/\sqrt p\le C_2$ and
$c^2(1-r_d/p)\le V/p\le C_0^2$, pass to a subsequence on which
both ratios converge, say to $m$ and $\nu^2>0$, respectively.
By the expansion and \S4.5, the rejection probability and
$\Phi\{\omega/\sqrt{2V}-z_{1-\alpha}\}$ then have the same
limit, a contradiction.

\subsection{Level and power without conditional centring}
We first establish the one-sided assertion of Theorem~4(iii).
Take $\omega=0$ and $R_*=r+1=o(d^{1/3})$. Use the notation of
\S4.3, with $H=\mathcal O(Y_0Y_0^{\mathrm T})$,
$N=H+\Delta_*$, $M=FF^{\mathrm T}+N$ and $Q=I-P$.
Then $\|N\|_{\op}=\opb(b)$ and
\begin{equation}\label{eq:onecross}
 \|PNQe\|=\opb(g\sqrt{R_*p}).
\end{equation}
Indeed, given $Z,\Upsilon$, the conditional second moment of
$l^{\mathrm T} H e$ for any fixed unit $l$ is at most a constant times
$p$, by expanding the sum over unordered pairs. Summing over
an orthonormal basis of the columns of $Z$ gives
$\|PH e\|=\opb(\sqrt{R_*p})$. Also
$\|\Delta_* e\|=\|\Delta_*\|_F/\sqrt d=\opb(g\sqrt{R_*p})$
and $\|NPe\|\le\|N\|_{\op}\|Pe\|=\opb(\sqrt{R_*p})$.

For $t=c_1q_d$ with any fixed $1/3\le c_1\le1$ let $A_t=M\Pi_t-\ell_d\Pi_t$
and $B_t=FF^{\mathrm T}-A_t$. With probability tending to one
$A_t\succeq0$, $\rk B_t\le 2R_*$ and
$\|B_t\|_{\op}=\opb(gb)$ by interlacing and truncation. For
an independent sign direction $h$,
$\E(|h^{\mathrm T} B_t h|\mid D)\le\|B_t\|_*/d=\ops(\sqrt p)$.
For $e$ put $x=Pe$, $y=Qe$. Since $FF^{\mathrm T} y=0$,
\[
 e^{\mathrm T} B_t e=x^{\mathrm T} B_t x-2x^{\mathrm T} A_t y-y^{\mathrm T} A_t y .
\]
The first term is $\opb(gbR_*/d)=\ops(\sqrt p)$. For the other
two terms divide the selected roots at $u_*=b(d/R_*)^{1/4}$,
which exceeds $t$ with probability tending to one. Write $A_l,A_h$
for the contributions of the smaller and larger selected roots.
Completing the square gives
\[
 -2x^{\mathrm T} A_l y-y^{\mathrm T} A_l y
 \le x^{\mathrm T} A_l x\le u_*\|x\|^2
 =\opb\{\sqrt p(R_*^3/d)^{1/4}\}.
\]
For the larger roots let $U_h,\Lambda_h$ be the corresponding
eigenvectors and roots. From $QU_h=QNU_h\Lambda_h^{-1}$ and
$\Lambda_h U_h^{\mathrm T} y=U_h^{\mathrm T} Ny$ we obtain
\[
 \|A_h y\|\le\|U_h^{\mathrm T} Ny\|
 \le\|PNQe\|+\|N\|_{\op}^2/u_*.
\]
The bound is zero on the left if there is no such root. By
\eqref{eq:onecross}, $|x^{\mathrm T} A_h y|/\sqrt p$ is of order
$\opb\{gR_*/\sqrt d+(R_*^3/d)^{1/4}\}=\ops(1)$.
The remaining term $-y^{\mathrm T} A_h y$ is nonpositive. Thus
$(e^{\mathrm T} B_t e)_+=\ops(\sqrt p)$.

After removing the common diagonal contribution, the reference
score differs from $h^{\mathrm T} Hh$ by $\ops(\sqrt p)$, and the
positive part of the difference for the observation has the same
bound. To make the level argument explicit, compare the signs
using the background score $z^{\mathrm T} Hz$. A reference that exceeds
the observed background score by $2\epsilon\sqrt p$ must still
count in the adjusted upper rank unless one of these two errors
exceeds $\epsilon\sqrt p$ in the indicated direction. The expected
fraction of exceptions tends to zero by the preceding bounds.
The expected fraction within $2\epsilon\sqrt p$ tends to zero as
$d\to\infty$ and then $\epsilon\downarrow0$, by the joint normal
limit in \S4.5, applied to $H$ with $C_v$ replaced by $C$.
Hence the adjusted probability is bounded below by the background
probability up to $\ops(1)$. The latter converges in distribution
to a uniform variable by the same two-reference argument. This
proves the level bound, also for the maximum.

We next show when the two-sided approximation can be recovered.
Assume the lower bound on the weakest principal variance in
Theorem~4(iii) of the paper, with $r$ fixed and positive.
Take $\omega=o(gb)$, and let $z=e$ or one of a fixed number of
independent sign directions. Write $M=FF^{\mathrm T}+N$ with
$N=H_0+\Delta+uu^{\mathrm T}$. Thus $\|N\|_{\op}=\opb(b+\omega)=\ops(t)$.
Put $D_0=d\rho_r$. By hypothesis $D_0/(d^{2/3}\sqrt p)\to\infty$,
so $t/D_0\to0$. The smallest nonzero root of $FF^{\mathrm T}$ is at least
$D_0\{1+\ops(1)\}$. With probability tending to one, exactly $r$
roots exceed $t$. Let $\widehat P$ be their projection and
$\widehat S=M\Pi_t$. The eigenvector equation, projected
off $P$, yields
\[
 \|\widehat P-P\|_{\op}=\opb\{(b+\omega)/D_0\},\qquad
 \|FF^{\mathrm T}-\widehat S\|_{\op}\le 2\|N\|_{\op}.
\]
The second bound follows by interlacing. 

Let $v_z=(I-P)z$. For either type of direction $\|Pz\|=\opb(d^{-1/2})$.
For any unit vector $l$ fixed given $Z,\Upsilon,z$,
$l^{\mathrm T} H_0 z$ has conditional mean zero and variance at most
$C_1\tr(C_v^2)$, by summing
$(l_i z_j+l_j z_i)^2\sigma_i^2\sigma_j^2\tr(C_v^2)$ over $i<j$.
Thus $\|P H_0z\|=\opb(\sqrt p)$, since $r$ is fixed.
Also $\|Pu\|=\opb(1+\sqrt{\omega/d})$ and
$|u^{\mathrm T} z|=\opb(1+\sqrt\omega)$. Set $c_z=g\sqrt p+\omega+(b+\omega)^2/D_0$. Then
\begin{align}
 \|\widehat P N v_z\|
 &\le\|PNz\|+\|N\|_{\op}\{\|Pz\|+\|\widehat P-P\|_{\op}\}\nonumber\\
 &=\opb(c_z).
 \label{eq:leak}
\end{align}
For $A_0=FF^{\mathrm T}-\widehat S$ we have
$A_0 v_z=-\widehat P N v_z$ and
$|v_z^{\mathrm T} A_0v_z|\le 2\|\widehat P N v_z\|^2/D_0$
with probability tending to one. Consequently, by \eqref{eq:leak},
\[
 |z^{\mathrm T} A_0z|
 \le 2\|N\|_{\op}\|Pz\|^2
       +2\|Pz\|\|\widehat P N v_z\|
       +2\|\widehat P N v_z\|^2/D_0
 =\ops(\sqrt p+\omega).
\]
Indeed $c_z/\sqrt d=o(\sqrt p+\omega)$ and
$c_z^2/D_0=o(\sqrt p+\omega)$, since
$b^4/D_0^3=o(\sqrt p)$, $g^2p/D_0=o(\sqrt p)$ and
$\omega=o(D_0)$. Also
$\ell_d z^{\mathrm T}\widehat P z\le 2\ell_d\{\|Pz\|^2+
\|\widehat P-P\|_{\op}^2\}$. For the smallest permitted $D_0$ this
last crude bound need not suffice. Instead use
$\|\widehat P v_z\|\le 2\|\widehat P N v_z\|/D_0$, giving
$\ell_d z^{\mathrm T}\widehat Pz=\opb(\ell_d/d+\ell_dc_z^2/D_0^2)=\ops(\sqrt p+\omega)$.
As $M_t^\dagger=M-\widehat S+\ell_d\widehat P$, the common conclusion
of \S\S4.3 and 4.4, under their respective assumptions, is
\begin{equation}\label{eq:signexpand}
 z^{\mathrm T} M_t^\dagger z-\tr(\Delta)/d
   =z^{\mathrm T} H_0z+\omega(z^{\mathrm T} e)^2+\ops(\sqrt p+\omega).
\end{equation}
Here $(u^{\mathrm T} z)^2-\omega(z^{\mathrm T} e)^2=\opb(1+\sqrt\omega)$.

\subsection{Local limiting distribution}
Let $\omega/\sqrt p\to m<\infty$. Given $\Upsilon,Z$ and the directions
$e,h_1,h_2$, for each such $z$ the coefficient matrix of $z^{\mathrm T} H_0z$
in the independent standardized entries of $\mathsf E$ is
$\mathcal O(\Upsilon zz^{\mathrm T}\Upsilon)\otimes C_v$.
Its diagonal is zero and its norm is bounded. The conditional covariance
for directions $z,z'$ is
\[
 2\tr(C_v^2)\left\{(z^{\mathrm T}\Upsilon^2 z')^2-
                      d^{-2}\sum_i\sigma_i^4\right\}.
\]
The expression in braces converges in probability to one for the same
direction and to zero for two different draws, by the law of large numbers for the squared scales and the
conditional second moment of a sum of independent signs.
Thus each nonzero fixed linear combination with coefficients $c_j$
has a coefficient matrix $D_*$ of bounded norm and conditional variance
$v_*^2=2\tr D_*^2$ with $v_*^2/(2\tr C^2)\to\sum_j c_j^2$ in probability.

We may therefore restrict the following calculation to
$v_*^2\ge\tr(C^2)\sum_j c_j^2$, an event of probability tending to one.
For completeness we give a direct normal approximation for these
quadratic forms \citep[cf.][]{deJong1987}. Replace the entries of
$\mathsf E$ one at a time by independent standard normals. With
$D_*/v_*=(a_{ij})$, the normalized form at the $i$th replacement
is $W_i+2X_i\sum_{j\ne i}a_{ij}X_j$, where $W_i$ does not involve
$X_i$. The first two conditional moments in $X_i$ are unchanged.
Taylor expansion of the characteristic function at fixed argument
therefore bounds its change by a constant times
$(\sum_j a_{ij}^2)^{3/2}$, by the uniform sub-Gaussian bound on
the other variables. The sum of these errors is at most a constant
times $\|D_*\|_{\op}/v_*=\ops(1)$, since $\sum_{ij}a_{ij}^2=1/2$.
The normal inputs give a sum of independent centred chi-squared
variables with maximum absolute weight $\ops(1)$ and variance one.
Lyapunov's theorem, applied along further subsequences on which
the bounds hold almost surely, yields conditional convergence of
the characteristic function in probability. This proves the joint
normal limit by the Cram\'er--Wold device.
By \eqref{eq:signexpand}, after common centring and division by
$\sqrt{2\tr(C^2)}$ the limits are independent normals with variances one
and means $m/(\sqrt2\nu),0,0$, since
$(e^{\mathrm T} h_j)^2=\opb(1/d)$.
For each fixed cutoff fraction the two-reference argument for \eqref{eq:g31ms}, now
with observed normalized variable $(e^{\mathrm T} H_0e+\omega)/\sqrt{2\tr(C^2)}$,
gives the asserted power. Conditional on all the generating variables of the observations,
$H_0$ and the fitted matrix are fixed and the reference signs remain independent.

To justify maximization, put $t_1=q_d/\sqrt2$, $t_2=q_d$.
With probability tending to one $t_1>\ell_d$, so $M_t^\dagger$
is nondecreasing in the positive semidefinite order on this
interval. All reference indicators are bounded below by
$\ind\{S_{t_1}(h_j)\ge S_{t_2}(e)\}$ and above by
$\ind\{S_{t_2}(h_j)\ge S_{t_1}(e)\}$. The expansions have exactly
the same diagonal centring at both endpoints. For either crossed
comparison the limiting probability conditional on the observed
standardized score is the same normal upper tail. More explicitly,
given the generating variables the two-reference identity evaluates
the mean square error of the conditional tail as the expectation
of a product of two indicators minus twice a mixed term plus the
squared normal tail. The joint normal limit makes this error tend
to zero by continuity away from ties. The empirical fraction adds
conditional variance at most $1/(4L)$. The two bounds therefore
differ by $\ops(1)$, giving the same limit for $P_{\max}$.
For fixed $L$ the same joint argument with all $L$ directions
instead gives rejection probability tending to
$\prb\{1+\operatorname{Bin}(L,1-\Phi(X_*))\le (L+1)\alpha\}$,
where conditionally on $X_*\sim N\{m/(\sqrt2\nu),1\}$ the count
is binomial.

For the additional simulation under a specified family, divide
$J$ and its simulated values by $L+2$. Let $F_d$ denote the null
distribution function of a divided value for a particular candidate.
Under the gamma conditions in \S4.3 the preceding argument with
$m=0$ gives convergence to the uniform law, since adding the uniform
variate and changing the divisor alter the rank fraction by at most
$1/(L+1)$. The convergence is uniform in the argument and in the
candidates. Indeed along every sequence of candidates with common
moment and spectral bounds and $(r_d+1)g=o(\sqrt d)$ for a common
rank bound $r_d$, take a further subsequence with $V/p$ convergent.
The proof of \S4.3 applies on this subsequence. Monotonicity and
continuity of the uniform distribution function give the assertion.

Given $J$, the empirical fraction for each candidate at $J/(L+2)$
has variance at most $1/(4N_0)$ about its own null probability
$F_d\{J/(L+2)\}$. By Chebyshev's inequality the chance that any
error exceeds $\epsilon$ is at most
$|\mathcal F|/(4N_0\epsilon^2)$. Thus, if $|\mathcal F|=o(N_0)$,
the maximum probability differs from the original rank fraction by
$\ops(1)$, both under the null and under alternatives. The normal
power function at a fixed level follows by continuity. Consistency
follows from convergence of the original probability to zero.
This argument presumes that the family and statistic are fixed
before observing the data and all simulations are independent of $J$.

\subsection{Arbitrarily large orthogonal shifts}
Suppose $\omega/\sqrt p\to\infty$. For $\omega=o(gb)$,
\eqref{eq:signexpand} gives a difference $\omega\{1+\ops(1)\}$
between the observed and a random reference score. It remains to
consider $\omega\ge c_2gb$ for some $c_2>0$ along a subsequence.

Since $uu^{\mathrm T}\succeq\omega ee^{\mathrm T}/2-ww^{\mathrm T}$ and
$\|w\|^2=\opb(d)=\ops(b)$, \eqref{eq:finaldiag} implies
$M\succeq\omega ee^{\mathrm T}/2-C_dbI$ for $C_d=\opb(1)$.
Write $Q=I-\widehat P$ and $x=\|Qe\|^2$. No assertion on the number
of selected roots under this alternative is required. Then
\begin{equation}\label{eq:protect}
 e^{\mathrm T} M_t^\dagger e
 \ge \omega x^2/2-C_dbx+\ell_d(1-x)
 \ge \ell_d-(C_db+\ell_d)^2/(2\omega)
 =\ell_d-\ops(\ell_d),
\end{equation}
since $b^2/\omega=O(b/g)=\ops(\ell_d)$.
By \eqref{eq:finaldiag} $M-S$ has norm $\opb(b)=\ops(t)$. Hence
$\operatorname{rank}\widehat P\le r+1$ with probability tending to one and
$\|M_t^\dagger\|_{\op}=\opb(t)$. The difference
$M_t^\dagger-H_0-\Delta=S-M\Pi_t+\ell_d\widehat P$ has rank at most
$2(r+1)$ and norm $\opb(t)$. Since $H_0$ has zero diagonal,
\[
 |\tr M_t^\dagger|/d\le\|\Delta\|_{\op}+\opb(R_*t/d)=\ops(\ell_d).
\]
Given the data, $h^{\mathrm T} M_t^\dagger h$ for a uniform sign
direction $h$ has mean $\tr(M_t^\dagger)/d$ and variance at most
$2\|M_t^\dagger\|_F^2/d^2=\opb(t^2/d)=\ops(\ell_d^2)$. This proves
$h^{\mathrm T} M_t^\dagger h=\ops(\ell_d)$. The same bounds apply with the
larger cutoff for the reference and the smaller for the observation.
Together with \eqref{eq:protect}, these bounds complete the comparison
in the second case. In both cases the probability that a reference
score equals or exceeds the observed score tends to zero. The expected
randomization probability is at most this probability plus $1/(L+1)$.
The two cases suffice by passage to subsequences.

\subsection{The unadjusted test}
For fixed $r$ we derive the unadjusted power in the paper. Subtract the common
constant $\tr(G)/d$ from each score and divide by $\sqrt p$.
For $z=e,h_1,h_2$ the background contribution is
\[
 \frac{z^{\mathrm T} H_0z+\omega(e^{\mathrm T} z)^2}{\sqrt p}+\ops(1),
\]
since $(z^{\mathrm T} u)^2-\omega(e^{\mathrm T} z)^2=\opb(1+\sqrt\omega)$
and $\|u\|^2/d=\opb(1+\omega/d)$. The factor contribution is
\[
 (Z^{\mathrm T} z)^{\mathrm T} (A/\sqrt p)(Z^{\mathrm T} z)
       -\tr\{(A/\sqrt p)Z^{\mathrm T} Z/d\}.
\]
By the multivariate central limit theorem the three vectors
$Z^{\mathrm T} e,Z^{\mathrm T} h_1,Z^{\mathrm T} h_2$ tend jointly to independent
$N_r(0,I_r)$ vectors. Indeed each row is multiplied by one and
two independent random signs, so the cross covariances vanish.
The conditional characteristic functions of the centred background
forms given the factors, scales and signs converge in probability to
those of independent $N(0,2\nu^2)$ variables, as proved in \S4.5.
Their boundedness gives asymptotic independence from the factor
terms. Along further subsequences diagonalizing $A$ in convergent
orthonormal bases, rotational invariance of the limiting normals
gives the law $F_\gamma$ in the paper for the two reference scores
and its translate by $m$ for the observed score. These laws do not
depend on the subsequence. The second moment argument for
\eqref{eq:g31ms} applies with $1-F_\gamma$ in place of $1-\Phi$.
Continuity and strict increase of $F_\gamma$ prove the formula.
For $m>0$ and any $\gamma_j>0$ the power is strictly less than
$\Phi\{m/(\sqrt2\nu)-z_{1-\alpha}\}$. Indeed, conditioning the
rejection indicator on its normal summand gives a randomized test
which differs on a set of positive probability from the unique
most powerful normal upper-tail test.

For the increasing-rank example, suppose that the factors are
standard normal and independent of scale. Rotate the columns so
that $A$ is diagonal. Conditional on the directions, the centred
factor sum for each $z$ is $\sum_j\rho_j\{(Z_{\cdot j}^{\mathrm T} z)^2-1\}$
up to common centring. Its covariance with the sum for $z'$ equals
$2(z^{\mathrm T} z')^2\sum_j\rho_j^2$. For a fixed linear combination of
directions the sum of the fourth moments of the independent centred
summands divided by $p^2$ is bounded by a constant times
$(\max_j\rho_j^2/p)\sum_j\rho_j^2/p=o(1)$. Thus, after division by
$\sqrt p$, the joint limit consists of independent $N(0,2\eta)$
variables, independent also of the background limit. The same
rank argument yields $\Phi\{m/\sqrt{2(\nu^2+\eta)}-z_{1-\alpha}\}$.

\subsection{A boundary example without conditional centring}
Fix $0<\delta<1$ and $\xi>0$. Let $t=q_d$, $p=d^2$, $r=1$, $C=I_{p-1}$,
$\omega=0$, $Z_i$ independent uniform signs and
$\sigma_i^2=1+\delta Z_i$. Take independent standard Gaussian
entries of $\mathsf E$ and $\rho=\xi\sqrt p\,d^{-1/3}$.
The moment assumptions of the paired model hold but
$\E(Z_i\mid\sigma_i)\ne0$. For all the sign rules in Theorem~4, the limiting rejection probability is
\[
 1-\Phi\{z_{1-\alpha}+\delta^2/(\sqrt2\,\xi^3)\}.
\]
In particular, replacing divergence of $d^{1/3}\rho/\sqrt p$ by a
strictly positive limiting constant in part (iii) is not justified.
A modification of the final spectral rule confined to the interval
$[t/3,2t]$ gives exactly the same limit.

\begin{proof}
Write $f=Z/\sqrt d$, $\Lambda_*=d\rho$, $H=\mathcal O(Y_0Y_0^{\mathrm T})$,
$b=\sqrt{pd}$, and $M=\Lambda_* ff^{\mathrm T}+N$.
The simultaneous diagonal bound and $\sum_i w_i^4=O_{\mathrm P}(d)$
give $N=H+\Delta_*$ for a diagonal $\Delta_*$ satisfying
$\|\Delta_*\|_{\op}=o_{\mathrm P}(b)$,
$\|\Delta_*\|_F=O_{\mathrm P}(gb)$ and
$\|\Delta_* e\|=O_{\mathrm P}(g\sqrt p)$.
In particular $\|N\|_{\op}=O_{\mathrm P}(b)$. Conditional second moments
give $f^{\mathrm T} He=O_{\mathrm P}(\sqrt p)$ and
$f^{\mathrm T} Hf=O_{\mathrm P}(\sqrt p)$.

We claim that $f^{\mathrm T} H^2e/b^2\to\delta$ in probability. Conditional
on $Z$, the mean of $H^2$ is diagonal with entries
$(p-1)\sigma_i^2\sum_{j\ne i}\sigma_j^2$. The claimed limit for the
conditional mean follows from the law of large numbers applied to
$Z_i\sigma_i^2$ and $\sigma_i^2$.
For the conditional variance, the Gaussian Poincar\'e inequality gives
\[
 \operatorname{var}(f^{\mathrm T} H^2e\mid Z)
 \le 16(1+\delta)^2
       \E[\|H\|_{\op}^2\|\mathsf E\|_{\op}^2\mid Z]=O(b^2p).
\]
Indeed a perturbation $E$ in $\mathsf E$ changes $H$ to first order by
$\mathcal O\{\Upsilon(E\mathsf E^{\mathrm T}+\mathsf E E^{\mathrm T})\Upsilon\}$, of Frobenius
norm at most $2(1+\delta)\|\mathsf E\|_{\op}\|E\|_F$.
The fourth moment bounds $\E[\|H\|_{\op}^4\mid Z]=O(b^4)$ and
$\E[\|\mathsf E\|_{\op}^4\mid Z]=O(p^2)$ follow by integrating the net
tail estimate in Supplementary \S4.1. The ratio $p/b^2=1/d$ tends
to zero. Therefore, with $Q=I-ff^{\mathrm T}$,
\[
 f^{\mathrm T} N Q N e=\delta b^2+o_{\mathrm P}(b^2).
\]
Here terms involving $\Delta_*$ are negligible in operator norm,
and $f^{\mathrm T} Hff^{\mathrm T} He=O_{\mathrm P}(p)$.

As $b=o_{\mathrm P}(t)$ and $t=o_{\mathrm P}(\Lambda_*)$, the leading eigenpair
$(\lambda,\widehat f)$ with $\widehat f^{\mathrm T} f\ge0$ is the only
one selected with probability tending to one. All other roots are
$O_{\mathrm P}(b)$ in absolute value. The eigenvector equation gives
$\lambda=\Lambda_*+O_{\mathrm P}(b)$ and
$\widehat f=f+QNf/\Lambda_*+O_{\mathrm P}((b/\Lambda_*)^2)$ in Euclidean norm,
by iterating $Q\widehat f=QN\widehat f/\lambda$ once and normalizing.
Consequently
\[
 \lambda\widehat f^{\mathrm T} e
  =\Lambda_*(\widehat f^{\mathrm T} f)(f^{\mathrm T} e)
     + f^{\mathrm T} Ne + \Lambda_*^{-1} f^{\mathrm T} NQNe
     +O_{\mathrm P}(b^3/\Lambda_*^2)
  =(\delta+o_{\mathrm P}(1)) b^2/\Lambda_* .
\]
Indeed $\Lambda_*/\sqrt d$, $g\sqrt p$ and $b^3/\Lambda_*^2$ are all $o(b^2/\Lambda_*)$.
It follows that
\[
 (\lambda-\ell_d)(\widehat f^{\mathrm T} e)^2/\sqrt p
   \ \longrightarrow\ \delta^2/\xi^3,
 \qquad \Lambda_*(f^{\mathrm T} e)^2/\sqrt p=o_{\mathrm P}(1).
\]
Replacing $e$ by an independent random sign direction $h$ makes
both terms $O_{\mathrm P}(\Lambda_*/(d\sqrt p))=o_{\mathrm P}(1)$.
The diagonal contributes equally to each score. The joint limit of
$z^{\mathrm T} Hz/\sqrt{2p}$ for $z=e,h_1,h_2$ is standard normal with
independent coordinates by Supplementary \S4.5. Hence only the observed
score has a nonzero shift after subtraction of the common diagonal,
and the two-reference mean-square argument gives the stated limit.
With probability tending to one there is no eigenvalue in $[t/3,2t]$
or below $-t/3$, and $\ell_d<t/3$. Thus the bounded score and
the original scores agree on the same event.
\end{proof}

There is also a simple obstruction to uniform size control over
all mean-zero skewed distributions. Consider any test consistent
for $d$ independent $N_p(v_d,I_p)$ rows with
$d\|v_d\|^2/\sqrt p\to\infty$. Independently for each row, replace
its mean by $-(1-\pi_d)v_d/\pi_d$ with probability
$\pi_d=\lambda/d$, where $\lambda>0$. The mixture has mean zero
and covariance $I_p+(1-\pi_d)v_dv_d^{\mathrm T}/\pi_d$. On the event of
no replacements the conditional experiment is the original
alternative. Hence the lower limit of its null rejection
probability is at least $\exp(-\lambda)$. This applies to the
sign procedures by the result for $r=0$. The standardized rare
factor has no uniform moment bound above order two, and its law
varies with $d$. The example therefore does not contradict the
pointwise conclusion for a fixed skewed distribution in Theorem~4.

\section{Numerical details}
\subsection{The effect of the sign of the weights}\label{sec:splitcomp}
Take $n_1=n_2=n/2$, $\Sigma_i=I_p+(p/r)UU^{\mathrm T}$ and $U^{\mathrm T} s=0$.
Use $d_{-}=n/4$ paired residual contrasts for estimation and the other
$n_0=n/4-1$ for calibration as in Supplementary \S\ref{sec:signedsplit}.
Ordinary projection uses $\mu_j$ in place of $\mu_j-\bar\mu$
in $A_-$. Only the weights on the same $K$ estimated directions differ. For comparison we ranked squared lengths in
the true background coordinates using the same calibration rows.
All three tests have conditional size $0.05$ since $n_0+1$ is a
multiple of 20. We simulated the Gram matrix by the Bartlett decomposition
on the $p-r-1$ background coordinates perpendicular to the shift,
generating the other coordinates separately. Errors were shared across
tests, shifts and choices of $K$.

\begin{table}[htbp]
\setlength{\tabcolsep}{1pt}
\tbl{Ordinary and signed projections in 4000 samples per design}{%
\begin{tabular*}{\linewidth}{@{}r@{\extracolsep{\fill}}rrr@{\hspace{9pt}}rrr@{\hspace{10pt}}rrr@{\hspace{10pt}}rr@{}}
&&&&\multicolumn{3}{c}{Null}&\multicolumn{3}{c}{$\omega=2\sqrt{2p}$}&&\\[1pt]
$n$&$p/n^2$&$r$&$K$&Ordinary&Signed&Known&Ordinary&Signed&Known&Gain&s.e.\\[3pt]
80&1&1&1&4.63&4.83&4.83&7.70&52.75&56.75&45.05&0.87\\
80&1&1&3&4.63&5.35&4.83&7.75&51.58&56.75&43.83&0.87\\
80&16&1&1&4.83&5.28&5.58&5.50&50.70&55.55&45.20&0.86\\
80&1&3&3&5.48&5.38&5.18&7.20&44.53&55.33&37.33&0.86\\[2pt]
320&1&1&1&4.73&4.73&4.93&7.35&59.95&61.10&52.60&0.86\\
320&1&1&3&4.73&4.75&4.93&7.35&60.03&61.10&52.68&0.85\\
320&16&1&1&5.48&5.65&5.65&6.28&62.48&63.28&56.20&0.85\\
320&1&3&3&4.85&5.20&5.05&6.68&60.20&63.45&53.53&0.87\\
\end{tabular*}}\label{tab:signedsplit}
\begin{tabnote}
Rejection percentages are given under the null and under an orthogonal shift.
Known uses the true background coordinates. Gain is the power of signed projection
minus that of ordinary projection, in percentage points, with its paired Monte Carlo
standard error (s.e.).
\end{tabnote}
\end{table}

In Table~\ref{tab:signedsplit}, for $r=K=3$ and $p=n^2$, the power difference between the
background and signed tests decreased from $10.80$ to $3.25$
percentage points as $n$ increased from 80 to 320.
Ordinary projection here uses only $d_{-}$ paired contrasts to
estimate its directions. Its power can therefore be well below
the envelope in Theorem~1, which allows all $n-2$ residual contrasts
and arbitrary critical regions.

\subsection{When the selected dimension differs from the population dimension}
In the example after Theorem~4 let $p=64d^2$, $r=3$ and
$C=I_{p-3}$. Use the three principal variances
$p,\sqrt p,s_d/2$, with $s_d=\sqrt{2\log d}\,\sqrt{(p-3)/d}$.
All factors and background innovations are independent standard
normals. Independently, the squared scales take the two values
$0.7$ and $1.3$ with equal probabilities. Table~\ref{tab:transition}
reports the upper rank test with $L=499$, at $\omega=\theta\sqrt{2(p-3)}$.
The shift is in one background coordinate. For $\theta=2$, as $d$ and $L$ increase,
the probability of estimating the full rank tends to zero, whereas
power tends to $\Phi(2-z_{0.95})=0.639$. With $L$ held at 499, the
binomial expression in \S4.5 gives $0.635$ instead.
\begin{table}[htbp]
\setlength{\tabcolsep}{3pt}
\tbl{Selection and rejection percentages in 1000 samples per design}{%
\begin{tabular*}{\linewidth}{@{}r@{\extracolsep{\fill}}rrr@{\hspace{15pt}}rrrr@{}}
&&\multicolumn{2}{c}{Selection}&\multicolumn{3}{c}{Rejection}&\\[1pt]
$d$&$\theta$&$\widehat r=2$&$\widehat r=3$&Estimated&Two&Three&s.e.\\[3pt]
40&0&99.5&0.5&4.5&4.5&4.2&0.41\\
80&0&100&0&5.0&5.0&5.0&0.35\\
160&0&100&0&5.1&5.1&4.1&0.42\\[4pt]
40&2&99.5&0.5&58.0&58.0&55.4&1.08\\
80&2&100&0&58.2&58.2&57.5&0.85\\
160&2&100&0&61.1&61.1&61.3&0.69\\
\end{tabular*}}\label{tab:transition}
\begin{tabnote}
The final rank is estimated or fixed at two or three. The standard error
(s.e.) is for the difference in rejection percentages, Estimated minus
Three, in percentage points.
\end{tabnote}
\end{table}

For Fig.~2 of the paper, take $d=40$ and replace all three principal
variances by $\rho$. With $\gamma=\rho/\sqrt p$ the limiting null
variable, translated and rescaled, is $Z+\gamma\chi_3^2/\sqrt2$
for independent summands and $Z$ standard normal. We conditioned
on $\chi_3^2$ and integrated against the density of its square root,
$\sqrt{2/\pi}\,x^2\exp(-x^2/2)$, over $0<x<11$. The omitted
probability is less than $10^{-24}$. At the resulting $0.95$ quantile
minus two we evaluated the same upper probability. At each of 30
strengths the 2000 simulations used common errors and common sign
directions across strengths, with an independent seed sequence
from that for Table~2 of the paper.

\subsection{Changes in scale, background spectrum and factor distribution}
We used the design of Table~2 of the paper, with $d=40$ and
$\rho=\sqrt p$, except as indicated. Each $\sigma_i^2$ was $1-c$
or $1+c$ with equal probabilities. In the skewed case the factor
entries were independent copies of $(\chi^2_1-1)/\sqrt2$.
Unequal denotes principal variances $p,8\sqrt p,\sqrt p$.
The value $320$ of $\rho/\sqrt p$ corresponds to $\rho=p$
at $p=64d^2$ and $d=40$.
\begin{table}[htbp]
\setlength{\tabcolsep}{1pt}
\tbl{Rejection percentages in 2000 samples with 499 sign draws per sample}{%
\begin{tabular*}{\linewidth}{@{}l@{\extracolsep{\fill}}rrr@{\hspace{9pt}}rrr@{\hspace{11pt}}rrr@{\hspace{9pt}}r@{}}
&&&&\multicolumn{3}{c}{Null}&\multicolumn{3}{c}{Power at $\theta=2$}&\\[1pt]
Factors&$p/d^2$&$r$&$c$&Raw&Fixed&Selected&Raw&Fixed&Selected&$\widehat r<r$\\[3pt]
Normal&64&1&0.0&5.50&5.60&5.60&31.90&59.80&59.80&0.05\\
Normal&64&1&0.1&5.05&4.90&4.90&30.75&60.55&60.55&0.05\\
Normal&64&1&0.2&5.20&4.65&4.65&30.75&59.00&59.00&0.05\\
Normal&64&1&0.3&4.15&4.80&4.80&30.25&60.10&60.05&0.10\\
Normal&512&1&0.3&5.00&5.30&5.30&31.35&59.35&59.40&0.15\\
Normal, $\rho=p$&64&1&0.0&5.20&4.45&4.45&5.20&60.95&60.95&0.00\\
Unequal&64&3&0.3&5.50&5.25&5.25&5.55&53.95&53.95&0.10\\
Skewed&64&1&0.3&7.20&4.85&6.30&35.45&55.00&56.45&5.05\\
Skewed&64&3&0.3&4.85&5.05&8.65&19.75&48.30&52.60&32.20\\
\end{tabular*}}\label{tab:extra}
\begin{tabnote}
Raw uses $z^{\mathrm T} Gz$. Fixed and Selected differ only in the final rank,
$r$ or $\widehat r$. The last column gives the percentage of samples in which
the rank was underestimated at $\theta=2$.
\end{tabnote}
\end{table}
Changes in $c$ had little effect in the Gaussian factor comparison.
For skewed factors the observed null rejection percentage in
Table~\ref{tab:extra} with $r=3$ has estimated standard error $0.63$.
The simulations in \S5.7 use independent samples to examine this difference.

Table~\ref{tab:largeshift} compares the two values assigned to the
selected roots for $r=1$, $c=0.3$, $\rho=\sqrt p$, $p=64d^2$ and normal factors.
The same noise and sign draws were used for all shifts.
\begin{table}[htbp]
\setlength{\tabcolsep}{3pt}
\tbl{Rank selection and rejection percentages for the sign test}{%
\begin{tabular*}{\linewidth}{@{}l@{\extracolsep{\fill}}rrrrrrr@{}}
$\theta$&0&2&6&16&128&2048&32768\\[3pt]
Two selected&0&0&0.10&98.40&99.90&99.90&99.90\\
Set to zero&5.00&59.70&99.90&1.45&0&0&0\\
Set to $\ell_d$&4.80&60.05&100&100&100&100&100\\
\end{tabular*}}\label{tab:largeshift}
\begin{tabnote}
The first row gives the percentage of samples in which two components were
selected. The remaining rows give rejection percentages for the two values
assigned to the selected roots.
\end{tabnote}
\end{table}

The choice of $g_d$ affects both selection and the value assigned
to the selected roots. For Table~\ref{tab:sens} we used new samples with
$g_d=u\sqrt{2\log d}$, changing all imputation thresholds, $q_d$ and $\ell_d$ together. All three choices
of $u$ use the same samples and sign directions. The first two designs
have three normal factors with variances $\sqrt p/2$ or $\sqrt p$.
Student uses independent $t_3/\sqrt3$ factors, with principal variances
$\sqrt p$. For the dispersed background one coordinate, that of the shift,
has variance one, and equal numbers of the other coordinates have
variances $1/4$ and $7/4$. We take $\omega=2\sqrt{2\tr(C^2)}$ under
the alternative in all six designs. The mixed design has three
principal variances $\sqrt p(1,0.5,0.15)$. The last design has nine
of size $\sqrt p$, so that $r>K_0=8$. The last three designs use normal
factors. All unspecified settings are as in the paired comparison
with $d=40$, $p=64d^2$, $c=0.3$ and three variances $\sqrt p$.

\begin{table}[htbp]
\setlength{\tabcolsep}{3pt}
\tbl{Sensitivity to the threshold multiplier $u$ in 1200 samples per design}{%
\begin{tabular*}{\linewidth}{@{}l@{\extracolsep{\fill}}rrrrrr@{}}
Design&$u$&Null&Power&Fixed power&$\widehat r<r$&$\widehat r>r$\\[3pt]
Half&0.8&4.42&58.42&58.83&22.92&1.08\\
&1.0&4.42&56.83&58.33&78.33&0.00\\
&1.25&4.17&49.08&59.92&99.00&0.00\\[4pt]
Unit&0.8&5.42&56.42&56.50&0.00&2.92\\
&1.0&5.33&56.75&56.75&1.42&0.00\\
&1.25&5.08&55.33&57.25&17.25&0.00\\[4pt]
Student&0.8&5.25&55.75&55.75&8.83&1.33\\
&1.0&5.25&53.83&56.00&38.50&0.00\\
&1.25&5.25&47.92&55.75&75.83&0.00\\[4pt]
Dispersion&0.8&4.50&57.33&57.25&0.67&2.67\\
&1.0&4.58&57.00&57.58&10.33&0.00\\
&1.25&4.50&53.92&56.83&46.08&0.00\\[4pt]
Mixed&0.8&6.00&56.92&55.00&92.92&0.08\\
&1.0&5.92&55.33&54.25&100.00&0.00\\
&1.25&5.92&51.25&54.92&100.00&0.00\\[4pt]
Nine&0.8&4.67&40.17&40.42&45.67&0.00\\
&1.0&4.42&33.50&40.25&92.42&0.00\\
&1.25&5.42&20.08&36.33&100.00&0.00\\
\end{tabular*}}\label{tab:sens}
\begin{tabnote}
All entries after $u$ are percentages. For the fixed-rank test only
the final rank is set to the true value. The last two columns give the frequencies of
underestimation and overestimation of the rank under the alternative.
\end{tabnote}
\end{table}
Lowering the multiplier reduced underestimation for the half-strength
design. For the dispersed background the frequency of overestimation
at $u=0.8$ was $2.67\%$ after updating. With nine components the
estimated dimension was too small in $92.42\%$ of samples at $u=1$.
Changing the multiplier throughout differs from changing only the
final cutoff as in Table~3 of the paper.

In all experiments with Gaussian background and diagonal $C$,
a block of $q$ independent normal columns with common variance
$\lambda$, excluding the shift coordinate, contributes
$\lambda\Upsilon W_q\Upsilon$ to the Gram matrix, where
$W_q$ is a standard $d$-dimensional Wishart matrix with $q$ degrees
of freedom. We generated it by the Bartlett decomposition.
The shift coordinate and the factor columns were generated separately.

\subsection{Pointwise power with one dominant direction}
In the Gaussian model of Theorem~1 let $n_1=n_2=n/2$,
$\Sigma_i=I_p+p uu^{\mathrm T}$, $\|u\|=1$ and $t=p/n^2$. We compare
two critical regions for the same nonnegative quadratic form, the
squared length of the projection of $X$ onto the orthogonal complement
of the span of the residual contrasts. The alternative has
$u^{\mathrm T} s=0$ and $\omega=\|s\|^2=2\sqrt{2p}$.
Up to translation and scale, the limiting null variable is $Z+\sqrt{t/2}\,\chi^2_1$ with independent
summands. Its distribution function is
$F_t(x)=2\int_0^\infty\Phi(x-\sqrt{t/2}\,v^2)\phi(v)\,dv$,
where $\phi$ is the standard normal density. Take $N=100\,000$
intervals of equal null mass numbered from the right. The 5000 intervals of largest probability
under $F_t(\cdot-2)$ have ranks $1$--$5000$, $632$--$5631$,
$10\,005$--$15\,004$ and $25\,865$--$30\,864$ in order of increasing
$t$ in Table~\ref{tab:envelopes}. The powers $0.534$, $0.319$,
$0.167$ and $0.118$ changed by less than $10^{-6}$ on doubling $N$.
They agree to three decimals with the independently evaluated
upper bound $0.05c+\int\{f_t(x-2)-cf_t(x)\}_+\,dx$, where $f_t=F_t'$
and $c=f_t(x_0-2)/f_t(x_0)$ at the left endpoint $x_0$ of the
selected region. Upper-tail powers were $0.534$, $0.315$, $0.121$
and $0.077$.

\begin{table}[htbp]
\setlength{\tabcolsep}{3pt}
\tbl{Rejection percentages at level $5\%$ in 4000 paired replications}{%
\begin{tabular*}{\linewidth}{@{}r@{\extracolsep{\fill}}r@{\hspace{14pt}}rrr@{\hspace{16pt}}rrr@{}}
&&\multicolumn{3}{c}{Null}&\multicolumn{3}{c}{Orthogonal shift}\\[1pt]
$n$&$t$&Upper&Interval&Known&Upper&Interval&Known\\[3pt]
80 & 0.25 & 4.78 & 4.78 & 5.05 & 48.15 & 48.15 & 61.48 \\
80 & 1 & 4.75 & 4.48 & 5.45 & 31.05 & 31.83 & 64.18 \\
80 & 4 & 5.03 & 5.68 & 5.65 & 11.68 & 18.03 & 63.50 \\
80 & 16 & 5.10 & 4.68 & 5.10 & 7.38 & 12.20 & 63.05 \\[2pt]
160 & 0.25 & 5.15 & 5.15 & 4.85 & 51.20 & 51.20 & 62.18 \\
160 & 1 & 5.00 & 5.05 & 5.18 & 32.13 & 32.33 & 64.40 \\
160 & 4 & 4.50 & 5.33 & 5.10 & 11.75 & 17.15 & 64.03 \\
160 & 16 & 4.88 & 5.48 & 4.93 & 7.38 & 11.95 & 65.23 \\
\end{tabular*}}\label{tab:envelopes}
\begin{tabnote}
Upper and Interval use all $n-2$ residual contrasts. Upper uses the first
5000 ranks and Interval the ranks specified in the text. Known projects
off $u$ alone and uses the upper $5\%$ point of $\chi^2_{p-1}$.
\end{tabnote}
\end{table}

Both projection tests use the same $99\,999$ independent null draws
per design from the marginal law derived below, with known population
eigenvalues. We generated the Gram matrix of the residual contrasts and
$X$ by the Bartlett decomposition for the $p-2$ coordinates orthogonal
to $u$ and $s$, adding the contributions of the other two coordinates
separately. Under the null we used the same coordinate axes. Given the
marginal reference sample, the standard error of any one percentage
is at most $0.80$ percentage points. Across
reference samples the null mass of 5000 consecutive ranks has the
$\operatorname{Beta}(5000,95000)$ law with standard deviation
$0.069$ percentage points.

At $n=160$ and $t=16$, replacing the upper tail by the interval
increased power from $7.38\%$ to $11.95\%$. The critical region
was chosen for the specified alternative. Both tests used all
$n-2$ residual contrasts to estimate the projection. Reserving
contrasts for calibration changes both the projection and the
reference distribution.

\subsection{The cost of reserving residual contrasts for calibration}
In a separate experiment (Table~\ref{tab:heldout}) we took $n=160$, $p=16n^2$ and the same
orthogonal shift. We reserved $n_0$ pairs of residual contrasts, one
contrast from each group per pair, leaving $\ell=158-2n_0$ contrasts
for projection. The difference within each reserved pair, divided
by $\sqrt 2$, is an independent draw from the null law of $X$.
At $\ell=80$ we also used just the first 19 of the 39 available pairs.

Let $J_0$ be the rank of the observed form among $N$ values in decreasing
order. The upper tail uses $J_0/N\le0.05$. The marginal interval uses ranks
$25\,865$--$30\,864$ of $100\,000$ as in Table~\ref{tab:envelopes}.
For reserved pairs the limiting interval $(0.258636,0.308636]$
for $J_0/N$ gives rank 6 of 20 or ranks 11 and 12 of 40. By exchangeability the
size is $0.05$ conditional on the projection for reserved pairs and
marginally for the simulated reference. Given the projection and
observed form, $J_0-1$ for reserved pairs is binomial with $N-1$
trials and success probability equal to the conditional null upper
tail at the observation.

\begin{table}[htbp]
\setlength{\tabcolsep}{3pt}
\tbl{Rejection percentages at level $5\%$ for projection off $\ell$ residual contrasts}{%
\begin{tabular*}{\linewidth}{@{}r@{\extracolsep{\fill}}l@{\hspace{14pt}}rr@{\hspace{16pt}}rrr@{}}
&&\multicolumn{2}{c}{Null}&\multicolumn{2}{c}{Orthogonal shift}&\\[1pt]
$\ell$&Calibration&Upper&Interval&Upper&Interval&s.e.\\[3pt]
158 & Marginal & 4.97 & 5.01 & 7.59 & 11.80 & 0.035\\[2pt]
120 & Marginal & 5.00 & 4.99 & 6.86 & 9.57 & 0.030\\
120 & 19 pairs & 5.00 & 4.97 & 7.06 & 9.03 & 0.028\\[2pt]
80 & Marginal & 5.05 & 4.98 & 6.15 & 7.24 & 0.028\\
80 & 19 pairs & 5.02 & 4.99 & 6.27 & 7.54 & 0.027\\
80 & 39 pairs & 5.02 & 5.00 & 6.23 & 7.51 & 0.026\\
\end{tabular*}}\label{tab:heldout}
\begin{tabnote}
Marginal calibration uses the population eigenvalues. The last column gives
the Monte Carlo standard error (s.e.) of the power of the interval test in
percentage points.
\end{tabnote}
\end{table}

Each of 100 independent batches used $10^4$ draws per hypothesis
and $99\,999$ new marginal references at each $\ell$. Tests at the
same $\ell$ shared observations. Standard errors are the standard
deviations of batch percentages or differences divided by ten.

To obtain the sampling laws, put $q=p-\ell$. In coordinates with
first axis $u$, the matrix of $\ell$ residual contrasts has the form
$[\sqrt{1+p}\,g, W_0]$, where $g$ and $W_0$ have independent standard
normal entries. The squared length $\zeta$ of the projection of $u$
off the row space is
\[
 \zeta=\{1+(1+p)g^{\mathrm T}(W_0W_0^{\mathrm T})^{-1}g\}^{-1}.
\]
It has the same distribution as $U/\{U+(1+p)V\}$ for independent
$U\sim\chi^2_q$ and $V\sim\chi^2_\ell$.
Indeed, conditional on $g$, rotate the rows to put $g$ along the
first axis. The squared length of the first row of the rotated $W_0$
after projection off the other rows has law $\chi^2_q$ independent
of $V=\|g\|^2$. This gives the identity by the Schur complement.
Write $\tau=1+p\zeta$. Given $\zeta$, the
null form has law $\chi^2_{q-1}+\tau\chi^2_1$. Each marginal
reference uses a fresh $\zeta$, whereas all reserved pairs share
the observed projection. For $s\perp u$, rotational symmetry in
$u^\perp$ gives the alternative law
\[
 \chi^2_{q-1}(\omega A_2)
 +\{\sqrt{\tau}\,Z+\sqrt{\omega(1-\zeta)A_1}\}^2,\qquad
 (A_1,A_2,A_3)\sim{\rm Dirichlet}\{1/2,(q-1)/2,(\ell-1)/2\}.
\]
The normalized projection of $u$ has squared inner product $\zeta$
with $u$. Its component in $u^\perp$ gives one direction, and the
retained space in $u^\perp$ gives $q-1$ others. The $A_j$ are the
fractions of $\omega$ in these two spaces and their complement in
$u^\perp$, independent of $\zeta$. Given the $A_j$ and $\zeta$, the
noncentral chi-squared variable and standard normal $Z$ are independent.

With 19 pairs, reducing $\ell$ from 120 to 80 gave an estimated
loss of $1.481$ percentage points in interval power (standard error
$0.036$). At $\ell=80$ the difference, 19 minus 39 pairs, was
$0.031$ points (paired standard error $0.032$), too small to
establish its sign. These ranks were prespecified from the limiting
experiment and need not maximize finite-sample power.

\subsection{Joint estimation, a larger rank limit and unequal sample sizes}
\label{sec:gaussianextra}
For a comparison using all rows to estimate the directions,
let $J$ project off the leading $k$ eigenvectors of $G$, with
$k$ chosen as in the paper. Let $P_R$ be the upper rank probability
of $e^{\mathrm T} JGJe/(e^{\mathrm T} Je)$, using $B=199$ directions.
For $k>0$ let $P_L$ be the upper beta probability of $1-e^{\mathrm T} Je$
with parameters $k/2,(d-k)/2$. Under the null, conditional on the
roots, the length of $Je$ is independent of its direction in the
random eigenbasis. Thus $P_L$ is uniform and independent of $P_R$,
which is uniform on its grid. The lower probability of the product
$P_R P_L^{1/\sqrt d}$ is
\[
 (B+1)^{-1}\sum_{j=1}^{B+1}
 \min\left[1,\{(B+1)P_R/j\}^{\sqrt d}P_L\right].
\]
This gives the joint test in Table~\ref{tab:gaussianextra}. When
$k=0$ use $P_R$ alone.

The first eight rows use the samples in Table~1 of the paper.
The next four rows use nine principal variances and compare
two upper limits $K$ on the same samples. Fixed uses $k=9$
even when $K=8$. In the last two rows $n_1=40$, $n_2=64$ and
$\Sigma_1=(1+a_2/2)\Omega$, $\Sigma_2=(1-a_1/2)\Omega$.
Here $\Omega$ has diagonal blocks $\rho I_3$ and $I_{p-3}$.
The only nonzero entry of $H$ is $H_{11}=0.6\sqrt\rho$,
so that the shifted background coordinate has correlation $0.6$
with the first coordinate in $\s$. The background coordinates
still have identity covariance. We simulated $D$ directly from
its Gaussian row distribution.

\begin{table}[tbp]
\setlength{\tabcolsep}{1pt}
\tbl{Rejection percentages in 2000 Gaussian samples per design}{%
\begin{tabular*}{\linewidth}{@{}r@{\extracolsep{\fill}}rrr@{\hspace{6pt}}rrr@{\hspace{7pt}}rrrrrr@{\hspace{5pt}}r@{}}
&&&&\multicolumn{3}{c}{Null}&\multicolumn{6}{c}{Power at $\theta=2$}&\\[1pt]
$n_2$&$r$&$\rho/\sqrt p$&$K$&Ordinary&Signed&Joint&Raw&Ordinary&Signed&Joint&Fixed&Known&$k<r$\\[3pt]
40&1&0.5&8&5.10&5.20&5.35&52.30&53.30&59.40&59.00&59.60&62.85&7.90\\
40&1&1&8&5.15&4.90&5.05&31.95&36.50&59.90&60.30&59.90&63.25&0.00\\
40&1&2&8&4.75&4.75&4.60&14.15&17.45&58.15&58.10&58.15&62.30&0.00\\
40&1&320&8&4.90&5.60&5.45&5.25&6.25&59.95&59.80&59.95&62.90&0.00\\[4pt]
40&3&0.5&8&4.85&4.85&5.45&37.75&40.05&53.15&53.85&55.25&64.35&68.05\\
40&3&1&8&4.30&4.40&4.35&17.50&19.55&56.45&57.35&56.40&65.15&0.75\\
40&3&2&8&5.65&4.40&4.20&9.90&11.35&57.00&57.50&57.00&66.55&0.00\\
40&3&320&8&4.80&4.90&4.80&4.60&5.25&55.20&55.20&55.20&61.90&0.00\\[4pt]
40&9&1&8&3.95&4.40&4.25&10.25&11.20&26.40&35.25&39.50&63.05&100.00\\
40&9&1&12&4.00&4.15&4.80&10.25&11.30&33.20&40.30&39.50&63.05&76.65\\
40&9&320&8&5.85&6.05&5.75&5.75&5.95&6.05&5.75&42.70&62.75&100.00\\
40&9&320&12&5.70&5.35&5.25&5.75&5.75&42.70&43.35&42.70&62.75&0.00\\[4pt]
64&3&1&8&5.40&4.65&4.50&17.10&20.00&54.50&54.65&54.55&62.55&0.60\\
64&3&320&8&5.00&5.15&5.00&4.30&5.60&56.45&56.15&56.45&63.75&0.00\\
\end{tabular*}}\label{tab:gaussianextra}
\begin{tabnote}
Ordinary and Signed use the selected rank $k$. Joint uses the product
probability and Raw the squared length. Fixed uses signed weights at $k=r$.
Known uses the background coordinates. The last column gives the percentage
of samples in which $k<r$ at $\theta=2$.
\end{tabnote}
\end{table}

For $r=9$, raising $K$ from eight to twelve increased signed power by
$6.80$ and $36.65$ percentage points for $\rho=\sqrt p$ and $p$,
respectively (paired standard errors $0.71$ and $1.23$).
At $\rho=p$ the larger limit gave the true rank in every sample,
yet power was $20.05$ points below that for the known subspace
(paired standard error $1.12$). With nine variances $\sqrt p$,
the joint test was more powerful than the selected signed test at
both limits. For $r=1$, $\rho=p$ we also took $\theta=2048$ and
$\omega=8dp$. The selected signed and joint tests rejected in all
2000 samples at both shifts. Using $P_R$ alone gave $5.70\%$ and
$5.25\%$ rejections, respectively.

\subsection{Asymmetric factors}\label{sec:skew}
In Table~\ref{tab:skew} we used independent standardized factor
scores with the indicated laws, a standard normal background and
independent pair variances $0.7$ or $1.3$ with equal probabilities.
In the second part we differenced two independent copies of each
score and divided by $\sqrt2$. Thus the subjects have skewed scores
but the differences are symmetric. The Bernoulli success probability
was $0.05$. We took $p=64d^2$, $\rho=f\sqrt p$ and $L=499$, with a
shift in one background coordinate. We chose the cutoff interval in
preliminary experiments using separate samples.

\begin{table}[htbp]
\setlength{\tabcolsep}{1pt}
\tbl{Rejection percentages at nominal level $5\%$ in $N$ samples}{%
\begin{tabular*}{\linewidth}{@{}l@{\extracolsep{\fill}}rrrr@{\hspace{7pt}}rrrr@{\hspace{9pt}}rrr@{\hspace{9pt}}rrr@{}}
&&&&&\multicolumn{4}{c}{Null}&\multicolumn{3}{c}{Power}&\multicolumn{3}{c}{Size-adjusted power}\\[1pt]
Law&$d$&$r$&$f$&$N$&H&L&M&F&H&L&M&H&L&M\\[3pt]
\multicolumn{15}{@{}l}{\itshape Factor scores in the differences}\\[1pt]
$\chi^2_1$&40&3&1&8000&8.05&4.10&3.79&3.93&50.71&45.03&43.45&39.04&48.47&48.96\\
$\chi^2_1$&40&3&0.75&6000&8.78&5.62&4.85&4.98&53.88&48.10&45.12&40.14&45.34&45.64\\
$\chi^2_1$&40&3&0.5&6000&6.98&6.33&4.90&5.57&55.33&54.17&48.47&47.17&49.20&48.89\\
$\chi^2_1$&40&1&1&4000&6.53&5.15&4.60&5.15&58.53&55.88&54.10&53.09&55.54&55.59\\
$\chi^2_1$&40&6&1&6000&9.43&5.70&4.92&4.08&41.38&34.97&31.70&25.35&32.54&31.84\\
$\chi^2_1$&40&6&0.5&4000&7.55&7.25&5.50&5.15&44.88&46.70&38.18&35.47&37.69&35.94\\
Exp.&40&3&1&4000&4.75&4.05&3.68&3.85&50.60&49.50&48.10&51.56&53.55&54.29\\
Norm.&40&3&1&4000&5.08&4.90&4.70&5.05&54.58&53.83&52.65&54.75&54.38&54.17\\
$\chi^2_1$&80&3&1&3000&4.07&3.90&3.80&3.83&55.60&55.80&55.33&60.86&61.28&61.19\\
$\chi^2_1$&80&6&1&2500&4.72&3.64&3.64&3.64&48.16&47.64&47.44&49.32&54.36&54.56\\
$\chi^2_1$&160&3&1&1500&4.33&4.33&4.33&4.33&59.47&59.47&59.47&61.53&61.53&61.53\\
Bern.&40&3&1&3000&14.37&9.53&9.50&7.97&59.10&37.43&37.23&30.11&24.09&24.22\\
Norm.&40&6&0.5&2000&5.25&5.60&3.05&5.45&42.40&47.65&36.70&41.18&45.47&44.82\\[4pt]
\multicolumn{15}{@{}l}{\itshape Differences of exchangeable scores}\\[1pt]
$\chi^2_1$&40&3&1&3000&4.87&4.57&4.20&4.80&54.57&54.73&52.30&54.89&56.73&55.23\\
Bern.&40&3&1&3000&4.63&4.80&4.20&5.00&54.60&54.03&51.73&55.80&54.74&54.42\\
$\chi^2_1$&40&6&1&3000&4.93&4.80&3.73&4.67&46.27&49.07&42.87&45.91&50.87&49.67\\
\end{tabular*}}\label{tab:skew}
\begin{tabnote}
H, L and M denote $P(q_d)$, $P(q_d/\sqrt 2)$ and $P_{\max}$, respectively.
F fixes the final rank at $r$. Exp., Norm. and Bern. denote exponential,
normal and Bernoulli scores. Both power comparisons use $\theta=2$.
Adjusted power uses estimated null quantiles.
\end{tabnote}
\end{table}

We formed two sets of replicates from alternate batches of 100,
keeping each null and alternative pair together. For each rule we
estimated the lower $5\%$ quantile of the null ranks in one set and
applied it to the other, then interchanged the sets. At a tie we
used the rejection probability giving exactly $5\%$ in the estimation
set. The resulting null percentages ranged from $4.84$ to $5.61$.
This comparison requires the simulated null law. For six normal
factors the difference in power between L and M fell from $10.95$
to $0.66$ points after this adjustment. In the first row the power of M exceeded
that of H by $9.92$ points after adjustment. The respective standard errors
were $1.55$ and $1.12$ points, from 1800 paired bootstrap samples
drawn within sets, re-estimating both quantiles each time.

In the first row 479 of 644 null rejections by H occurred when fewer than
three components were selected. For Bernoulli scores in the first part a column has probability
$0.95^{40}=0.129$ of no successes. All its entries then have the
same sign despite centring. Even F rejected in $7.97\%$ of null samples.

In the boundary example of \S4.8 the mean of $f^{\mathrm T} H^2e/(pd)$ is
$\delta(1-1/d)(1-1/p)$ by the conditional diagonal calculation.
For $\delta=0.8$, $p=d^2$ and $d=40,80,160,320$, the sample means
were $0.782,0.787,0.792,0.798$ in 5000, 2500, 1200 and 500 samples
respectively (standard errors below $0.006$). With an independent
sign determining each variance the means were within $0.009$ of zero.
This comparison concerns the second-order term only. At $\xi=1$ the ratio
$\rho/s_d$ is below one throughout this range. At $d=320$ only
$1.40\%$ of 500 separate null samples selected the component.

\subsection{Variation between background eigenvalues and between subjects}
For Table~\ref{tab:disp} take $d=40$, $p=64d^2$ and let the shift
coordinate have unit variance. Of the $p-r-1$ remaining background
variances, $\lfloor(p-r-1)/10\rfloor$ equal $1+9u$ and the rest
equal $1-u$, where $u=\sqrt{(v-1)/9}$ and $v=1,2,4,8$.
Then $\kappa=v+O(1/p)$ and $\omega=\theta\sqrt{2V}$ uses the
actual value of $V$. The factor scores are standard normal.
The squared scales and the number of sign draws are as in \S\ref{sec:skew}.
For Table~3 of the paper take $v=1$ and vary $d$ and $r$.
For the background comparison we used the same sign draws on the
true background rows. Changing the final cutoff leaves the
imputed matrix and the replacement value fixed.

\begin{table}[htbp]
\setlength{\tabcolsep}{1pt}
\tbl{Effect of estimating $V$ for different background spectra in 1500 samples per setting}{%
\begin{tabular*}{\linewidth}{@{}r@{\extracolsep{\fill}}rc@{\hspace{8pt}}rrr@{\hspace{10pt}}rrr@{\hspace{10pt}}rrrr@{}}
&&&\multicolumn{2}{c}{Mean rank}&&\multicolumn{3}{c}{Null}&\multicolumn{3}{c}{Power}&\\[1pt]
$v$&$r$&$f$&Initial&H&Ratio&Initial&H&L&Initial&H&L&s.e.\\[3pt]
1&0&--&0.00&0.00&1.00&5.00&5.00&5.20&62.87&62.80&59.67&0.07\\
1&3&1&2.99&2.98&1.00&4.93&5.07&5.33&57.07&56.93&57.27&0.19\\
2&0&--&1.75&0.00&1.01&4.20&4.80&4.67&55.47&64.13&62.60&1.08\\
2&3&1&3.86&2.76&1.02&4.13&4.67&4.47&51.40&56.27&57.47&1.03\\
4&0&--&6.73&0.00&1.00&4.00&5.47&5.60&40.67&63.07&62.00&1.43\\
4&3&1&8.05&2.01&1.03&4.60&6.33&6.60&37.93&53.47&55.47&1.44\\
8&0&--&11.88&0.00&0.98&4.93&5.00&5.07&31.93&61.00&59.80&1.46\\
8&3&1&12.66&1.01&1.02&5.40&5.40&5.33&30.87&52.73&56.87&1.54\\
8&3&320&12.77&3.00&1.02&4.00&5.47&5.20&29.60&52.80&51.67&1.46\\
\end{tabular*}}\label{tab:disp}
\begin{tabnote}
Here $f=\rho/\sqrt p$. Mean ranks and the mean ratio $\widehat V_2/V$
refer to $\theta=2$. Initial refers to the first estimate of the trace. H and L use
the final cutoffs $q_d$ and $q_d/\sqrt 2$, respectively. The last column
gives the paired standard error (s.e.) of the power gain of H over
Initial, in percentage points.
\end{tabnote}
\end{table}
With nine variances $\sqrt p$ and $d=40$ on a spherical background,
the mean ratio $\widehat V_2/V$ was $1.33$. Updating then reduced
power from $37.55\%$ to $34.35\%$ at the higher cutoff.

At the dimensions of the expression study, $d=43$ and $p=13\,771$,
take $v=5.6$ as above, normal factors of variance $20\sqrt p$
and independent equiprobable squared scales $0.6,1.4$.
For each spectrum we used 2500 samples and 1999 signs per sample
with a single pairing. At $r=4,8,12$, the fitted rank was always
correct. Null percentages were $5.12,5.36,4.56$ and powers at
$\theta=2$ were $54.36,43.00,32.28\%$ for $P^\dagger$, compared
with $4.76,5.12,5.60\%$ without adjustment and
$61.72,60.84,62.72\%$ with the background alone.

For the comparison in Table~\ref{tab:scales}, take independent
samples of size 43 and $p=13\,771$. Each subject has one independent
$N(0,p)$ score and a standard normal background multiplied by
$\sqrt{1\pm c_1}$, with independent equiprobable signs. Pair by
position. The variance multiplier for a difference divided by
$\sqrt2$ is the average of two subject multipliers. With identical
residual bases the Gaussian contrast matrix is an orthogonal
transform of the paired differences, so we used the same Gram
matrix with $e$ the normalized constant vector. There were 199
reference directions of each kind. For $c_1>0$ the marginal rows
are scale mixtures, although the two groups have equal covariances.
\begin{table}[htbp]
\setlength{\tabcolsep}{3pt}
\tbl{Effect of variation in scale on rejection percentages in 2000 samples per setting}{%
\begin{tabular*}{\linewidth}{@{}r@{\extracolsep{\fill}}rrr@{\hspace{18pt}}rrrr@{}}
&\multicolumn{3}{c}{Null}&\multicolumn{3}{c}{Power at $\theta=2$}&\\[1pt]
$c_1$&Rotation&$P^\dagger$&$P_{\max}$&Rotation&$P^\dagger$&$P_{\max}$&s.e.\\[3pt]
0.00&5.30&5.40&4.85&60.10&59.55&57.40&0.59\\
0.05&3.00&5.15&4.65&49.00&59.50&57.35&0.75\\
0.10&0.60&5.25&4.70&25.80&59.30&57.10&1.06\\
0.20&0.00&5.30&4.80&2.55&59.35&57.25&1.11\\
0.30&0.00&5.00&4.25&0.30&60.20&57.40&1.10\\
\end{tabular*}}\label{tab:scales}
\begin{tabnote}
Here $c_1$ is the coefficient of variation of the background variances.
The last column gives the paired standard error (s.e.) of the power difference
between $P^\dagger$ and the rotation test, in percentage points.
\end{tabnote}
\end{table}

\subsection{Several skewed factors of moderate variance}
Table~\ref{tab:gamma} repeats \S5.7 with standardized gamma scores
(shape $0.2$, unit scale before standardization). Each row uses
fresh samples, 499 common signs per sample and separate null
quantiles. The last three rows vary the factor law.

\begin{table}[htbp]
\setlength{\tabcolsep}{1pt}
\tbl{Rejection percentages for $r$ principal variances of size $f\sqrt p$ in $N$ samples}{%
\begin{tabular*}{\linewidth}{@{}l@{\extracolsep{\fill}}rrrr@{\hspace{7pt}}rrrr@{\hspace{9pt}}rr@{\hspace{9pt}}rrrr@{}}
&&&&&\multicolumn{4}{c}{Null}&\multicolumn{2}{c}{Power}&\multicolumn{4}{c}{Size-adjusted power}\\[1pt]
Law&$d$&$r$&$f$&$N$&H&L&M&B&H&B&H&L&M&B\\[3pt]
Gamma&40&3&0.5&8000&6.09&5.80&4.76&5.06&53.80&48.73&49.32&48.86&48.19&48.38\\
Gamma&40&3&1&8000&10.76&6.28&5.79&5.14&52.63&41.59&33.59&35.99&36.24&40.82\\
Gamma&40&6&0.5&8000&6.75&6.94&4.98&4.84&46.31&42.18&40.51&41.35&40.42&42.94\\
Gamma&40&6&0.75&4000&10.65&8.00&6.70&5.20&46.60&35.25&27.83&29.46&29.61&34.19\\
Gamma&40&6&1&8000&13.25&8.68&7.63&5.68&44.46&31.64&21.92&23.23&22.79&28.85\\
Gamma&40&9&0.5&8000&6.34&7.24&4.84&4.86&39.66&38.09&35.48&35.48&34.81&38.74\\
Gamma&40&9&1&8000&12.45&9.09&7.25&6.03&36.39&25.43&16.97&19.63&19.71&21.67\\
Gamma&80&6&1&4000&10.50&3.73&3.55&3.48&47.43&38.70&27.91&42.63&42.91&45.81\\
Gamma&160&6&1&2000&3.10&2.90&2.90&3.95&53.10&52.65&59.40&60.10&60.10&56.85\\
Gamma&160&9&1&2000&3.55&3.30&3.30&3.85&45.65&46.10&53.55&53.81&53.81&51.83\\
Norm.&40&6&0.5&4000&5.05&5.03&2.93&5.03&40.70&48.18&40.33&47.29&45.36&48.31\\
$\chi^2_1$&40&6&1&4000&9.68&5.35&4.73&4.78&41.28&35.05&25.05&32.70&32.47&36.18\\
Bern.&40&3&1&4000&15.43&10.00&9.88&7.80&60.93&32.58&32.51&23.51&23.67&23.33\\
\end{tabular*}}\label{tab:gamma}
\begin{tabnote}
H, L, M and B denote $P(q_d)$, $P(q_d/\sqrt 2)$, $P_{\max}$ and
$P_{\rm b}$, respectively. B bounds the roots. Norm. and Bern. denote
normal and Bernoulli scores. The last four columns use separate null
quantiles for each row and test.
\end{tabnote}
\end{table}

With six and nine gamma factors at $d=40$ and $f=1$, the size-adjusted
power of $P_{\rm b}$ exceeded that of $P^\dagger$ by $6.93$ and $4.70$
percentage points, respectively
(bootstrap standard errors $0.95$ and $0.72$, as in \S5.7).
With negative roots unchanged, the test based on $P(q_d/3)$ had
empirical sizes of $4.75\%$ and $5.10\%$ and size-adjusted powers of
$28.40\%$ and
$20.99\%$. Thus truncating negative roots added $0.45$ and $0.68$
points (paired bootstrap standard errors $0.65$ and $0.54$).
For six factors, $a_d/q_d=1/4$ and $2/5$ gave null percentages of
$6.56$ and $5.11$ and size-adjusted powers of $28.61\%$ and
$30.10\%$. No single constant was clearly preferable.

\begin{table}[htbp]
\setlength{\tabcolsep}{3pt}
\tbl{Calibration over six candidate gamma laws at $d=40$}{%
\begin{tabular*}{\linewidth}{@{}r@{\extracolsep{\fill}}c@{\hspace{12pt}}rr@{\hspace{16pt}}rrrr@{}}
&&\multicolumn{2}{c}{Null}&\multicolumn{2}{c}{Power at $\theta=2$}&&\\[1pt]
$r$&$f$&H&B&H&B&Gain&s.e.\\[3pt]
3&0.5&1.09&3.44&23.61&41.39&17.78&0.70\\
3&1&3.36&3.76&25.98&34.55&8.58&0.82\\
6&0.5&1.26&3.45&18.74&35.09&16.35&0.69\\
6&1&4.71&4.36&21.16&25.98&4.81&0.48\\
9&0.5&1.25&3.40&14.05&31.16&17.11&0.52\\
9&1&4.59&4.60&15.61&20.58&4.96&0.43\\
\end{tabular*}}\label{tab:family}
\begin{tabnote}
Rejection percentages are given under the null and at $\theta=2$.
H and B denote $P(q_d)$ and $P_{\rm b}$, respectively. Gain is the power
of B minus that of H in percentage points. Its standard error (s.e.) accounts
for the shared simulated null samples.
\end{tabnote}
\end{table}

The six laws in Table~\ref{tab:family} differ only in $(r,f)$.
The level bound averages over simulated references and excludes
$f=0.75$. Each of 40 independent batches used 200 pairs of null and
alternative samples per setting from Table~\ref{tab:gamma} and 999
fresh null samples with independent signs per candidate. Uniform
variates for ties were shared across tests and shifts within each
replicate. Rejection at $5\%$ requires a count below the smallest
of the six fiftieth order statistics. Standard errors are the sample
standard deviations of the batch differences divided by $\sqrt{40}$.

{\fontsize{9}{10.4}\selectfont

}

\end{document}